\documentclass[12pt,a4paper]{amsart}
\usepackage[margin=28mm]{geometry}
\usepackage{amsmath,amssymb,amsthm,mathtools}
\usepackage[T1]{fontenc}
\usepackage{lmodern}
\usepackage{microtype}
\usepackage{xcolor}
\usepackage[foot]{amsaddr}
\usepackage{tikz}
\usetikzlibrary{arrows.meta}
\usepackage[hidelinks]{hyperref}
\hypersetup{pdftitle={Radiationless acoustic sources with corners in divergence-form media and unique recovery from a single far-field pattern},pdfauthor={Huaian Diao and Yang Dong}}

\selectcolormodel{gray}

\newtheorem{theorem}{Theorem}[section]
\newtheorem{lemma}[theorem]{Lemma}
\newtheorem{proposition}[theorem]{Proposition}
\newtheorem{corollary}[theorem]{Corollary}
\theoremstyle{definition}
\newtheorem{definition}[theorem]{Definition}
\theoremstyle{remark}
\newtheorem{remark}[theorem]{Remark}

\newcommand{\R}{\mathbb R}
\newcommand{\C}{\mathbb C}
\newcommand{\supp}{\operatorname{supp}}
\newcommand{\La}{\mathcal L_{a,c}}
\newcommand{\Cone}{\mathcal C}
\newcommand{\ii}{\mathrm i}
\newcommand{\dd}{\mathrm d}
\newcommand{\norm}[2][]{\left\lVert #2\right\rVert_{#1}}
\newcommand{\Prot}{\mathcal P}
\numberwithin{equation}{section}

\title[Acoustic sources with corners in divergence-form media]{Radiationless acoustic sources with corners in divergence-form media and unique recovery from a single far-field pattern}
\author{Huaian Diao}
\email{diao@jlu.edu.cn \textnormal{(H. Diao)}}
\author{Yang Dong}
\email{ydong0180@gmail.com \textnormal{(Y. Dong)}}
\address{\normalfont School of Mathematics, Jilin University, Changchun 130012, China}
\thanks{This work was supported by the National Natural Science Foundation of China (No.~12371422).}

\begin{document}

\begin{abstract}
We investigate the vanishing properties of radiationless acoustic sources at conic and polyhedral corners in three-dimensional inhomogeneous media governed by the divergence-form Helmholtz equation. Under a local exterior condition at a conic or polyhedral corner of the source support, a source that is nonradiating at a given wavenumber $k>0$ and of class $C^{0,\beta}$ ($0<\beta<1$) up to the apex must vanish there, and if it is of class $C^{1,\beta}$, its gradient also vanishes. For a wavenumber-independent source, the corresponding nonvanishing conditions ensure radiation at every positive wavenumber $k>0$. Under suitable local regularity and nonvanishing assumptions, a single far-field pattern at any fixed wavenumber yields local uniqueness at exposed conic corners and global uniqueness for bounded convex polyhedral supports. In the polyhedral case, the same data also determine the source values at all vertices and the gradients at those where the source is locally of class $C^{1,\beta}$. Next, consider a source supported on a finite union of pairwise disjoint closed right circular cones that is locally H\"older continuous and nonvanishing on the circular \emph{rims}. A single far-field pattern uniquely determines the number of cones, all seven geometric parameters of each cone, and the rim source values. If $f$ is locally of class $C^{1,\beta}$ up to each apex, the same data determine the apex values and gradients. For coronal sources formed by attaching possibly overlapping conic protrusions with unknown axes to a known convex core, global uniqueness holds within each of two classes distinguished by the range of the half-opening angles, subject to a local exterior condition and agreement of the nonzero source values at shared apices. In this case, the far-field pattern recovers the protrusion parameters, the apex values, and, under local $C^{1,\beta}$ regularity, the apex gradients. The analysis combines local complex geometrical optics (CGO) solutions and interior growth estimates near conic and polyhedral corners with anisotropic two-scale harmonic CGO asymptotics near circular rims and geometric exhaustion arguments.

\par\vspace{0.6em}
{\footnotesize

\par}
\end{abstract}

\maketitle

\section{Introduction}\label{sec:intro}

\subsection{Mathematical formulation and geometric inverse problem}\label{subsec:model}

Let $D\subset\R^3$ be a fixed bounded connected Lipschitz domain with connected exterior $\R^3\setminus\overline D$, and let $\Omega$ be a bounded open set such that $\overline\Omega\Subset D$. The acoustic source $f$, which may be complex-valued, is assumed to satisfy
\begin{equation}\label{eq:intro-support}
f\in L^2(\R^3),\qquad \supp f=\overline\Omega,\qquad
f=0\quad\text{a.e. in }\R^3\setminus\overline\Omega.
\end{equation}
Here and in what follows, $G_\Omega$ denotes the unbounded connected component of $\R^3\setminus\overline\Omega$.

The inhomogeneous medium $D$ is described by real-valued scalar coefficients $a$ and $c$ for which there exist constants $a_*,a^*,c_*,c^*$ satisfying
\begin{equation}\label{eq:intro-background}
\begin{gathered}
0<a_*\le a(x)\le a^*<\infty,\qquad
0<c_*\le c(x)\le c^*<\infty,\\
a|_D\in W^{1,\infty}(D),\qquad
c\in L^\infty(\R^3),\\
\supp(a-1)\cup\supp(c-1)=\overline D,\qquad
a=c=1\quad\text{a.e. in }\R^3\setminus\overline D.
\end{gathered}
\end{equation}
In particular, the assumptions in \eqref{eq:intro-background} allow $a$ to have a jump across $\partial D$.

Physically, $D$ represents an inhomogeneous fluid region embedded in a homogeneous exterior fluid of constant background mass density $\varrho_0>0$, constant bulk modulus $\kappa_0>0$, and constant sound speed $c_0:=\sqrt{\kappa_0/\varrho_0}$ (cf.~\cite[Section~2.1]{CK} and \cite{MI,Pie,SS}). Denoting the local mass density and bulk modulus by $\varrho(x)$ and $\kappa(x)$, respectively, the normalized coefficients in \eqref{eq:intro-background} are
\[
a(x):=\frac{\varrho_0}{\varrho(x)},\qquad c(x):=\frac{\kappa_0}{\kappa(x)},
\]
where $c(x)=\kappa(x)^{-1}/\kappa_0^{-1}$ is the normalized compressibility and $c(x)/a(x)=c_0^2/c_{\mathrm{loc}}(x)^2$ is the squared refractive index associated with the local sound speed $c_{\mathrm{loc}}(x):=\sqrt{\kappa(x)/\varrho(x)}$. In particular, a jump of $a$ across $\partial D$ reflects a density discontinuity across the fluid interface $\partial D$, whereas the divergence-form operator $\La$ in \eqref{eq:model} below preserves continuity of the acoustic pressure and normal velocity trace across $\partial D$.

To model time-harmonic radiation at a given wavenumber $k>0$, consider the variable-coefficient acoustic wave equation (cf.~\cite{MI,Pie,SS})
\[
\frac{1}{\kappa(x)}\frac{\partial^2 P}{\partial t^2}-\nabla\!\cdot\left(\frac{1}{\varrho(x)}\nabla P\right)=F_{\mathrm{src}}(x,t),
\]
where $P(x,t)$ denotes the time-dependent acoustic pressure perturbation and $F_{\mathrm{src}}(x,t)$ is a volume forcing source in the pressure equation. Under a monochromatic excitation at angular frequency $k c_0>0$, the source and pressure take the time-harmonic form
\[
F_{\mathrm{src}}(x,t)=\operatorname{Re}\bigl(f_0(x)e^{-\ii k c_0 t}\bigr),\qquad
P(x,t)=\operatorname{Re}\bigl(u(x)e^{-\ii k c_0 t}\bigr),
\]
where $f_0(x)$ is the spatial source profile and $u(x)$ is the complex-valued spatial amplitude of $P(x,t)$ (with $|u(x)|$ and $\arg u(x)$ encoding the local pressure magnitude and phase, respectively). Setting $f:=-\varrho_0 f_0$ (cf.~\cite[Section~2.1]{CK} and \cite{Isa,MI,Pie,SS}) yields the time-harmonic radiation problem \eqref{eq:model} governed by the divergence-form Helmholtz operator $\La$. Allowing $f$ to be complex-valued accounts for spatially varying phase shifts as well as magnitude. As in~\cite{DGLY,HL,LZZ}, the spatial profile $f=f(x)$ is independent of the wavenumber $k$ (in contrast to wavenumber-dependent sources, cf.~\cite{GH24}), so that the radiation criterion in Corollary~\ref{cor:conic-radiation} applies to a fixed source for every $k>0$. The time-harmonic acoustic field $u$ generated by $f$ then satisfies
\begin{equation}\label{eq:model}
\left\{
\begin{aligned}
\La u\mathrel{:=}\nabla\!\cdot(a\nabla u)+k^2cu &= f && \text{in }\R^3,\\
\lim_{r\to+\infty}r\left(\frac{\partial u}{\partial r}-\ii ku\right)
&=0, &&
\end{aligned}
\right.
\end{equation}
where $r:=|x|$, and the second line of \eqref{eq:model} is the three-dimensional Sommerfeld radiation condition~\cite{CK}, with the limit taken uniformly in $\widehat x\mathrel{:=}x/|x|\in\mathbb S^2$. Here the sign $-\ii ku$ corresponds to the time-harmonic factor $e^{-\ii k c_0 t}$~\cite[Chapter~2]{CK}.

For any given wavenumber $k>0$, under \eqref{eq:intro-support} and \eqref{eq:intro-background}, the well-posedness of the direct problem \eqref{eq:model} follows from the whole-space result in \cite[Sections~4.1--4.2]{GS}; in particular, \eqref{eq:model} admits a unique outgoing solution $u\in H^1_{\mathrm{loc}}(\R^3)$. Since $a=c=1$ and $f=0$ in $\R^3\setminus\overline D$, this unique outgoing solution satisfies $(\Delta+k^2)u=0$ in $\R^3\setminus\overline D$ and therefore admits the asymptotic expansion
\begin{equation}\label{eq:intro-farfield}
u(x)=\frac{e^{\ii k|x|}}{|x|}
\bigl(u^\infty(\widehat x)+O(|x|^{-1})\bigr),
\qquad |x|\to\infty,
\end{equation}
uniformly in $\widehat x\in\mathbb S^2$, where $u^\infty$ is the far-field pattern of $u$. Consequently, the source-to-far-field operator $\mathcal F_k$ mapping each admissible pair $(\Omega,f)$ satisfying \eqref{eq:intro-support} to $u^\infty$ is well-defined, and we write
\begin{equation}\label{eq:source-to-farfield}
\mathcal F_k(\Omega,f)(\widehat x)=u^\infty(\widehat x;k,D,a,c,\Omega,f),
\qquad \widehat x\in\mathbb S^2.
\end{equation}

The \emph{active (internally radiating) geometric inverse source problem} considered in this paper is to recover the shape and location of $\Omega$ from the far-field pattern $u^\infty(\widehat x)$ for all observation directions $\widehat x\in\mathbb S^2$ at a fixed wavenumber $k>0$. Throughout, the background inhomogeneity support $D$ and medium coefficients $(a,c)$ are assumed known. In brief,
\[
\bigl(u^\infty(\widehat x)\bigr)_{\widehat x\in\mathbb S^2}
\xrightarrow{\;k,D,a,c\ \mathrm{known}\;}
\Omega,\qquad \overline\Omega=\supp f.
\]
Here the unknown source $f$ itself radiates the acoustic field $u$ in \eqref{eq:model}, in contrast to inverse obstacle or medium scattering where an external incident wave probes a passive target~\cite{CK,Isa}. This setting arises, for example, in photoacoustic and medical imaging~\cite{ABCLT,KK}, where structural modalities (such as ultrasound, CT, or MRI) characterize the tissue medium $(D,a,c)$ beforehand while an internal laser-induced source supported in $\Omega\Subset D$ radiates. It also arises in experimental aeroacoustics~\cite{GR}, where the test-section flow or liner medium $(D,a,c)$ is calibrated before microphone arrays localize unknown aerodynamic noise sources supported in $\Omega\Subset D$.

\subsection{Non-uniqueness, existing works, and geometric priors}\label{subsec:motivation}

By a \emph{single far-field measurement} we mean the full complex-valued pattern $u^\infty(\widehat x)$ collected for all observation directions $\widehat x\in\mathbb S^2$ at one fixed wavenumber $k>0$, whereas measurements at several wavenumbers are referred to as \emph{multifrequency measurements}. From a dimensional standpoint, recovering a general three-dimensional source $f(x)$ from a single far-field pattern $u^\infty|_{\mathbb S^2}$ (a function of two angular variables) is underdetermined, whereas recovering the two-dimensional support boundary $\partial\Omega\subset\R^3$ is \emph{formally determined}. Because the degrees of freedom of the data match those of the unknown geometry, a single far-field measurement is mathematically optimal in requiring minimal data.

A source $f$ is said to be \emph{nonradiating} at the wavenumber $k$ if the corresponding far-field pattern $u^\infty(\widehat x)$ vanishes on $\mathbb S^2$. When $f$ is nonradiating, Rellich's lemma and the unique continuation principle imply that $u$ vanishes throughout $G_\Omega$ (see Proposition~\ref{prop:local-transmission}). In other words, a nonradiating source $f$ is invisible to far-field measurements. Conversely, if $f$ radiates at the wavenumber $k$, then $u^\infty\not\equiv0$, implying that $f$ is observable. When $u^\infty\not\equiv0$, it is possible to recover geometric information about the support $\overline\Omega$ and the physical configuration of $f$ from far-field measurements.

In general, however, even with minimal-data formal determinacy, a single far-field measurement cannot uniquely determine the source $f$, nor even its support $\Omega$~\cite{BC,DS,Isa}. First, for any $0\ne\psi\in C_c^\infty(\Omega)$, uniqueness for \eqref{eq:model} implies $\La\psi\not\equiv0$, while its compactly supported field $\psi$ generates a vanishing far-field pattern. Choosing $\varepsilon\ne0$ small enough that $\supp(f+\varepsilon\La\psi)=\overline\Omega$, we see that $f$ and $f+\varepsilon\La\psi$ produce identical far-field patterns; more generally, $f$ can at best be recovered modulo $\La C_c^\infty(\Omega)$ even if $\Omega$ were known (cf.~\cite{BC,DS,Isa}). Second, following~\cite[Section~1]{HL}, taking $0\ne\psi\in C_c^\infty(D\setminus\overline\Omega)$ and setting
\[
f_\psi=\La\psi,
\]
the uniqueness of the direct problem implies that $f_\psi\not\equiv0$, whereas the corresponding field $\psi$, being compactly supported, has a vanishing far-field pattern. Consequently, $f$ and $f+f_\psi$ generate identical far-field patterns by linearity, although their supports differ.

Because of the nonradiating obstruction $f_\psi=\La\psi$ above, single-measurement uniqueness for $\Omega$ necessarily requires suitable a priori information. A closely related foundational question in inverse scattering theory is \emph{Schiffer's problem} (see~\cite{CKR}), which asks whether the shape and location of an acoustic obstacle or inhomogeneous medium are uniquely determined by the far-field pattern of a single incident wave at a fixed frequency. Schiffer's problem is a central, long-standing open problem. For decades, known positive single-measurement uniqueness results in inverse scattering have relied on a priori geometric or size constraints, such as smallness, convexity, or polyhedral and corner structures (see~\cite{CKR} and the references therein). Indeed, explicit counterexamples to Schiffer-type uniqueness have recently been constructed both for sound-soft, sound-hard, and impedance obstacles~\cite{DLT26} and for inhomogeneous acoustic media with smooth strictly convex supports~\cite{DFL26b}. These constructions show that, without a priori geometric constraints, a single far-field pattern cannot uniquely determine the shape and location of an obstacle or medium. Together with the nonradiating source ambiguity $f_\psi=\La\psi$ above, these parallel counterexamples~\cite{DFL26b,DLT26} confirm that a priori admissibility conditions are indispensable for single-measurement uniqueness.

Alongside inverse source problems, a rich literature on non-scattering media and shape identification from a single far-field pattern has been developed around the principle that geometric singularities always scatter. For constant-density inhomogeneous media governed by the principal part $\Delta$, it was shown that corners, edges, and circular cones scatter under a nonvanishing incident wave~\cite{BPS,EH,PSV}, and quantitative radiation criteria were established for smooth boundaries of high curvature or small diameter~\cite{BLiu}. Free boundary regularity and corner-scattering techniques have also been developed for both isotropic~\cite{CV,SS21} and anisotropic~\cite{CVX23,KSS24} inhomogeneities, proving that non-scattering media must possess smooth boundaries whenever the incident field is nondegenerate and that general Lipschitz or corner singularities scatter. By exploiting corner scattering, transmission eigenfunctions, and elliptic unique continuation principles, single-measurement global uniqueness has been established for convex polygonal and cuboid acoustic media~\cite{HSV} and for convex hulls of divergence-form polygonal scatterers~\cite{CX}. Related uniqueness results have also been established for conductive media with polygonal-nest and polygonal-cell structures~\cite{CDL20,DFL25} and for coronal scatterers~\cite{DFLcorona} under suitable admissibility assumptions. Unlike passive medium-scattering models that rely on a nondegenerate external incident wave to induce scattering, the active source problem~\eqref{eq:model} is driven solely by the source term and requires characterizing nonradiating sources directly in a divergence-form medium.

Turning to acoustic inverse source problems, in a homogeneous medium it was first shown in~\cite{Bla} that a nonradiating source satisfying a local H\"older condition must vanish at a planar corner or a three-dimensional edge. Quantitative radiation criteria for small sources or smooth high-curvature boundaries were obtained in~\cite{BLiu}. Vanishing characterizations at polyhedral and three-dimensional conic corners, along with single-measurement global uniqueness for polyhedral and coronal supports, were established in~\cite{DGLY}. For constant-density (refractive-index) inhomogeneous media, a single far-field pattern in two dimensions determines an admissible convex polygonal support together with the vertex values and gradients of the source~\cite{HL}, and stability estimates with multifrequency data were obtained in~\cite{LZZ}.

Motivated by these non-uniqueness obstructions and the existing homogeneous and two-dimensional results above, we study three-dimensional sources in divergence-form inhomogeneous media under a priori geometric and regularity assumptions. Specifically, we assume that the unknown support $\Omega$ exhibits \emph{conic corners} (regions coinciding locally with truncated right circular cones) or \emph{polyhedral corners}. Throughout this paper, we adopt the convention that the term \emph{corner} may also refer to the apex of a conic corner or the vertex of a polyhedral corner. For global uniqueness, we consider bounded convex polyhedra, finite unions of right circular cones with pairwise disjoint closures, and coronal regions formed by attaching conic protrusions to a known convex core $\Omega_B$. These geometric priors are complemented by local H\"older regularity and nonvanishing assumptions at conic apices, polyhedral vertices or circular rims.

\subsection{Main contributions, methodology, and paper organization}\label{subsec:contributions}

Under the geometric and regularity assumptions outlined above, the present paper establishes radiation criteria valid at every positive wavenumber $k>0$ together with single-measurement uniqueness at a fixed wavenumber for admissible sources in a known inhomogeneous medium $(D,a,c)$. The main analytical and geometric difficulties are as follows.
\begin{itemize}
\item In homogeneous backgrounds, explicit global harmonic or spherical-wave test functions are available. By contrast, a jump of $a$ across $\partial D$ obstructs direct unique continuation from the exterior, while inside $D$ the spatially varying coefficient $a|_D\in W^{1,\infty}(D)$ couples the local asymptotics of $\La u=f$ near a conic apex or a polyhedral vertex $\mathbf{x}_0$ to $a(\mathbf{x}_0)$ and $\nabla a$. The proof uses a Lipschitz extension of $a$ to apply unique continuation across $\partial D$, together with local complex geometrical optics (CGO) solutions constructed in shrinking neighborhoods of $\mathbf{x}_0$ and interior elliptic growth bounds.
\item Passing from local apex vanishing to global uniqueness for finite right circular cones meets a geometric obstruction even for a single cone, since cones of different heights can coincide near their common apex. Separating the height and base disk requires an anisotropic two-scale asymptotic analysis at the circular rim, where rim curvature produces two distinct scaling rates.
\item For coronal regions formed around a convex core $\Omega_B$, two candidate protrusions can share an apex without creating a conic corner in their symmetric difference (for instance, when one cone strictly contains the other), and protrusions of the same region may have unknown axes and overlap away from their apices. Resolving such configurations requires a direct shared-apex comparison of the local cones.
\end{itemize}

Our main results overcome these difficulties as follows, establishing radiation criteria valid for every $k>0$ together with uniqueness from a single far-field pattern at any fixed wavenumber $k>0$. First, under a local exterior condition at a conic or polyhedral corner of $\Omega$, a source that is nonradiating at a fixed wavenumber $k>0$ and of class $C^{0,\beta}$ ($0<\beta<1$) up to the apex $\mathbf{x}_0$ within the corner must vanish at $\mathbf{x}_0$ (Remark~\ref{rem:vertex-value}); if $f$ is of class $C^{1,\beta}$ up to $\mathbf{x}_0$, its gradient also vanishes there (Theorem~\ref{thm:nonradiating-apex}). Consequently, any wavenumber-independent source admissible at the apex radiates at every $k>0$ (Corollary~\ref{cor:conic-radiation}). Applying this characterization at a fixed wavenumber $k>0$ to the difference of two sources with identical far-field patterns shows that the symmetric difference of their supports cannot exhibit an exposed conic corner satisfying the local exterior condition (Theorem~\ref{thm:local-support-uniqueness}). When the supports coincide near a conic or polyhedral corner, Corollary~\ref{cor:jet-equality} establishes uniqueness of the source value at the vertex under local $C^{0,\beta}$ regularity and of the source gradient under local $C^{1,\beta}$ regularity.

For bounded convex polyhedra, with the prior information specified in Theorem~\ref{thm:polyhedral-uniqueness}---namely, the prescribed local regularity and nonvanishing conditions on $f$ at each vertex---the vanishing property at polyhedral corners yields global uniqueness from a single far-field pattern. The same data determine the source values at all vertices and the gradients at those where $f$ is locally of class $C^{1,\beta}$.

For a finite union of right circular cones with pairwise disjoint closures, with the prior information specified in Definition~\ref{def:admissible-finite-cones}(c)---namely, the prescribed local regularity and nonvanishing conditions on $f$ along the circular rims---a single far-field pattern determines the number $N$ of cones, the boundary values of $f$ on the rims, and all $7N$ geometric parameters (three apex coordinates, two parameters for the unit axis, the half-opening angle, and the height of each cone; Remark~\ref{rem:finite-cone-apex-regularity}). If $f$ is locally of class $C^{1,\beta}$ up to each apex, it also determines the apex values and gradients (Theorem~\ref{thm:multiple-cones}).

For coronal regions formed by attaching possibly overlapping conic protrusions with unknown axes to a common known convex core $\Omega_B$, the prior information on $f$ at each apex is the same as at each vertex in the polyhedral case (Definition~\ref{def:admissible-coronal}(b)). The two coronal regions are assumed to be of the same type as in \eqref{eq:intro-angle-branches}, and the source values must agree and be nonzero at every shared apex. Under the local exterior condition at every apex, a single far-field pattern uniquely determines the number $N$ of protrusions and all $6N$ geometric parameters (three apex coordinates, two parameters for the unit axis, and the half-opening angle of each protrusion). These parameters determine the entire coronal support together with the apex values and, under local $C^{1,\beta}$ regularity, the apex gradients (Theorem~\ref{thm:coronal-uniqueness}). Notably, although $f(x)$ inside $\Omega$ is an unknown three-dimensional function, these conic priors and admissibility conditions enable a single far-field pattern on $\mathbb S^2$ (a function of two angular variables) to determine arbitrarily many ($N<\infty$) cones or protrusions with all $7N$ or $6N$ parameters. They simultaneously recover the source values on the rims and the values and gradients at the apices.

The proofs combine two local CGO constructions with geometric exhaustion arguments. Near a conic apex or a polyhedral vertex, Rellich's lemma and elliptic unique continuation (Proposition~\ref{prop:local-transmission} and Remark~\ref{rem:two-source-transmission}) reduce the inverse problem to a local Cauchy formulation. Testing against the local CGO solutions of Proposition~\ref{prop:cgo} in shrinking balls, together with the interior regularity and growth bounds of Section~\ref{sec:prelim} (including Lemma~\ref{lem:local-growth}), then separates the constant and linear terms in the Taylor expansion of $f$. For finite right circular cones, testing against harmonic CGO solutions under an anisotropic two-scale rescaling at a circular rim separates the characteristic scales as the asymptotic parameter $\tau\to\infty$ ($\tau^{-1/2}$ tangentially along the rim and $\tau^{-1}$ transversely) and isolates the rim value. Conjugate-phase comparisons on a common base disk then determine the side of the base plane and the height, after which an exhaustion argument in decreasing order of base radius identifies all cones. For coronal regions, matching protrusions from the apex farthest from $\Omega_B$ uses the convexity of $\Omega_B$ to place both local cones in a common open half-space (securing a common direction of exponential decay) and extracts the axis and half-opening angle from the leading cone-moment asymptotics.

The remainder of the paper is organized as follows. Section~\ref{sec:main-results} introduces the conic, polyhedral, finite-cone, and coronal geometries and states all main results. Section~\ref{sec:prelim} establishes the local Cauchy formulation, the local CGO solutions with interior growth bounds, and the cone moment estimates. Section~\ref{sec:compatibility} establishes the vanishing properties of nonradiating sources at conic and polyhedral corners. It also proves the radiation and local uniqueness results for conic corners and global uniqueness for convex polyhedra. Section~\ref{sec:finite-cones} establishes global uniqueness for finite unions of right circular cones, and Section~\ref{sec:coronal} proves global uniqueness for coronal source regions.

\section{Geometric setting and main results}\label{sec:main-results}

This section formalizes the conic, polyhedral, and coronal geometries and states our main results. We first introduce the geometry of conic and polyhedral corners and the local regularity assumptions on the source (Section~\ref{subsec:conic-geometry}), next establish apex vanishing and radiation criteria valid at every positive wavenumber (Section~\ref{subsec:nonradiating-sources}) together with local uniqueness at conic corners (Section~\ref{subsec:local-uniqueness}), and finally present global uniqueness theorems for convex polyhedra, finite circular cones and coronal regions (Section~\ref{subsec:global-uniqueness}).

\subsection{Geometry and local regularity at conic and polyhedral corners}\label{subsec:conic-geometry}

Let $\mathbf{x}_0\in\R^3$ be the apex, $\mathbf v\in\mathbb S^2$ the axis direction and $0<\omega<\pi/2$ the half-opening angle. For $h>0$, define the \emph{conic corner} $\Cone_{\mathbf{x}_0,\mathbf v,\omega}$ and its truncation $C_{\mathbf{x}_0,h}$ by
\begin{equation}\label{eq:intro-cone}
\Cone_{\mathbf{x}_0,\mathbf v,\omega}:=\{x\in\R^3:(x-\mathbf{x}_0)\cdot\mathbf v>|x-\mathbf{x}_0|\cos\omega\},\quad
C_{\mathbf{x}_0,h}:=\Cone_{\mathbf{x}_0,\mathbf v,\omega}\cap B_h(\mathbf{x}_0).
\end{equation}

Let $\mathbf{x}_0\in\R^3$ be the vertex of a three-dimensional convex polyhedral cone. Let $w_1,\ldots,w_n\in\mathbb S^2$, $n\geq3$, be the unit vectors along its edges, pointing away from $\mathbf{x}_0$ and numbered in cyclic order. For $h>0$, define the \emph{polyhedral corner} $\mathcal K_{\mathbf{x}_0,w_1,\ldots,w_n}$ and its truncation $K_{\mathbf{x}_0,h}$ by
\[
\mathcal K_{\mathbf{x}_0,w_1,\ldots,w_n}:=\left\{\mathbf{x}_0+\sum_{j=1}^n c_jw_j:c_1,\ldots,c_n>0\right\},\quad
K_{\mathbf{x}_0,h}:=\mathcal K_{\mathbf{x}_0,w_1,\ldots,w_n}\cap B_h(\mathbf{x}_0).
\]

For brevity, write $C_h:=C_{\mathbf{x}_0,h}$ and $K_h:=K_{\mathbf{x}_0,h}$.
We denote the lateral boundary of $C_h$ (or $K_h$) by $\Gamma_h$ and the spherical cap of $C_h$ by $S_h$. Thus
\begin{equation}\label{eq:cone-boundaries}
\Gamma_h:=\partial C_h\cap B_h(\mathbf{x}_0)
\quad(\text{or }\partial K_h\cap B_h(\mathbf{x}_0)),\qquad
S_h:=\partial C_h\cap\partial B_h(\mathbf{x}_0).
\end{equation}

We say that $\Omega$ has a conic corner (or a polyhedral corner) at $\mathbf{x}_0\in\partial\Omega$ if, for some $h>0$,
\begin{equation}\label{eq:intro-germ}
\overline{B_h(\mathbf{x}_0)}\subset D,\qquad
\Omega\cap B_h(\mathbf{x}_0)=C_{\mathbf{x}_0,h}
\quad(\text{or }K_{\mathbf{x}_0,h}).
\end{equation}

Boundary values and gradients are taken from the interior of the support.
If $f|_{C_{\mathbf{x}_0,h}}\in C^{1,\beta}(\overline{C_{\mathbf{x}_0,h}})$ for some $0<\beta<1$, then
\begin{equation}\label{eq:intro-source-expansion}
f(x)=f(\mathbf{x}_0)+\nabla f(\mathbf{x}_0)\cdot(x-\mathbf{x}_0)+O(|x-\mathbf{x}_0|^{1+\beta})
\quad\text{as }x\to\mathbf{x}_0\text{ within }C_{\mathbf{x}_0,h}.
\end{equation}
The same expansion holds in $K_{\mathbf{x}_0,h}$ if $f|_{K_{\mathbf{x}_0,h}}\in C^{1,\beta}(\overline{K_{\mathbf{x}_0,h}})$.
Throughout this paper, the dot product $y\cdot z:=\sum_{m=1}^3 y_m z_m$ is bilinear on $\C^3\times\C^3$ and coincides with the Euclidean inner product on $\R^3\times\R^3$.

\subsection{Vanishing and radiation at conic and polyhedral corners}\label{subsec:nonradiating-sources}

We begin by characterizing nonradiating sources at a conic or polyhedral corner of their support. Theorem~\ref{thm:nonradiating-apex} and Remark~\ref{rem:vertex-value} show that vanishing of the far-field pattern at a fixed wavenumber forces the source value (and, under $C^{1,\beta}$ regularity, its gradient) to vanish at the apex, yielding the all-wavenumber radiation criterion of Corollary~\ref{cor:conic-radiation} for wavenumber-independent admissible sources.

\begin{theorem}\label{thm:nonradiating-apex}
Fix $k>0$ and let $u$ solve \eqref{eq:model} with $f$ satisfying \eqref{eq:intro-support} and $a,c$ satisfying \eqref{eq:intro-background}. Suppose that $\Omega$ has a conic corner at $\mathbf{x}_0\in\partial\Omega$ as in \eqref{eq:intro-germ} and that
\[
B_h(\mathbf{x}_0)\setminus\overline{C_h}\subset G_\Omega,\qquad
f|_{C_h}\in C^{1,\beta}(\overline{C_h}),\quad 0<\beta<1.
\]
If $u^\infty\equiv0$, then
\begin{equation}\label{eq:nonradiating-apex}
f(\mathbf{x}_0)=0,\qquad \nabla f(\mathbf{x}_0)=0.
\end{equation}
For a polyhedral corner at $\mathbf{x}_0\in\partial\Omega$ as in \eqref{eq:intro-germ}, $u^\infty\equiv0$ likewise implies \eqref{eq:nonradiating-apex} provided that
\[
B_h(\mathbf{x}_0)\setminus\overline{K_h}\subset G_\Omega,\qquad
f|_{K_h}\in C^{1,\beta}(\overline{K_h}),\quad 0<\beta<1.
\]
\end{theorem}

\begin{remark}\label{rem:vertex-value}
Under the geometric and exterior assumptions of Theorem~\ref{thm:nonradiating-apex}, a nonradiating source that is locally H\"older continuous up to a conic or polyhedral corner from within its support must vanish there.
\end{remark}

Negating the vanishing conclusions of Theorem~\ref{thm:nonradiating-apex} and Remark~\ref{rem:vertex-value} motivates the following local admissibility conditions at conic and polyhedral corners.

\begin{definition}\label{def:admissible-apex}
Let $f$ satisfy \eqref{eq:intro-support}. At a conic corner $\mathbf{x}_0$ of $\Omega$ as in \eqref{eq:intro-germ}, we say that $f$ is \emph{admissible at $\mathbf{x}_0$} if, for some $0<\beta<1$, at least one of the following conditions holds.
\begin{alignat}{2}
&f|_{C_h}\in C^{0,\beta}(\overline{C_h}),\qquad &&f(\mathbf{x}_0)\ne0,\label{eq:apex-holder}\\
&f|_{C_h}\in C^{1,\beta}(\overline{C_h}), &&|f(\mathbf{x}_0)|+|\nabla f(\mathbf{x}_0)|>0.\label{eq:apex-first-order}
\end{alignat}
Similarly, at a polyhedral corner $\mathbf{x}_0$ of $\Omega$ as in \eqref{eq:intro-germ}, we say that $f$ is \emph{admissible at $\mathbf{x}_0$} if either \eqref{eq:apex-holder} or \eqref{eq:apex-first-order} holds with $K_h$ in place of $C_h$ for some $0<\beta<1$.
\end{definition}

The nonvanishing condition in~\eqref{eq:apex-first-order} holds generically with respect to the four coefficients $f(\mathbf{x}_0)$, $\partial_1 f(\mathbf{x}_0)$, $\partial_2 f(\mathbf{x}_0)$, and $\partial_3 f(\mathbf{x}_0)$ in the local expansion~\eqref{eq:intro-source-expansion}, since it fails only when all four vanish simultaneously. Physically, this is natural for nontrivial sources.

When the spatial source profile $f$ is independent of the wavenumber, admissibility at a conic or polyhedral corner satisfying the local exterior condition ensures radiation at every positive frequency.

\begin{corollary}\label{cor:conic-radiation}
Consider \eqref{eq:model} with $a,c$ satisfying \eqref{eq:intro-background}. Suppose that $f$ is admissible at a conic apex $\mathbf{x}_0$ in the sense of Definition~\ref{def:admissible-apex} and that
\[
B_h(\mathbf{x}_0)\setminus\overline{C_h}\subset G_\Omega.
\]
Then for every $k>0$,
\begin{equation}\label{eq:intro-necessary-radiation}
u^\infty\not\equiv0.
\end{equation}
For a polyhedral corner at $\mathbf{x}_0\in\partial\Omega$ as in \eqref{eq:intro-germ}, \eqref{eq:intro-necessary-radiation} holds for every $k>0$ provided that $f$ is admissible at $\mathbf{x}_0$ in the sense of Definition~\ref{def:admissible-apex} and
\[
B_h(\mathbf{x}_0)\setminus\overline{K_h}\subset G_\Omega.
\]
\end{corollary}

\begin{remark}\label{rem:apex-comparison}
Theorem~\ref{thm:nonradiating-apex}, Remark~\ref{rem:vertex-value}, and Corollary~\ref{cor:conic-radiation} build on the vanishing theory at corners and cones in homogeneous media~\cite{Bla,DGLY} and two-dimensional constant-density media~\cite{HL} to treat three-dimensional divergence-form operators $\La$ with Lipschitz density $a|_D\in W^{1,\infty}(D)$ that may jump across $\partial D$. Moreover, the three-dimensional first-moment vector $M_\omega(d^\perp)$ in \eqref{eq:first-moment} separates the axial component along $\mathbf v$ from the transverse directions on $\mathbb S_d$, so $C^{1,\beta}$ regularity yields vanishing of the full gradient $\nabla f(\mathbf{x}_0)=0$ for every half-opening angle $0<\omega<\pi/2$. In contrast to passive corner scattering for divergence-form inhomogeneities~\cite{CV,CX}, where radiation requires a nondegenerate external incident field, here admissibility of the source itself guarantees radiation for every $k>0$.
\end{remark}

\subsection{Local uniqueness at conic corners}\label{subsec:local-uniqueness}

The vanishing argument at a conic corner can also be applied to the difference of two fields with equal far-field patterns, precluding exposed admissible conic corners in the symmetric difference of their supports (Theorem~\ref{thm:local-support-uniqueness}).

For the two-source comparisons, fix $k>0$ and common coefficients $a,c$ satisfying \eqref{eq:intro-background}. Let $\Omega_1,\Omega_2$ be bounded open sets and assume that
\begin{equation}\label{eq:two-source-supports}
f_j\in L^2(\R^3),\qquad \supp f_j=\overline{\Omega_j}\Subset D,\qquad j=1,2.
\end{equation}
Let $u_j$ be the outgoing solution of \eqref{eq:model} with $f=f_j$.
We write the far-field patterns of $u_1$ and $u_2$ as
\[
u_1^\infty(\widehat x)=u^\infty(\widehat x;k,D,a,c,\Omega_1,f_1),
\qquad
u_2^\infty(\widehat x)=u^\infty(\widehat x;k,D,a,c,\Omega_2,f_2).
\]

We denote by $G_{\Omega_1\cup\Omega_2}$ the unbounded connected component of $\R^3\setminus(\overline{\Omega_1}\cup\overline{\Omega_2})$.
The local exterior condition at $\mathbf{x}_0$ with radius $h>0$ is
\begin{equation}\label{eq:common-exterior}
\overline{B_h(\mathbf{x}_0)}\subset D,\qquad
B_h(\mathbf{x}_0)\setminus(\overline{\Omega_1}\cup\overline{\Omega_2})
\subset G_{\Omega_1\cup\Omega_2}.
\end{equation}
Under this exterior reachability condition, identical far-field patterns rule out any exposed admissible conic corner in the symmetric difference of the two supports.

\begin{theorem}\label{thm:local-support-uniqueness}
Fix $k>0$ and consider \eqref{eq:model} with common coefficients $a,c$ satisfying \eqref{eq:intro-background} and $f=f_j$ as in \eqref{eq:two-source-supports}, $j=1,2$.
Suppose that
\begin{equation}\label{eq:intro-equal-data}
u_1^\infty(\widehat x)=u_2^\infty(\widehat x)
\quad\text{for all }\widehat x\in\mathbb S^2,
\end{equation}
and fix $j\in\{1,2\}$. Then the symmetric difference $\Omega_1\mathbin{\triangle}\Omega_2:=(\Omega_1\setminus\Omega_2)\cup(\Omega_2\setminus\Omega_1)$ cannot contain an exposed conic corner at which $f_j$ is admissible.
Specifically, it is impossible to find $\mathbf{x}_0\in\R^3$, $h>0$, $\mathbf v\in\mathbb S^2$, and $\omega\in(0,\pi/2)$ such that $\Omega_j$ satisfies \eqref{eq:intro-germ} with $C_h$ as in \eqref{eq:intro-cone},
\[
B_h(\mathbf{x}_0)\cap\overline{\Omega_{3-j}}=\varnothing,\qquad
B_h(\mathbf{x}_0)\setminus\overline{C_h}\subset G_{\Omega_1\cup\Omega_2},
\]
and $f_j$ is admissible at $\mathbf{x}_0$ in the sense of Definition~\ref{def:admissible-apex}.
\end{theorem}

\begin{remark}\label{rem:local-vs-global}
Like its polyhedral counterparts in~\cite{DGLY,HL}, Theorem~\ref{thm:local-support-uniqueness} rules out exposed conic corners in $\Omega_1\mathbin{\triangle}\Omega_2$ but does not by itself imply global uniqueness for finite cones or coronal regions. Two right circular cones sharing an apex and axis with different heights, or two overlapping coronal protrusions sharing a farthest apex, can differ globally without creating an exposed conic corner in $\Omega_1\mathbin{\triangle}\Omega_2$. Resolving configurations without exposed corners requires the circular-rim and shared-apex analyses in Section~\ref{subsec:global-uniqueness}.
\end{remark}

\subsection{Global uniqueness for convex polyhedra, finite circular cones and coronal regions}\label{subsec:global-uniqueness}

We first establish global uniqueness for determining the convex polyhedral support of a source from a single far-field measurement.

\begin{theorem}\label{thm:polyhedral-uniqueness}
Fix $k>0$ and consider \eqref{eq:model} with common coefficients $a,c$ satisfying \eqref{eq:intro-background} and $f=f_j$ as in \eqref{eq:two-source-supports}, $j=1,2$. Assume that each $\Omega_j$ is a bounded convex polyhedron and that $f_j$ is admissible at every vertex of $\Omega_j$ in the sense of Definition~\ref{def:admissible-apex}.

If \eqref{eq:intro-equal-data} holds, then $\Omega_1=\Omega_2$. At each vertex $\mathbf{x}_i$ of $\Omega_1$, we have
\[
f_1(\mathbf{x}_i)=f_2(\mathbf{x}_i).
\]
For sufficiently small $h>0$, let $K_{\mathbf{x}_i,h}$ be as in \eqref{eq:intro-germ}. If $f_j|_{K_{\mathbf{x}_i,h}}\in C^{1,\beta}(\overline{K_{\mathbf{x}_i,h}})$, $j=1,2$, for some $0<\beta<1$, then
\[
\nabla f_1(\mathbf{x}_i)=\nabla f_2(\mathbf{x}_i).
\]
\end{theorem}

For finite unions of disjoint circular cones, comparing the base rims complements the apex argument to determine the cone heights (Theorem~\ref{thm:multiple-cones}); for coronal regions attached to a common known convex core $\Omega_B$, comparing the local cones at shared apices resolves overlapping or nested protrusions with unknown axes for coronal regions of the same type (Theorem~\ref{thm:coronal-uniqueness}).

For an apex $\mathbf{x}_0\in\R^3$, an axis $\mathbf v\in\mathbb S^2$, a half-opening angle $0<\omega<\pi/2$ and a height $H>0$, define the finite circular cone
\begin{equation}\label{eq:finite-cone}
\mathcal T(\mathbf{x}_0,\mathbf v,\omega,H):=\Cone_{\mathbf{x}_0,\mathbf v,\omega}
\cap\{x\in\R^3:(x-\mathbf{x}_0)\cdot \mathbf v<H\}.
\end{equation}
The closure of the cone has a base disk $\mathcal B$ with center $\mathbf{x}_0+H\mathbf v$, radius $R=H\tan\omega$ and rim
\begin{equation}\label{eq:finite-rim}
E=\{x\in\R^3:(x-\mathbf{x}_0)\cdot\mathbf v=H,\ |x-(\mathbf{x}_0+H\mathbf v)|=R\}.
\end{equation}
The rim determines the base disk by $\mathcal B=\operatorname{conv}E$.

For a finite family of cones of the form \eqref{eq:finite-cone} with pairwise disjoint closures, write
\begin{equation}\label{eq:finite-cone-families}
\begin{gathered}
\Omega=\bigcup_{i=1}^{N}\mathcal T_i,\quad
\mathcal T_i=\mathcal T(\mathbf{x}_i,\mathbf v_i,\omega_i,H_i),\quad 1\le N<\infty,\quad
\overline{\mathcal T_i}\cap\overline{\mathcal T_\ell}=\varnothing\quad(i\ne\ell).
\end{gathered}
\end{equation}
Let $E_i$ and $\mathcal B_i=\operatorname{conv}E_i$ denote the rim and base disk of $\mathcal T_i$, respectively. We number the cones by base radius so that
\begin{equation}\label{eq:base-radius-order}
R_1\ge R_2\ge\cdots\ge R_N>0,\qquad R_i=H_i\tan\omega_i.
\end{equation}
The following definition combines the assumptions on $f$ at the apices and along the circular rims.

\begin{definition}\label{def:admissible-finite-cones}
A source $f$ satisfying \eqref{eq:intro-support} is an \emph{admissible finite-cone source} if the following conditions hold.
\begin{enumerate}
\item[(a)] $\Omega$ is a finite union of cones as in \eqref{eq:finite-cone-families}.
\item[(b)] At every apex $\mathbf{x}_i$, there is a local cone $C_h$ as in \eqref{eq:intro-germ} such that $f|_{C_h}\in C^{0,\beta}(\overline{C_h})$ for some $0<\beta<1$.
\item[(c)] For each $i=1,\ldots,N$ and every $p\in E_i$, there exist $\rho_p>0$ and $0<\beta_p<1$ such that
\begin{equation}\label{eq:rim-source-regularity}
\overline{B_{\rho_p}(p)}\subset D,\qquad
f|_{\mathcal T_i\cap B_{\rho_p}(p)}\in
C^{0,\beta_p}(\overline{\mathcal T_i\cap B_{\rho_p}(p)}).
\end{equation}
The boundary value $f(p)$ taken from within $\mathcal T_i$ satisfies
\begin{equation}\label{eq:rim-source-assumption}
f(p)\ne0.
\end{equation}
\end{enumerate}
\end{definition}

For two such sources $f_j$ with $\Omega_j$ as in \eqref{eq:two-source-supports}, we add the index $j$ to the geometric quantities and write
\[
\Omega_j=\bigcup_{i=1}^{N_j}\mathcal T_{j,i},\qquad j=1,2.
\]
The ordering \eqref{eq:base-radius-order} applies separately to each family. Under these admissibility conditions, a single far-field pattern determines the geometry of all cones and the source values at their apices and along their circular rims.

\begin{theorem}\label{thm:multiple-cones}
Fix $k>0$ and consider \eqref{eq:model} with common coefficients $a,c$ satisfying \eqref{eq:intro-background} and $f=f_j$ as in \eqref{eq:two-source-supports}, $j=1,2$. Assume that each $f_j$ is an admissible finite-cone source in the sense of Definition~\ref{def:admissible-finite-cones}.

If \eqref{eq:intro-equal-data} holds, then $N_1=N_2=:N$ and, after relabeling only cones with equal base radii,
\[
\begin{gathered}
\mathbf{x}_{1,i}=\mathbf{x}_{2,i}=:\mathbf{x}_i,\qquad
\mathbf v_{1,i}=\mathbf v_{2,i},\qquad
\omega_{1,i}=\omega_{2,i},\qquad
H_{1,i}=H_{2,i},\\
E_{1,i}=E_{2,i}=:E_i,\qquad
\mathcal T_{1,i}=\mathcal T_{2,i}\qquad (1\le i\le N).
\end{gathered}
\]
In particular, $\Omega_1=\Omega_2$. At each apex $\mathbf{x}_i$ and along the corresponding rim $E_i$, we have
\[
f_1(\mathbf{x}_i)=f_2(\mathbf{x}_i),\qquad
f_1(p)=f_2(p)\quad(p\in E_i).
\]
For sufficiently small $h>0$, let $C_{\mathbf{x}_i,h}$ be as in \eqref{eq:intro-germ}. If $f_j|_{C_{\mathbf{x}_i,h}}\in C^{1,\beta}(\overline{C_{\mathbf{x}_i,h}})$, $j=1,2$, for some $0<\beta<1$, then
\[
\nabla f_1(\mathbf{x}_i)=\nabla f_2(\mathbf{x}_i).
\]
\end{theorem}

\begin{remark}\label{rem:finite-cone-apex-regularity}
The geometric conclusions of Theorem~\ref{thm:multiple-cones} and the equality of the source values on the rims remain valid without assumption~(b) of Definition~\ref{def:admissible-finite-cones}.
\end{remark}

\begin{remark}\label{rem:finite-cone-comparison}
Compared with global uniqueness results for polyhedral sources and scatterers~\cite{CX,DGLY,HL,HSV}, where flat facets intersect along polyhedral edges and vertices that fix each face, a finite circular cone has a smooth curved rim $E_i$ of curvature $1/R_i$ and a height $H_i$ invisible at the apex. Consequently, under the nonvanishing condition \eqref{eq:rim-source-assumption}, we establish geometric uniqueness by analyzing the fields near the circular rims without invoking the vanishing result at the apices. The anisotropic two-scale rim asymptotics in Section~\ref{subsec:rim-vanishing} and the conjugate-phase base comparisons in Section~\ref{subsec:common-base} determine each cone's base disk, orientation relative to the base plane, height, and rim values, even for disconnected multi-cone supports without requiring nonvanishing at the apices.
\end{remark}

We next consider coronal regions. Let $\Omega_B\Subset D$ be a given compact convex set with nonempty interior. For $1\le N<\infty$, choose $N$ conic corners $\Cone_{\mathbf{x}_i,\mathbf v_i,\omega_i}$ as in \eqref{eq:intro-cone}, with $\mathbf{x}_i\notin\Omega_B$. Assume that every ray from $\mathbf{x}_i$ in $\overline{\Cone_{\mathbf{x}_i,\mathbf v_i,\omega_i}}$ meets $\operatorname{int}\Omega_B$, namely,
\begin{equation}\label{eq:coronal-ray-condition}
\{\mathbf{x}_i+t\xi:t>0\}\cap\operatorname{int}\Omega_B\ne\varnothing
\qquad\text{for every }\xi\in\mathbb S^2\text{ with }\xi\cdot\mathbf v_i\ge\cos\omega_i.
\end{equation}
Define the corresponding protrusions by
\begin{equation}\label{eq:coronal-protrusion}
\Prot_i:=\operatorname{conv}\bigl(\{\mathbf{x}_i\}\cup
(\Omega_B\cap\overline{\Cone_{\mathbf{x}_i,\mathbf v_i,\omega_i}})\bigr),
\qquad 1\le i\le N.
\end{equation}
The associated \emph{coronal region} $\Omega$ and its closure are given by
\begin{equation}\label{eq:coronal-region}
\Omega:=\operatorname{int}\left(\Omega_B\cup\bigcup_{i=1}^{N}\Prot_i\right),
\qquad
\overline\Omega=\Omega_B\cup\bigcup_{i=1}^{N}\Prot_i,
\end{equation}
where $\overline\Omega\Subset D$ and $\mathbf{x}_i\notin \Prot_{i'}$ for $i'\ne i$.
The formula for $\overline\Omega$ follows from the fact that every compact convex set with nonempty interior, in particular $\Omega_B$ and each $\Prot_i$, is the closure of its interior.

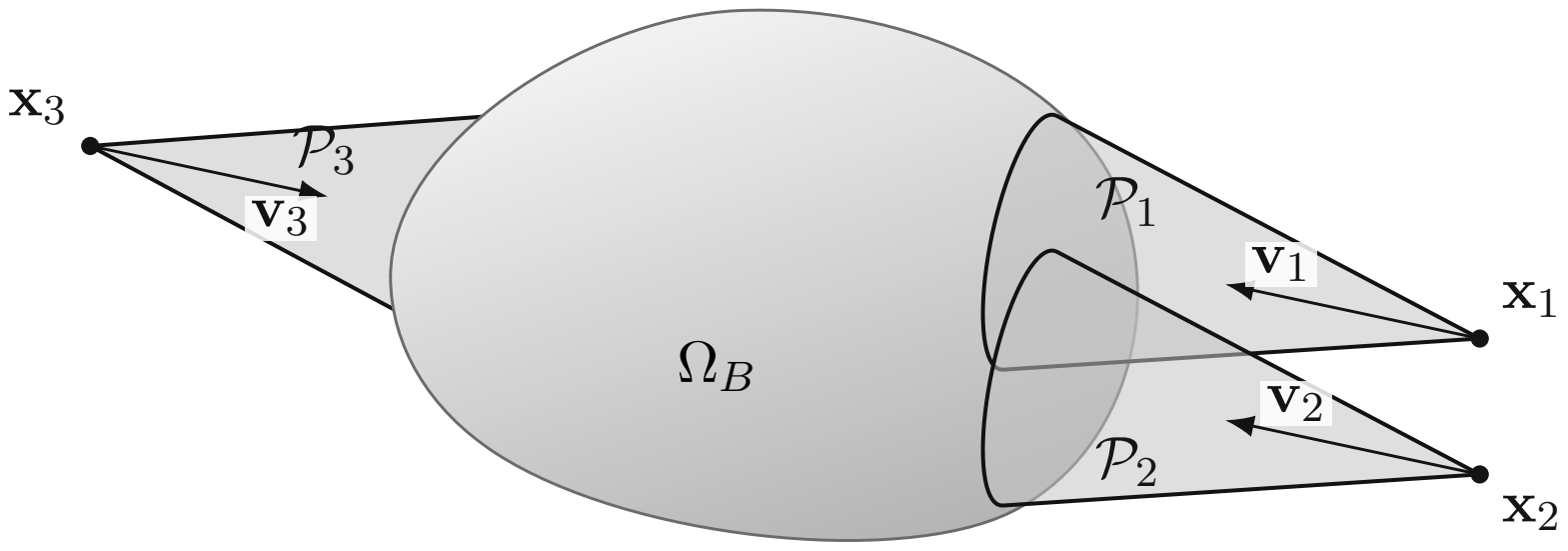
\begin{figure}[htbp]
\centering
\begin{tikzpicture}[
  >=Latex,
  x={(0.94cm,-0.20cm)},y={(0.34cm,0.55cm)},z={(0cm,0.81cm)},
  scale=1.18,font=\small,line join=round,
  protrusion/.style={draw=blue!65!black,fill=blue!26,fill opacity=.54,line width=.75pt},
  cone axis/.style={->,blue!65!black,line width=.55pt}
]
\newcommand{\protrusionpath}[7]{%
  (#1,#3,#4) -- plot[variable=\angle,domain=#6:#7,samples=41]
    (#2,{#3+#5*cos(\angle)},{#4+#5*sin(\angle)}) -- cycle}

\coordinate (tip1) at (4.25,.04,.47);
\coordinate (tip2) at (4.25,.04,-.47);
\coordinate (tip3) at (-4.00,-.07,-.16);
\filldraw[protrusion] \protrusionpath{-4.00}{-1.50}{-.07}{-.16}{.70}{227.86}{417.07};

\begin{scope}[x={(1cm,0cm)},y={(0cm,1cm)}]
  \shade[draw=black!58,line width=.55pt,top color=black!4,bottom color=black!30,shading angle=18]
    (-2.10,-.10)
    .. controls (-2.10,.64) and (-1.01,1.35) .. (-.16,1.39)
    .. controls (.77,1.434) and (1.75,1.01) .. (2.00,.32)
    .. controls (2.24,-.342) and (1.99,-1.12) .. (1.38,-1.42)
    .. controls (.75,-1.73) and (-.77,-1.57) .. (-1.51,-1.09)
    .. controls (-1.88,-.85) and (-2.10,-.49) .. cycle;
\end{scope}

\filldraw[protrusion] \protrusionpath{4.25}{1.55}{.04}{.47}{.73}{48.02}{236.91};
\filldraw[protrusion] \protrusionpath{4.25}{1.55}{.04}{-.47}{.73}{48.02}{236.91};

\draw[cone axis] (tip1) -- (2.73,.04,.47) node[pos=.78,above=1.5pt,fill=white,fill opacity=.85,text opacity=1,inner sep=1pt] {$\mathbf v_1$};
\draw[cone axis] (tip2) -- (2.73,.04,-.47) node[pos=.72,above=1.5pt,fill=white,fill opacity=.85,text opacity=1,inner sep=1pt] {$\mathbf v_2$};
\draw[cone axis] (tip3) -- (-2.58,-.07,-.16) node[pos=.80,below=1.5pt,fill=white,fill opacity=.85,text opacity=1,inner sep=1pt] {$\mathbf v_3$};
\fill[blue!70!black] (tip1) circle[radius=1.45pt] node[above right] {$\mathbf{x}_1$};
\fill[blue!70!black] (tip2) circle[radius=1.45pt] node[below right] {$\mathbf{x}_2$};
\fill[blue!70!black] (tip3) circle[radius=1.45pt] node[above left] {$\mathbf{x}_3$};
\node at (.16,-1.23,.13) {$\Omega_B$};
\node[blue!70!black] at (2.15,.04,.90) {$\Prot_1$};
\node[blue!70!black] at (2.15,.04,-.90) {$\Prot_2$};
\node[blue!70!black] at (-2.60,-.07,.16) {$\Prot_3$};
\end{tikzpicture}
\caption{Three-dimensional view of a coronal source region $\Omega$ constructed from the convex core $\Omega_B$ and three conic protrusions $\Prot_1,\Prot_2,\Prot_3$. The protrusions $\Prot_1$ and $\Prot_2$ overlap outside $\Omega_B$.}
\label{fig:coronal-source-region}
\end{figure}

The protrusions $\Prot_i$ may overlap away from their apices, as illustrated in Figure~\ref{fig:coronal-source-region}. We number them so that
\begin{equation}\label{eq:coronal-distance-order}
\operatorname{dist}(\mathbf{x}_1,\Omega_B)\ge\cdots\ge\operatorname{dist}(\mathbf{x}_N,\Omega_B)>0.
\end{equation}

We consider two types of coronal regions $\Omega$ according to the half-opening angles of their protrusions.
\begin{equation}\label{eq:intro-angle-branches}
\begin{aligned}
\text{Type I}\quad &\omega_i\in(0,\omega_*],\\
\text{Type II}\quad &\omega_i\in[\omega_*,\pi/2),
\end{aligned}
\qquad 1\le i\le N,\qquad \omega_*:=\arccos\frac{1}{\sqrt{3}}.
\end{equation}

\begin{definition}\label{def:admissible-coronal}
A source $f$ satisfying \eqref{eq:intro-support} is an \emph{admissible coronal source} if the following conditions hold.
\begin{enumerate}
\item[(a)] $\Omega$ is a coronal region as in \eqref{eq:coronal-region}.
\item[(b)] $f$ is admissible at every apex $\mathbf{x}_i$ in the sense of Definition~\ref{def:admissible-apex}.
\end{enumerate}
\end{definition}

For two sources $f_j$ as in \eqref{eq:two-source-supports}, let $\Omega_1$ and $\Omega_2$ be coronal regions constructed from the common known convex set $\Omega_B\Subset D$. Number the $N_j$ protrusions $\Prot_{j,i}$ of $\Omega_j$ according to \eqref{eq:coronal-distance-order}. Write $\mathbf{x}_{j,i}$, $\mathbf v_{j,i}$ and $\omega_{j,i}$ for the apex, axis and half-opening angle of $\Prot_{j,i}$ and set
\[
X_j:=\{\mathbf{x}_{j,i}:1\le i\le N_j\},\qquad j=1,2.
\]
The apex sets $X_1$ and $X_2$ may differ. At a shared apex $\mathbf{x}_0\in X_1\cap X_2$, the two protrusions may have different axes.

For $\mathbf{x}_0\in X_1\cap X_2$, we write the source comparison condition as
\begin{equation}\label{eq:common-apex-source-value}
f_1(\mathbf{x}_0)=f_2(\mathbf{x}_0)=q_0,\qquad q_0\in\C\setminus\{0\}.
\end{equation}
Here $q_0$ may depend on $\mathbf{x}_0$.

\begin{theorem}\label{thm:coronal-uniqueness}
Fix $k>0$ and consider \eqref{eq:model} with common coefficients $a,c$ satisfying \eqref{eq:intro-background} and $f=f_j$ as in \eqref{eq:two-source-supports}, $j=1,2$. Assume that each $f_j$ is an admissible coronal source in the sense of Definition~\ref{def:admissible-coronal} and that $\Omega_1,\Omega_2$ are of the same type as in \eqref{eq:intro-angle-branches}. Suppose further that
\begin{enumerate}
\item[(a)] For each $\mathbf{x}_0\in X_1\cup X_2$, \eqref{eq:common-exterior} holds for some $h>0$.
\item[(b)] For each $\mathbf{x}_0\in X_1\cap X_2$, \eqref{eq:common-apex-source-value} holds.
\end{enumerate}

If \eqref{eq:intro-equal-data} holds, then $N_1=N_2=:N$ and, with a suitable numbering consistent with \eqref{eq:coronal-distance-order},
\[
\mathbf{x}_{1,i}=\mathbf{x}_{2,i}=:\mathbf{x}_i,\qquad
\mathbf v_{1,i}=\mathbf v_{2,i},\qquad
\omega_{1,i}=\omega_{2,i},\qquad 1\le i\le N.
\]
In particular, $\Omega_1=\Omega_2$. At each apex $\mathbf{x}_i$, we have
\[
f_1(\mathbf{x}_i)=f_2(\mathbf{x}_i),\qquad 1\le i\le N.
\]
For sufficiently small $h>0$, let $C_{\mathbf{x}_i,h}$ be as in \eqref{eq:intro-germ}. If $f_j|_{C_{\mathbf{x}_i,h}}\in C^{1,\beta}(\overline{C_{\mathbf{x}_i,h}})$, $j=1,2$, for some $0<\beta<1$, then
\[
\nabla f_1(\mathbf{x}_i)=\nabla f_2(\mathbf{x}_i).
\]
\end{theorem}

\begin{remark}\label{rem:coronal-comparison}
Unlike the homogeneous coronal setting in~\cite{DGLY}, Theorem~\ref{thm:coronal-uniqueness} accommodates divergence-form media, overlapping protrusions, and unknown axes. At a shared apex $\mathbf{x}_0\in X_1\cap X_2$, the leading cone-moment coefficient of $(z\cdot\mathbf v)^{-3}$ in the proof of Lemma~\ref{lem:intro-angle} is the product $f_j(\mathbf{x}_0)\Lambda_{\omega_j}$; after canceling $f_1(\mathbf{x}_0)=f_2(\mathbf{x}_0)=q_0\ne0$, the resulting identity \eqref{eq:comparison-principal-identity} still depends on $\Lambda_\omega=2\pi\sin^2\omega\cos\omega$, which attains a unique maximum at $\omega_*=\arccos(1/\sqrt3)$ and is two-to-one on $(0,\pi/2)\setminus\{\omega_*\}$. Under \eqref{eq:common-apex-source-value}, Lemma~\ref{lem:intro-angle} determines the axis. Since $\Omega_1$ and $\Omega_2$ are of the same type, strict monotonicity of $\Lambda_\omega$ on the corresponding interval in \eqref{eq:intro-angle-branches} then determines the half-opening angle. Moreover, the convexity of $\Omega_B$ and the ray condition \eqref{eq:coronal-ray-condition} ensure that the two local cones at any shared apex lie in a common open half-space (yielding a common direction of exponential decay) and that each protrusion has a unique point farthest from $\Omega_B$.
\end{remark}

\section{Preliminaries}\label{sec:prelim}

This section develops the analytical tools used throughout the proofs. We first reduce vanishing far-field data to a local Cauchy problem at a conic or polyhedral corner via Rellich's lemma and unique continuation (Section~\ref{subsec:cauchy-data}), next establish interior regularity, local growth estimates, and local CGO testing bounds in divergence-form media (Section~\ref{subsec:local-cgo}), and finally derive moment formulas and tail estimates for circular cones and moment limits for polyhedral cones (Section~\ref{subsec:cone-moments}).

\subsection{Unique continuation and the local Cauchy problem}\label{subsec:cauchy-data}

For a nonradiating source, we first show that $u=0$ in $G_\Omega$ even when $a$ jumps across $\partial D$. Under the local exterior condition, this gives zero Cauchy data on the lateral boundary of a conic or polyhedral corner. Remark~\ref{rem:two-source-transmission} records the corresponding formulation for the difference of two fields with identical far-field patterns.

\begin{proposition}\label{prop:local-transmission}
Fix $k>0$ and let $D,\Omega$ be as in Section~\ref{sec:intro}.
Assume that $f$ satisfies \eqref{eq:intro-support} and that $a,c$
satisfy \eqref{eq:intro-background}. Let $u\in H^1_{\mathrm{loc}}(\R^3)$
be the outgoing solution of \eqref{eq:model}. If $u^\infty\equiv0$, then
\[
u=0\qquad\text{in }G_\Omega.
\]
Moreover, if $\Omega$ has a conic corner at $\mathbf{x}_0$ as in
\eqref{eq:intro-germ} and
\[
B_h(\mathbf{x}_0)\setminus\overline{C_h}\subset G_\Omega,
\]
then
\begin{equation}\label{eq:local-transmission}
\begin{cases}
\La u=f & \text{in }C_h,\\
u=a\partial_\nu u=0 & \text{on }\Gamma_h.
\end{cases}
\end{equation}
Here $\nu$ is the outward unit normal to the lateral boundary $\Gamma_h$ from $C_h$.
\end{proposition}

\begin{proof}
Since $a=c=1$ and $f=0$ in $\R^3\setminus\overline D$,
Rellich's lemma~\cite{CK} gives
\[
u=0\qquad\text{in }\R^3\setminus\overline D.
\]
Fix any $x_*\in\partial D$ and choose a ball $V=B_r(x_*)$
disjoint from $\overline\Omega$. Set
\[
V^-:=V\cap D,\qquad V^+:=V\setminus\overline D.
\]
Since $a$ may jump across $\partial D$, it need not satisfy the
Lipschitz condition of \cite[Proposition~2.1]{AS} on $V$.
By the extension theorem for Lipschitz domains~\cite{AF}, we extend
$a|_D$ and truncate the extension to $[a_*,a^*]$ to obtain
\[
\widetilde a\in W^{1,\infty}(V),\qquad
a_*\le\widetilde a\le a^*,\qquad
\widetilde a=a\quad\text{in }V^-.
\]
Since $u=|\nabla u|=0$ in $V^+$, we have
\[
\widetilde a\nabla u=a\nabla u\qquad\text{in }V.
\]
Equation~\eqref{eq:model} and the fact that $f=0$ in $V$ then give
\[
\nabla\!\cdot(\widetilde a\nabla u)+k^2cu=0\qquad\text{in }V.
\]
Applying \cite[Proposition~2.1]{AS} to the real and imaginary parts of $u$
gives $u=0$ in $V$, hence $u=0$ in $V^-$.

Since $\supp f\subseteq\overline\Omega$, we have
\[
\nabla\!\cdot(a\nabla u)+k^2cu=0
\qquad\text{in }G_\Omega\cap D.
\]
Fix $x\in G_\Omega\cap D$. Since $\overline\Omega\Subset D$ and $\R^3\setminus\overline D\subset G_\Omega$, a path in $G_\Omega$ from $x$ to $\R^3\setminus\overline D$ must first exit $D$ at some $x_*\in\partial D\setminus\overline\Omega$. This path connects $x$ within $G_\Omega\cap D$ to the corresponding ball intersection $V^-=B_r(x_*)\cap D\subset G_\Omega\cap D$, on which $u=0$.
Applying \cite[Proposition~2.1]{AS} on the connected component of $x$ in $G_\Omega\cap D$ gives
\[
u=0\qquad\text{in }G_\Omega\cap D.
\]
Together with the exterior vanishing, this yields $u=0$ in $G_\Omega$.

If the additional conic-corner and exterior-inclusion hypotheses hold, then $u=0$ in $B_h(\mathbf{x}_0)\setminus\overline{C_h}$.
Since $u\in H^1_{\mathrm{loc}}(\R^3)$ and $c\in L^\infty(\R^3)$ by \eqref{eq:intro-background}, rewriting \eqref{eq:model} as $\nabla\!\cdot(a\nabla u)=f-k^2cu\in L^2_{\mathrm{loc}}(D)$ with $a|_D\in W^{1,\infty}(D)$ and applying interior elliptic regularity~\cite[Theorem~4.16]{McL} yields $u|_D\in H^2_{\mathrm{loc}}(D)$. Because $\overline{B_h(\mathbf{x}_0)}\subset D$ by \eqref{eq:intro-germ}, it follows that
\[
u\in H^2(B_h(\mathbf{x}_0)),\qquad a\nabla u\in H^1(B_h(\mathbf{x}_0)).
\]
The interior and exterior traces of $u$ and $a\nabla u$ therefore agree across $\Gamma_h$. Since $u=0$ in $B_h(\mathbf{x}_0)\setminus\overline{C_h}$, these exterior traces vanish, and restricting \eqref{eq:model} to $C_h$ gives \eqref{eq:local-transmission}.
\end{proof}

\begin{remark}\label{rem:two-source-transmission}
The proof of Proposition~\ref{prop:local-transmission} requires only
$\supp f\subseteq\overline\Omega$ in place of the support equality in
\eqref{eq:intro-support}. For the two sources in Section~\ref{subsec:local-uniqueness}, set
\[
v=u_1-u_2,\qquad F=f_1-f_2.
\]
By \eqref{eq:two-source-supports}, $\La v=F$ and $F=0$ a.e.\ in $\R^3\setminus(\overline{\Omega_1}\cup\overline{\Omega_2})$, so $\supp F\subseteq\overline{\Omega_1}\cup\overline{\Omega_2}=\overline{\Omega_1\cup\Omega_2}$ (allowing strict inclusion where $f_1=f_2$).
Under \eqref{eq:intro-equal-data}, $v^\infty\equiv0$, so $v=0$ in $G_{\Omega_1\cup\Omega_2}$.
If $\Omega_1\cup\Omega_2$ has a conic corner as in \eqref{eq:intro-germ}
and $B_h(\mathbf{x}_0)\setminus\overline{C_h}\subset G_{\Omega_1\cup\Omega_2}$,
then \eqref{eq:local-transmission} holds with $v,F$ in place of $u,f$.
For a polyhedral corner, Proposition~\ref{prop:local-transmission} and the present remark give \eqref{eq:local-transmission} with $K_h$ in place of $C_h$. Indeed, the same trace argument applies on each face, and the edges have zero surface measure.
\end{remark}

\subsection{Interior growth bounds, local CGO solutions, and testing estimates}\label{subsec:local-cgo}

We next combine interior elliptic regularity (Lemma~\ref{lem:interior-regularity}) with a blow-up rescaling argument to derive sharp vanishing rates near a conic apex (Lemma~\ref{lem:local-growth}), construct local CGO solutions on shrinking balls (Proposition~\ref{prop:cgo}), and establish the resulting asymptotic testing estimate (Lemma~\ref{lem:local-cgo-testing}).

\begin{remark}\label{rem:rigid-motions}
The equation
\[
\La u=f
\]
retains its divergence form under translations and rotations of coordinates when $a,c,u$ and $f$ are expressed in the new coordinates. These transformations also preserve the local geometry of the corners and the coefficient assumptions in \eqref{eq:intro-background}. Throughout Sections~\ref{sec:prelim}--\ref{sec:coronal}, we shall use such translations and rotations without further mention and retain the notation $a,c,u$ and $f$ for the transformed functions. When the origin is placed at the apex $\mathbf{x}_0$ of a corner or at a rim point $p$, we write $B_r:=B_r(0)$ for $r>0$.
\end{remark}

\begin{lemma}\label{lem:interior-regularity}
Let $B_t\Subset B_s$ be concentric balls in $\R^3$ with $0<t<s$.
Suppose that $v\in H^1(B_s)$ satisfies
\[
\nabla\!\cdot(b_1\nabla v)+b_0v=g\qquad\text{in }B_s,
\]
where $b_1\in W^{1,\infty}(B_s)$, $b_1\ge b_*>0$ and $b_0\in L^\infty(B_s)$.
\begin{enumerate}
\item[(i)] If $g\in L^2(B_s)$, then $v\in H^2_{\mathrm{loc}}(B_s)$ and
\[
\norm[H^2(B_t)]{v}
\le C\bigl(\norm[H^1(B_s)]{v}+\norm[L^2(B_s)]{g}\bigr).
\]
\item[(ii)] If $g\in L^\infty(B_s)$, then
\begin{equation}\label{eq:normalized-holder-bound}
\norm[C^{1,1/2}(\overline{B_t})]{v}
\le C\bigl(\norm[L^2(B_s)]{v}+\norm[L^\infty(B_s)]{g}\bigr).
\end{equation}
\end{enumerate}
In \textup{(i)} and \eqref{eq:normalized-holder-bound}, the constant $C$ depends only on $s,t,b_*$,
$\norm[W^{1,\infty}(B_s)]{b_1}$ and $\norm[L^\infty(B_s)]{b_0}$.
\end{lemma}
\begin{proof}
Since $b_1\in W^{1,\infty}(B_s)$ satisfies $b_1\ge b_*>0$, every test function $\phi\in C_c^\infty(B_s)$ satisfies $\phi/b_1\in H^1_0(B_s)$ with $\nabla(\phi/b_1)=b_1^{-1}\nabla\phi-b_1^{-2}\phi\nabla b_1$; testing $\nabla\!\cdot(b_1\nabla v)+b_0v=g$ against $\phi/b_1$ shows that, in the sense of distributions on $B_s$,
\begin{equation}\label{eq:normalized-local}
\Delta v=\frac{g}{b_1}-\frac{\nabla b_1}{b_1}\cdot\nabla v-\frac{b_0}{b_1}v.
\end{equation}
For \textup{(i)}, the bounds $b_1\ge b_*$, $b_1\in W^{1,\infty}(B_s)$ and $b_0\in L^\infty(B_s)$ applied to \eqref{eq:normalized-local} imply $\Delta v\in L^2(B_s)$ with
\[
\norm[L^2(B_s)]{\Delta v}
\le C\bigl(\norm[H^1(B_s)]{v}+\norm[L^2(B_s)]{g}\bigr).
\]
The interior $H^2$ estimate for the Laplacian~\cite[Theorem~4.16]{McL}
gives \textup{(i)}.

For \textup{(ii)}, Caccioppoli's inequality followed by \textup{(i)} on intermediate balls
gives, for $r=(t+s)/2$,
\[
\norm[H^2(B_r)]{v}
\le C\bigl(\norm[L^2(B_s)]{v}+\norm[L^\infty(B_s)]{g}\bigr).
\]
In three dimensions, $H^2(B_r)\hookrightarrow L^\infty(B_r)$ and
$H^1(B_r)\hookrightarrow L^6(B_r)$. Applying $H^1(B_r)\hookrightarrow L^6(B_r)$ to $\nabla v\in H^1(B_r)$ and $H^2(B_r)\hookrightarrow L^\infty(B_r)$ to $v$ gives
\begin{align*}
\norm[L^\infty(B_r)]{v}+\norm[L^6(B_r)]{\nabla v}
&\le C\norm[H^2(B_r)]{v}\\
&\le C\bigl(\norm[L^2(B_s)]{v}+\norm[L^\infty(B_s)]{g}\bigr).
\end{align*}
Since $b_1\in W^{1,\infty}(B_s)$, $b_1\ge b_*>0$ and $b_0\in L^\infty(B_s)$,
taking the $L^6(B_r)$ norm in \eqref{eq:normalized-local} yields
\begin{align*}
\norm[L^6(B_r)]{\Delta v}
&\le C\bigl(\norm[L^6(B_r)]{g}+\norm[L^6(B_r)]{\nabla v}
             +\norm[L^6(B_r)]{v}\bigr)\\
&\le C\bigl(\norm[L^\infty(B_r)]{g}+\norm[L^6(B_r)]{\nabla v}
             +\norm[L^\infty(B_r)]{v}\bigr)\\
&\le C\bigl(\norm[L^2(B_s)]{v}+\norm[L^\infty(B_s)]{g}\bigr).
\end{align*}
As $B_t\Subset B_r$, the interior $W^{2,6}$ estimate for the Laplacian gives
\begin{align*}
\norm[W^{2,6}(B_t)]{v}
&\le C\bigl(\norm[L^6(B_r)]{\Delta v}+\norm[L^6(B_r)]{v}\bigr)\\
&\le C\bigl(\norm[L^2(B_s)]{v}+\norm[L^\infty(B_s)]{g}\bigr).
\end{align*}
Combining this $W^{2,6}(B_t)$ bound with the Sobolev embedding $W^{2,6}(B_t)\hookrightarrow C^{1,1/2}(\overline{B_t})$ (since $1-3/6=1/2$) establishes \eqref{eq:normalized-holder-bound}.
\end{proof}

To analyze the solution near a conic apex $\mathbf{x}_0$ at small scales, we introduce a blow-up rescaling. Suppose that $\overline{B_h(\mathbf{x}_0)}\subset D$ and that $a,c$ satisfy \eqref{eq:intro-background}. After translating $\mathbf{x}_0$ to the origin so that $B_h=B_h(0)\subset D$, for a function $u$ on $B_h$, an exponent $m\in\{0,1\}$ and a parameter $\tau>0$, we set $y=\tau x$ and define on $B_{\tau h}$ the rescaled functions and operator
\begin{equation}\label{eq:local-rescaling}
\begin{gathered}
U_\tau(y)=\tau^{m+2}u(y/\tau),\qquad
a_\tau(y)=a(y/\tau),\qquad c_\tau(y)=c(y/\tau),\\
\La^{(\tau)}:=\nabla_y\!\cdot(a_\tau\nabla_y)+\tau^{-2}k^2c_\tau.
\end{gathered}
\end{equation}
By the chain rule and \eqref{eq:intro-background}, $a_*\le a_\tau\le a^*$ on $B_{\tau h}$ and
\begin{equation}\label{eq:scaled-coefficient-bounds}
\norm[L^\infty(B_{\tau h})]{\nabla_y a_\tau}\le \frac{C}{\tau},\qquad
\norm[L^\infty(B_{\tau h})]{\tau^{-2}k^2c_\tau}\le \frac{C}{\tau^2},
\end{equation}
with $C$ independent of $\tau$. Using Lemma~\ref{lem:interior-regularity} and the rescaled operator $\La^{(\tau)}$, the next lemma shows that a local vanishing rate of $f$ at $\mathbf{x}_0$ forces a higher-order vanishing rate for $u$ and $\nabla u$.

\begin{lemma}\label{lem:local-growth}
Let $\overline{B_h(\mathbf{x}_0)}\subset D$ and let $a,c$ satisfy \eqref{eq:intro-background}.
Let $\Cone=\Cone_{\mathbf{x}_0,\mathbf v,\omega}$ and $C_h$ be as in \eqref{eq:intro-cone}.
Suppose that $u\in H^1(B_h(\mathbf{x}_0))$ and $f\in L^2(B_h(\mathbf{x}_0))$ satisfy, for some $m\in\{0,1\}$,
\begin{equation}\label{eq:local-cone-problem}
\begin{cases}
\La u=f & \text{in }B_h(\mathbf{x}_0),\\
u=f=0 & \text{in }B_h(\mathbf{x}_0)\setminus\overline{C_h},\\
f(x)=O(|x-\mathbf{x}_0|^m) & \text{as }x\to \mathbf{x}_0.
\end{cases}
\end{equation}
Then
\begin{equation}\label{eq:local-growth}
|u(x)|\le C|x-\mathbf{x}_0|^{m+2},\qquad
|\nabla u(x)|\le C|x-\mathbf{x}_0|^{m+1}
\qquad\text{as }x\to \mathbf{x}_0.
\end{equation}
\end{lemma}

\begin{proof}
Translate $\mathbf{x}_0$ to the origin and adopt the rescaled coefficients $a_\tau,c_\tau$ and operator $\La^{(\tau)}$ from \eqref{eq:local-rescaling}.
Fix $\tau_0>\max\{1,2/h\}$. For $\tau\ge\tau_0$, set
\[
M_\tau=\norm[L^\infty(B_{1/\tau})]{u},\qquad S(\tau)=\tau^{m+2}M_\tau.
\]
Lemma~\ref{lem:interior-regularity}(i) and Sobolev embedding give
$u\in C^0_{\mathrm{loc}}(B_h)$, so $M_\tau<\infty$. Suppose, for a contradiction, that
\[
\sup_{j=0,1,\ldots} S(2^j\tau_0)=\infty.
\]
For each integer $n>S(\tau_0)$, define the minimal dyadic scale at which $S$ exceeds $n$ by
\[
\tau_n=\min\{2^j\tau_0:j=0,1,\ldots,\ S(2^j\tau_0)>n\}.
\]
Since $S$ is finite at each fixed scale, $\tau_n\to\infty$. By minimality,
\[
S(\tau_n/2)\le n<S(\tau_n),\qquad
\frac{M_{\tau_n/2}}{M_{\tau_n}}
=2^{m+2}\frac{S(\tau_n/2)}{S(\tau_n)}\le 2^{m+2}.
\]
With $a_n=a_{\tau_n}$ and $c_n=c_{\tau_n}$ as in \eqref{eq:local-rescaling},
set $u_n(y)=u(y/\tau_n)/M_{\tau_n}$. Then
\[
\norm[L^\infty(B_1)]{u_n}=1,\qquad
\norm[L^\infty(B_2)]{u_n}=\frac{M_{\tau_n/2}}{M_{\tau_n}}\le 2^{m+2}.
\]
Since $B_{2/\tau_n}\subset B_h$, we substitute $y=\tau_n x$ and $u(x)=M_{\tau_n}u_n(y)$
into $\La u=f$ in \eqref{eq:local-cone-problem}. Dividing by $\tau_n^2M_{\tau_n}$ gives
\[
\La^{(\tau_n)}u_n
=\nabla_y\!\cdot(a_n\nabla_y u_n)+\tau_n^{-2}k^2c_n u_n
=\frac{f(y/\tau_n)}{\tau_n^2 M_{\tau_n}}\quad\text{in }B_2.
\]
By \eqref{eq:local-cone-problem}, for all sufficiently large $n$ and a.e.\ $y\in B_2$,
$|f(y/\tau_n)|\le C\tau_n^{-m}|y|^m\le 2^m C\tau_n^{-m}$. Hence
\[
\norm[L^\infty(B_2)]{\frac{f(\,\cdot\,/\tau_n)}{\tau_n^2 M_{\tau_n}}}
\le \frac{2^m C}{\tau_n^{m+2}M_{\tau_n}}
=\frac{2^m C}{S(\tau_n)}\le\frac{2^m C}{n}.
\]
By \eqref{eq:intro-background} and \eqref{eq:scaled-coefficient-bounds},
\[
a_n\ge a_*,\qquad
\norm[W^{1,\infty}(B_2)]{a_n}+\norm[L^\infty(B_2)]{\tau_n^{-2}k^2c_n}\le C.
\]
Applying Lemma~\ref{lem:interior-regularity}(ii) with $s=2$ and $t=1$ yields
\[
\norm[C^{1,1/2}(\overline{B_1})]{u_n}
\le C\left(\norm[L^2(B_2)]{u_n}
+\norm[L^\infty(B_2)]{\frac{f(\,\cdot\,/\tau_n)}{\tau_n^2 M_{\tau_n}}}\right)
\le C
\]
with $C$ independent of $n$.

Applying \eqref{eq:normalized-local} with $b_1=a_n$ and $b_0=\tau_n^{-2}k^2c_n$ gives
\[
\Delta_y u_n
=\frac{f(y/\tau_n)}{\tau_n^2 M_{\tau_n}a_n}
-\frac{\nabla_y a_n}{a_n}\cdot\nabla_y u_n
-\frac{k^2c_n}{\tau_n^2a_n}u_n.
\]
Estimating these three terms via \eqref{eq:scaled-coefficient-bounds}, the $L^\infty(B_2)$ bound on $f(\,\cdot\,/\tau_n)/(\tau_n^2 M_{\tau_n})$ and the uniform $C^{1,1/2}(\overline{B_1})$ bound on $u_n$ yields
\[
\norm[L^\infty(B_1)]{\Delta_y u_n}
\le C\left(\frac{1}{n}+\frac{1}{\tau_n}+\frac{1}{\tau_n^2}\right)\longrightarrow 0.
\]
The uniform $C^{1,1/2}$ bound makes $(u_n)$ uniformly bounded and equicontinuous
on $\overline{B_1}$. By the Arzel\`a--Ascoli theorem, along a subsequence,
\[
u_n\longrightarrow u_*\qquad\text{uniformly on }\overline{B_1}.
\]
Passing to the limit $n\to\infty$ in $\Delta_y u_n\to0$ in $L^\infty(B_1)$ and $u_n=0$ on $B_1\setminus\overline{\Cone}$ using the uniform convergence $u_n\to u_*$ on $\overline{B_1}$ gives
\[
\Delta u_*=0\quad\text{in }B_1,\qquad
u_*=0\quad\text{in }B_1\setminus\overline{\Cone}.
\]
Since $B_1\setminus\overline{\Cone}$ is a nonempty open set, the unique continuation
principle for harmonic functions gives $u_*\equiv0$ in $B_1$, contradicting
\[
\norm[L^\infty(B_1)]{u_*}=\lim_{n\to\infty}\norm[L^\infty(B_1)]{u_n}=1.
\]

Consequently,
\[
\sup_{j=0,1,\ldots}S(2^j\tau_0)<\infty.
\]
For $\tau\ge\tau_0$, choose an integer $j\ge0$ such that $2^j\tau_0\le\tau<2^{j+1}\tau_0$.
Since $M_\tau$ is nonincreasing in $\tau$,
\[
S(\tau)=\tau^{m+2}M_\tau
\le (2^{j+1}\tau_0)^{m+2}M_{2^j\tau_0}
=2^{m+2}S(2^j\tau_0)\le C.
\]
Thus $M_\tau\le C\tau^{-m-2}$ for $\tau\ge\tau_0$.
For $x\ne0$ sufficiently close to $0$, take $\tau=(2|x|)^{-1}\ge\tau_0$. Then
\[
|u(x)|\le \norm[L^\infty(B_{2|x|})]{u}=M_\tau\le C|x|^{m+2}.
\]
Including $x=0$ by the continuity of $u$ on $B_h$ establishes the pointwise bound $|u(x)|\le C|x|^{m+2}$ in \eqref{eq:local-growth}.

For the gradient bound, rescaling $\La u=f$ in \eqref{eq:local-cone-problem}
by \eqref{eq:local-rescaling} gives
\[
\La^{(\tau)}U_\tau
=\nabla_y\!\cdot(a_\tau\nabla_y U_\tau)+\tau^{-2}k^2c_\tau U_\tau
=\tau^m f(y/\tau)\qquad\text{in }B_2.
\]
For sufficiently large $\tau$, \eqref{eq:local-cone-problem} and the first bound in
\eqref{eq:local-growth} give
\[
\begin{alignedat}{3}
\norm[L^\infty(B_2)]{U_\tau}
&=\tau^{m+2}\norm[L^\infty(B_{2/\tau})]{u}
&\quad&\le C\tau^{m+2}(2/\tau)^{m+2}
&\quad&\le C,\\
\norm[L^\infty(B_2)]{\tau^m f(\cdot/\tau)}
&=\tau^m\norm[L^\infty(B_{2/\tau})]{f}
&\quad&\le C\tau^m(2/\tau)^m
&\quad&\le C.
\end{alignedat}
\]
Applying Lemma~\ref{lem:interior-regularity}(ii)
with $b_1=a_\tau$ and $b_0=\tau^{-2}k^2c_\tau$ gives
\[
\norm[C^{1,1/2}(\overline{B_1})]{U_\tau}\le C.
\]
Again take $\tau=(2|x|)^{-1}$ for $x\ne0$ sufficiently close to $0$, so that $|\tau x|=1/2$. The chain rule gives
\[
|\nabla u(x)|=\tau^{-m-1}|\nabla_y U_\tau(\tau x)|
\le C|x|^{m+1}.
\]
Since $f$ is bounded in a neighborhood of $0$ by \eqref{eq:local-cone-problem}, Lemma~\ref{lem:interior-regularity}(ii) implies that $u$ is $C^1$ near $0$, so the bound at $x=0$ follows by continuity.
\end{proof}

For each $d\in\mathbb S^2$, define the unit circle
\[
\mathbb S_d:=\{\xi\in\mathbb S^2:\xi\cdot d=0\}.
\]
Unlike homogeneous or constant-density media where global exponentials or global CGO solutions apply, a spatially varying coefficient $a\in W^{1,\infty}(D)$ requires constructing local CGO solutions on shrinking balls $B_{L/\tau}(\mathbf{x}_0)\Subset D$ that freeze $a$ near $\mathbf{x}_0$.

\begin{proposition}\label{prop:cgo}
Let $\overline{B_h(\mathbf{x}_0)}\subset D$ and let $a,c$ satisfy \eqref{eq:intro-background}. Choose
\[
d\in\mathbb S^2,\qquad d^\perp\in\mathbb S_d,\qquad z=d+\ii d^\perp.
\]
Then $z\cdot z=0$. For each fixed $L>0$ and all sufficiently large $\tau$,
we have $B_{L/\tau}(\mathbf{x}_0)\subset B_h(\mathbf{x}_0)$, and the equation
\[
\nabla_x\!\cdot(a\nabla_x w_\tau)+k^2c\,w_\tau=0
\qquad\text{in }B_{L/\tau}(\mathbf{x}_0)
\]
has a local CGO solution of the form
\begin{equation}\label{eq:cgo}
w_\tau(x)=a(x)^{-1/2}e^{-\tau z\cdot(x-\mathbf{x}_0)}\bigl(1+r_\tau(x)\bigr),
\end{equation}
with $r_\tau\in H^1_0(B_{L/\tau}(\mathbf{x}_0))$. In the scaled variable $y=\tau(x-\mathbf{x}_0)$,
\begin{equation}\label{eq:cgo-scaled-remainder}
\norm[H^1(B_L(0))]{r_\tau(\mathbf{x}_0+y/\tau)}=O(\tau^{-1})
\qquad\text{as }\tau\to\infty.
\end{equation}
Equivalently, in the original variables,
\begin{equation}\label{eq:cgo-physical-remainder}
\norm[L^2(B_{L/\tau}(\mathbf{x}_0))]{r_\tau}=O(\tau^{-5/2}),
\qquad
\norm[L^2(B_{L/\tau}(\mathbf{x}_0))]{\nabla r_\tau}=O(\tau^{-3/2}).
\end{equation}
\end{proposition}

\begin{proof}
Translate $\mathbf{x}_0$ to the origin.
Set $y=\tau x$ and use $a_\tau,c_\tau$ and $\La^{(\tau)}$ from \eqref{eq:local-rescaling}. Then
\[
\norm[W^{1,\infty}(B_L)]{a_\tau}
=\norm[L^\infty(B_{L/\tau})]{a}
+\tau^{-1}\norm[L^\infty(B_{L/\tau})]{\nabla a}
\le \norm[W^{1,\infty}(B_h)]{a}.
\]
By \eqref{eq:intro-background}, $a^{\pm1/2}$ are Lipschitz on $B_h$.
Using the chain rule, we obtain
\begin{subequations}\label{eq:cgo-local-bounds}
\begin{equation}\label{eq:cgo-coefficient-bounds}
\begin{gathered}
|a(x)^{\pm1/2}-a(x')^{\pm1/2}|\le C|x-x'|
\qquad (x,x'\in B_h),\\
\norm[W^{1,\infty}(B_L)]{a_\tau^{\pm1/2}}\le C,\qquad
\norm[L^\infty(B_L)]{\nabla_y(a_\tau^{\pm1/2})}\le \frac{C}{\tau}.
\end{gathered}
\end{equation}
For $y\in B_L$, we have $|d\cdot y|\le L$ and
$\nabla_y e^{\pm z\cdot y}=\pm z e^{\pm z\cdot y}$. Thus
\begin{equation}\label{eq:cgo-exponential-bounds}
|e^{\pm z\cdot y}|=e^{\pm d\cdot y}\le e^L,\qquad
\norm[W^{1,\infty}(B_L)]{e^{\pm z\cdot y}}\le Ce^L.
\end{equation}
\end{subequations}

We construct $w_\tau$ by solving
\[
\begin{cases}
\La^{(\tau)}[w_\tau(y/\tau)]=0, & \text{in }B_L,\\[2pt]
w_\tau(y/\tau)=a_\tau(y)^{-1/2}e^{-z\cdot y}, & \text{on }\partial B_L.
\end{cases}
\]
Since $\Delta_y e^{-z\cdot y}=0$, we have
\[
\begin{aligned}
\La^{(\tau)}\bigl[a_\tau^{-1/2}e^{-z\cdot y}\bigr]
&=\nabla_y\!\cdot\bigl[(a_\tau^{1/2}-a(0)^{1/2})\nabla_y e^{-z\cdot y}\bigr]\\
&\quad +\nabla_y\!\cdot\bigl[a_\tau e^{-z\cdot y}\nabla_y(a_\tau^{-1/2})\bigr]
+\tau^{-2}k^2c_\tau a_\tau^{-1/2}e^{-z\cdot y}.
\end{aligned}
\]
Applying \eqref{eq:cgo-coefficient-bounds} with $x=y/\tau$ and $x'=0$,
and using \eqref{eq:cgo-exponential-bounds} and \eqref{eq:intro-background}, we obtain
\[
\begin{gathered}
\norm[L^2(B_L)]{(a_\tau^{1/2}-a(0)^{1/2})\nabla_y e^{-z\cdot y}}
=O(\tau^{-1}),\quad
\norm[L^2(B_L)]{a_\tau e^{-z\cdot y}\nabla_y(a_\tau^{-1/2})}
=O(\tau^{-1}),\\[2pt]
\norm[L^2(B_L)]{\tau^{-2}k^2c_\tau a_\tau^{-1/2}e^{-z\cdot y}}
=O(\tau^{-2}).
\end{gathered}
\]
Hence
\[
\norm[H^{-1}(B_L)]{\La^{(\tau)}\bigl[a_\tau^{-1/2}e^{-z\cdot y}\bigr]}
=O(\tau^{-1}).
\]

The Dirichlet problem for $w_\tau(y/\tau)$ is equivalent to
\[
\begin{cases}
-\La^{(\tau)}\bigl[w_\tau(y/\tau)-a_\tau^{-1/2}e^{-z\cdot y}\bigr]
=\La^{(\tau)}\bigl[a_\tau^{-1/2}e^{-z\cdot y}\bigr], & \text{in }B_L,\\[2pt]
w_\tau(y/\tau)-a_\tau^{-1/2}e^{-z\cdot y}=0, & \text{on }\partial B_L.
\end{cases}
\]
For fixed $L$ and all sufficiently large $\tau$, the form associated with $-\La^{(\tau)}$
is uniformly coercive. Indeed, for every $\phi\in H^1_0(B_L)$, \eqref{eq:intro-background}
and the Poincar\'e inequality give
\[
\int_{B_L}\bigl(a_\tau|\nabla_y\phi|^2-\tau^{-2}k^2c_\tau|\phi|^2\bigr)\,\dd y
\ge \frac{a_*}{2}\norm[L^2(B_L)]{\nabla_y\phi}^2
\ge C\norm[H^1(B_L)]{\phi}^2.
\]
The Lax--Milgram theorem therefore determines the difference uniquely in $H^1_0(B_L)$ and gives
\[
\norm[H^1(B_L)]{w_\tau(y/\tau)-a_\tau^{-1/2}e^{-z\cdot y}}
\le C\norm[H^{-1}(B_L)]{\La^{(\tau)}\bigl[a_\tau^{-1/2}e^{-z\cdot y}\bigr]}
=O(\tau^{-1}).
\]

Solving \eqref{eq:cgo} for the remainder gives
\[
r_\tau(y/\tau)=a_\tau^{1/2}e^{z\cdot y}
\bigl(w_\tau(y/\tau)-a_\tau^{-1/2}e^{-z\cdot y}\bigr).
\]
By \eqref{eq:cgo-local-bounds},
\[
\norm[W^{1,\infty}(B_L)]{a_\tau^{1/2}e^{z\cdot y}}
\le C\norm[W^{1,\infty}(B_L)]{a_\tau^{1/2}}
     \norm[W^{1,\infty}(B_L)]{e^{z\cdot y}}
\le Ce^L.
\]
Thus $r_\tau(y/\tau)\in H^1_0(B_L)$ and, for fixed $L$, the product rule yields
\[
\norm[H^1(B_L)]{r_\tau(y/\tau)}
\le Ce^L\norm[H^1(B_L)]{w_\tau(y/\tau)-a_\tau^{-1/2}e^{-z\cdot y}}
=O(\tau^{-1}),
\]
which proves \eqref{eq:cgo-scaled-remainder}.
\end{proof}

Pairing the interior growth bounds of Lemma~\ref{lem:local-growth} with the local CGO solutions of Proposition~\ref{prop:cgo} yields the main asymptotic testing estimate at a conic apex.

\begin{lemma}\label{lem:local-cgo-testing}
With the notation and assumptions of Lemma~\ref{lem:local-growth}, fix $0<L_0<L$.
For all sufficiently large $\tau$,
\[
B_{L_0/\tau}(\mathbf{x}_0)\Subset B_{L/\tau}(\mathbf{x}_0)\Subset B_h(\mathbf{x}_0),
\qquad C_{L_0/\tau}\subset C_h.
\]
Let $z=d+\ii d^\perp$ be as in Proposition~\ref{prop:cgo} and assume that, for some $\gamma>0$,
\begin{equation}\label{eq:strict-cone-decay}
\operatorname{Re}\bigl(z\cdot(x-\mathbf{x}_0)\bigr)=d\cdot(x-\mathbf{x}_0)\ge\gamma|x-\mathbf{x}_0|
\qquad(x\in\overline{\Cone}).
\end{equation}
Then, as $\tau\to\infty$,
\begin{equation}\label{eq:cgo-integral-estimates}
\left|\int_{C_{L_0/\tau}}f(x)e^{-\tau z\cdot(x-\mathbf{x}_0)}\,\dd x\right|
\le C\tau^{-m-3}(1+L_0)^{m+4}e^{-\gamma L_0}+O(\tau^{-m-4}).
\end{equation}
Here $C$ is independent of $L$, $L_0$ and $\tau$, while the implicit constant in the remainder may depend on $L$ and $L_0$.
\end{lemma}

\begin{proof}
Translate $\mathbf{x}_0$ to the origin and take the CGO solution $w_\tau$ in $B_{L/\tau}$
from Proposition~\ref{prop:cgo} with phase $z$. Applying Lemma~\ref{lem:interior-regularity}(i) to
\eqref{eq:local-cone-problem} and the equation in Proposition~\ref{prop:cgo} gives
$u,w_\tau\in H^2(B_{L_0/\tau})$.
Define the spherical cap $S_{L_0/\tau}:=\partial C_{L_0/\tau}\cap\partial B_{L_0/\tau}$ as in \eqref{eq:cone-boundaries}. Since $u=f=0$ in $B_{L_0/\tau}\setminus\overline{C_{L_0/\tau}}$ by \eqref{eq:local-cone-problem}, Green's second identity on $B_{L_0/\tau}$ reduces to
\begin{equation}\label{eq:cgo-testing-identity}
\int_{C_{L_0/\tau}}fw_\tau\,\dd x
=\int_{S_{L_0/\tau}}a\bigl(w_\tau\partial_\nu u-u\partial_\nu w_\tau\bigr)\,\dd S.
\end{equation}
Here $\nu=x/|x|$ is the outward unit normal.

Set $q_\tau=w_\tau-a(0)^{-1/2}e^{-\tau z\cdot x}$. By \eqref{eq:cgo},
\[
q_\tau=\bigl(a^{-1/2}-a(0)^{-1/2}+a^{-1/2}r_\tau\bigr)e^{-\tau z\cdot x}.
\]
Using \eqref{eq:local-cone-problem}, \eqref{eq:cgo-coefficient-bounds} with $x'=0$ and the volumes of the two balls, we obtain
\begin{align*}
\norm[L^2(C_{L_0/\tau})]{f}
&\le C(L_0/\tau)^m|B_{L_0/\tau}|^{1/2}
\le C(L_0/\tau)^{m+3/2},\\
\norm[L^2(B_{L/\tau})]{a^{-1/2}-a(0)^{-1/2}}
&\le C(L/\tau)|B_{L/\tau}|^{1/2}
\le C(L/\tau)^{5/2}.
\end{align*}
By \eqref{eq:cgo-physical-remainder} and \eqref{eq:cgo-exponential-bounds} with $y=\tau x$,
\[
\norm[L^2(B_{L/\tau})]{q_\tau}
\le Ce^L\bigl(\norm[L^2(B_{L/\tau})]{a^{-1/2}-a(0)^{-1/2}}
+\norm[L^2(B_{L/\tau})]{r_\tau}\bigr)
=O(\tau^{-5/2}).
\]
The Cauchy--Schwarz inequality now gives
\[
\left|\int_{C_{L_0/\tau}} f q_\tau\,\dd x\right|
\le \norm[L^2(C_{L_0/\tau})]{f}\norm[L^2(B_{L/\tau})]{q_\tau}
=O(\tau^{-m-4}).
\]
Substituting $w_\tau=a(0)^{-1/2}e^{-\tau z\cdot x}+q_\tau$ on both sides of
\eqref{eq:cgo-testing-identity}, we obtain
\[
\begin{gathered}
a(0)^{-1/2}\int_{C_{L_0/\tau}}f(x)e^{-\tau z\cdot x}\,\dd x
=J_1+J_2+J_3+J_4+O(\tau^{-m-4}),\\[2pt]
\begin{alignedat}{2}
J_1&=a(0)^{-1/2}\int_{S_{L_0/\tau}}a e^{-\tau z\cdot x}\partial_\nu u\,\dd S,
&\qquad J_2&=-a(0)^{-1/2}\int_{S_{L_0/\tau}}a u\,\partial_\nu(e^{-\tau z\cdot x})\,\dd S,\\
J_3&=\int_{S_{L_0/\tau}}a q_\tau\partial_\nu u\,\dd S,
& J_4&=-\int_{S_{L_0/\tau}}a u\,\partial_\nu q_\tau\,\dd S.
\end{alignedat}
\end{gathered}
\]
On $S_{L_0/\tau}$, \eqref{eq:local-growth} and \eqref{eq:strict-cone-decay} give
\[
\begin{alignedat}{2}
|u|&\le C(L_0/\tau)^{m+2}, &\qquad |\partial_\nu u|&\le C(L_0/\tau)^{m+1},\\
|e^{-\tau z\cdot x}|&\le e^{-\gamma L_0}, & |\partial_\nu(e^{-\tau z\cdot x})|&\le C\tau e^{-\gamma L_0}.
\end{alignedat}
\]
Since $|S_{L_0/\tau}|\le 4\pi(L_0/\tau)^2$, we obtain
\[
\begin{alignedat}{2}
|J_1|&\le C(L_0/\tau)^{m+3}e^{-\gamma L_0},
&\qquad |J_2|&\le C\tau(L_0/\tau)^{m+4}e^{-\gamma L_0},\\
|J_3|&\le C(L_0/\tau)^{m+3}\norm[L^\infty(S_{L_0/\tau})]{q_\tau},
& |J_4|&\le C(L_0/\tau)^{m+4}\norm[L^\infty(S_{L_0/\tau})]{\partial_\nu q_\tau},
\end{alignedat}
\]
where $C$ is independent of $L$, $L_0$ and $\tau$.

It remains to bound $q_\tau$ and $\partial_\nu q_\tau$ on $S_{L_0/\tau}$.
Since $\La w_\tau=0$ and $\Delta e^{-\tau z\cdot x}=0$,
\[
\La q_\tau
=a(0)^{-1/2}e^{-\tau z\cdot x}
  \bigl(\tau\nabla a\cdot z-k^2c\bigr)
\qquad\text{in }B_{L/\tau}.
\]
With $y=\tau x$ and $Q_\tau(y)=q_\tau(y/\tau)$, \eqref{eq:local-rescaling} gives
\[
\La^{(\tau)}Q_\tau=g_\tau\quad\text{in }B_L,\qquad
g_\tau(y)=a(0)^{-1/2}e^{-z\cdot y}
\bigl(\nabla_y a_\tau\cdot z-\tau^{-2}k^2c_\tau\bigr).
\]
The $L^2$ bound for $q_\tau$, \eqref{eq:scaled-coefficient-bounds} and \eqref{eq:cgo-exponential-bounds} yield
\begin{align*}
\norm[L^2(B_L)]{Q_\tau}
&=\tau^{3/2}\norm[L^2(B_{L/\tau})]{q_\tau}=O(\tau^{-1}),\\
\norm[L^\infty(B_L)]{g_\tau}
&\le Ce^L\bigl(\norm[L^\infty(B_L)]{\nabla_y a_\tau}
+\tau^{-2}k^2\norm[L^\infty(B_L)]{c_\tau}\bigr)=O(\tau^{-1}).
\end{align*}
By \eqref{eq:intro-background} and \eqref{eq:scaled-coefficient-bounds}, Lemma~\ref{lem:interior-regularity}(ii)
applies with $b_1=a_\tau$ and $b_0=\tau^{-2}k^2c_\tau$ uniformly in $\tau$.
Taking $s=L$ and $t=L_0$ in \eqref{eq:normalized-holder-bound}, we obtain
\[
\norm[C^{1,1/2}(\overline{B_{L_0}})]{Q_\tau}
\le C_{L,L_0}\bigl(\norm[L^2(B_L)]{Q_\tau}+\norm[L^\infty(B_L)]{g_\tau}\bigr)
=O(\tau^{-1}).
\]
Since $q_\tau(x)=Q_\tau(\tau x)$, on $S_{L_0/\tau}$ we have
\[
|q_\tau(x)|\le \frac{C_{L,L_0}}{\tau},\qquad
|\partial_\nu q_\tau(x)|\le \tau|\nabla_y Q_\tau(\tau x)|\le C_{L,L_0},
\]
where $C_{L,L_0}$ depends on $L$ and $L_0$ (unlike the constant $C$ in \eqref{eq:cgo-integral-estimates}).
Substitution into the bounds for $J_3$ and $J_4$ gives
\[
|J_3|+|J_4|
\le CC_{L,L_0}(L_0/\tau)^{m+3}\bigl(\tau^{-1}+L_0/\tau\bigr)
=O(\tau^{-m-4}),
\]
absorbing the $(L,L_0)$-dependent prefactor into the $O(\tau^{-m-4})$ remainder.
Combining this $|J_3|+|J_4|$ bound with the bounds for $J_1$ and $J_2$ and multiplying by
$a(0)^{1/2}$ gives \eqref{eq:cgo-integral-estimates}.
\end{proof}

\begin{remark}\label{rem:shrinking-cgo-method}
In contrast to the global harmonic or spherical-wave test functions used in homogeneous media~\cite{Bla,DGLY} and the two-dimensional constant-density CGO constructions in~\cite{HL}, the shrinking-ball CGO solutions $w_\tau(x)=a(x)^{-1/2}e^{-\tau z\cdot(x-\mathbf{x}_0)}(1+r_\tau(x))$ of Proposition~\ref{prop:cgo} are constructed locally via Lax--Milgram in $B_{L/\tau}(\mathbf{x}_0)$. Furthermore, introducing two radii $0<L_0<L$ in Lemma~\ref{lem:local-cgo-testing} decouples the exponential decay $e^{-\gamma L_0}$ on $S_{L_0/\tau}$ (with $C$ independent of $L$ and $L_0$) from the $O(\tau^{-m-4})$ remainder depending on $(L,L_0)$, allowing us to send $\tau\to\infty$ first and $L_0\to\infty$ second.
\end{remark}

\subsection{Exponential integrals over circular and polyhedral cones}\label{subsec:cone-moments}

To extract algebraic relations on the Taylor coefficients of $f$ from Lemma~\ref{lem:local-cgo-testing}, we compute the Laplace-type exponential moments of order zero and one over infinite circular cones, for both arbitrary admissible directions $d$ of exponential decay satisfying \eqref{eq:strict-cone-decay} and the cone axis $d=\mathbf v$, along with the truncation and tail estimates needed to pass from $C_{L_0/\tau}$ to $\Cone$. For a polyhedral cone, Lemma~\ref{lem:polyhedral-moments} gives the limiting behavior of the two moments for a family of phases associated with each edge.

\begin{lemma}\label{lem:moments}
Let $\Cone=\Cone_{0,\mathbf v,\omega}$ be as in \eqref{eq:intro-cone} and let $z$ be as in
Proposition~\ref{prop:cgo}. Assume \eqref{eq:strict-cone-decay} with $\mathbf{x}_0=0$.
Then, for every $\tau>0$,
\begin{equation}\label{eq:cone-arbitrary-axis}
\int_{\Cone}e^{-\tau z\cdot x}\,\dd x
=\frac{\tau^{-3}\Lambda_\omega}{(z\cdot\mathbf v)^3},
\qquad \Lambda_\omega:=2\pi\sin^2\omega\cos\omega.
\end{equation}
In particular, if $d=\mathbf v$, then
\begin{equation}\label{eq:first-moment}
\int_{\Cone}e^{-\tau z\cdot x}\,\dd x=\tau^{-3}\Lambda_\omega,\qquad
\int_{\Cone}x e^{-\tau z\cdot x}\,\dd x=\tau^{-4}M_\omega(d^\perp),
\end{equation}
where
\[
M_\omega(d^\perp):=3\Lambda_\omega
\bigl(\cos^2\omega\,\mathbf v-\ii\sin^2\omega\,d^\perp\bigr).
\]

For any $z$ as in the first assertion, $L_0>0$, $m\in\{0,1\}$ and $0<\beta<1$, we have
\begin{equation}\label{eq:cone-moment-tail}
\begin{aligned}
\int_{C_{L_0/\tau}} |x|^{m+\beta}|e^{-\tau z\cdot x}|\,\dd x
&\le C\tau^{-m-3-\beta},\\
\int_{\Cone\setminus B_{L_0/\tau}} |x|^m|e^{-\tau z\cdot x}|\,\dd x
&\le C\tau^{-m-3}(1+L_0)^{m+2}e^{-\gamma L_0},
\end{aligned}
\end{equation}
where $C$ is independent of $L_0$ and $\tau$.
\end{lemma}

\begin{proof}
In \cite[Proposition~1.3, (1.20) and (1.23)--(1.24)]{Ikehata}, take $p=0$, $n=-\mathbf v$,
half-opening angle $\omega$ and complex direction $-z$.
Let $\alpha$ be the angle between $d$ and $\mathbf v$. By \eqref{eq:strict-cone-decay}, $d\cdot\mathbf v\ge\gamma>0$, so $\alpha<\pi/2$. The largest angle between $d$ and a ray of $\overline{\Cone}$ is $\alpha+\omega$. Thus \eqref{eq:strict-cone-decay} gives
\[
0<\gamma\le\cos(\alpha+\omega).
\]
Hence $\alpha<\pi/2-\omega$, which gives the required inequality $d\cdot\mathbf v=\cos\alpha>\sin\omega$.
For the fixed axial height $\delta'>0$ in that reference and any $\tau>0$, the substitution $y=(s/\tau)x$ gives
\[
s^3\int_{\Cone\cap\{x\cdot\mathbf v<\delta'\}}e^{-s z\cdot x}\,\dd x
=\tau^3\int_{\Cone\cap\{y\cdot\mathbf v<s\delta'/\tau\}}e^{-\tau z\cdot y}\,\dd y.
\]
Since $|e^{-\tau z\cdot y}|\le e^{-\gamma\tau|y|}\in L^1(\Cone)$ by \eqref{eq:strict-cone-decay}, letting $s\to\infty$ and applying dominated convergence gives
\[
\frac{\Lambda_\omega}{(z\cdot\mathbf v)^3}
=\lim_{s\to\infty}s^3
 \int_{\Cone\cap\{x\cdot\mathbf v<\delta'\}}e^{-s z\cdot x}\,\dd x
=\tau^3\int_{\Cone}e^{-\tau z\cdot y}\,\dd y,
\]
which proves \eqref{eq:cone-arbitrary-axis}.

Now let $d=\mathbf v$. Then $z\cdot\mathbf v=1$.
Differentiating \eqref{eq:cone-arbitrary-axis} in $\tau$ gives
\[
\int_{\Cone}(z\cdot x)e^{-\tau z\cdot x}\,\dd x
=-\frac{\dd}{\dd\tau}(\tau^{-3}\Lambda_\omega)=3\tau^{-4}\Lambda_\omega.
\]
Set $P_\omega(x)=(\mathbf v\cdot x)^2-\cos^2\omega\,|x|^2$.
Since $z\cdot\mathbf v=1$ and $z\cdot z=0$, we compute
\[
z\cdot\nabla P_\omega(x)=2(\mathbf v\cdot x-\cos^2\omega\,z\cdot x),\qquad
z\cdot\nabla\bigl(P_\omega e^{-\tau z\cdot x}\bigr)=\bigl(z\cdot\nabla P_\omega\bigr)e^{-\tau z\cdot x}.
\]
Since $P_\omega=0$ on $\partial\Cone$, integrating by parts on the truncated cone $\Cone\cap B_R$ ($R>0$) yields
\[
\frac12\int_{\Cone\cap B_R}z\cdot\nabla(P_\omega e^{-\tau z\cdot x})\,\dd x
=\frac12\int_{\Cone\cap\partial B_R}(z\cdot\nu)P_\omega(x)e^{-\tau z\cdot x}\,\dd S(x)
=O(R^4 e^{-\gamma\tau R}),
\]
by \eqref{eq:strict-cone-decay} and $|P_\omega(x)|\le R^2$ on $\partial B_R$. Letting $R\to\infty$ gives
\[
0=\frac12\int_{\Cone}z\cdot\nabla(P_\omega e^{-\tau z\cdot x})\,\dd x
=\int_{\Cone}(\mathbf v\cdot x-\cos^2\omega\,z\cdot x)e^{-\tau z\cdot x}\,\dd x.
\]
Using $z=\mathbf v+\ii d^\perp$, we conclude that
\begin{align*}
\int_{\Cone}(\mathbf v\cdot x)e^{-\tau z\cdot x}\,\dd x
=3\tau^{-4}\Lambda_\omega\cos^2\omega,\quad
\int_{\Cone}(d^\perp\cdot x)e^{-\tau z\cdot x}\,\dd x
=-3\ii\tau^{-4}\Lambda_\omega\sin^2\omega.
\end{align*}
Reflection across the plane spanned by $\mathbf v$ and $d^\perp$ leaves
$\Cone$ and $z\cdot x$ unchanged but reverses the sign of
$(\mathbf v\times d^\perp)\cdot x$. Thus the component along
$\mathbf v\times d^\perp$ vanishes, proving \eqref{eq:first-moment}.

To prove \eqref{eq:cone-moment-tail}, write $x=t\xi$ with $t=|x|$ and
$\xi\in\Cone\cap\mathbb S^2$. Since $\dd x=t^2\,\dd t\,\dd S(\xi)$ and
$|e^{-\tau z\cdot x}|\le e^{-\gamma\tau t}$ by \eqref{eq:strict-cone-decay},
it suffices to estimate the radial integrals. For the first, we have
\[
\int_0^{L_0/\tau}t^{m+2+\beta}e^{-\gamma\tau t}\,\dd t
\le \int_0^\infty t^{m+2+\beta}e^{-\gamma\tau t}\,\dd t
=\frac{\Gamma(m+3+\beta)}{(\gamma\tau)^{m+3+\beta}}.
\]
For the second, the substitution $s=\gamma\tau t$ and the formulas for the upper
incomplete gamma function in~\cite[(8.2.2), (8.4.8) and (8.4.11)]{DLMF} give
\begin{align*}
\int_{L_0/\tau}^\infty t^{m+2}e^{-\gamma\tau t}\,\dd t
&=\frac{\Gamma(m+3,\gamma L_0)}{(\gamma\tau)^{m+3}}
=\frac{(m+2)!\,e^{-\gamma L_0}}{(\gamma\tau)^{m+3}}
\sum_{j=0}^{m+2}\frac{(\gamma L_0)^j}{j!}\\
&\le C\tau^{-m-3}(1+L_0)^{m+2}e^{-\gamma L_0},
\end{align*}
where the last inequality follows from $L_0^j\le(1+L_0)^{m+2}$
for $0\le j\le m+2$. The constant $C$ is independent of $L_0$ and $\tau$.
\end{proof}

Let $\mathcal K:=\mathcal K_{0,w_1,\ldots,w_n}$ be a polyhedral corner with vertex at the origin as in Section~\ref{subsec:conic-geometry}. Let $z=d+\ii d^\perp$ be as in Proposition~\ref{prop:cgo} with $d\cdot x>0$ on $\overline{\mathcal K}\setminus\{0\}$. Write
\[
A_{\mathcal K}(z):=\int_{\mathcal K}e^{-z\cdot x}\,\dd x,\qquad
M_{\mathcal K}(z):=\int_{\mathcal K}x e^{-z\cdot x}\,\dd x.
\]
We adapt the argument for the zeroth moment in~\cite[Lemma~3.5]{BLpoly} to isolate the component of the first moment along a prescribed edge.

\begin{lemma}\label{lem:polyhedral-moments}
Fix an edge direction $w$ of $\mathcal K$ and cyclically relabel the edges so that $w=w_1$. Let $d_0\in\mathbb S^2$ satisfy
\[
d_0\cdot w=0,\qquad d_0\cdot w_j>0\quad(2\le j\le n).
\]
For $t\ge0$, set
\[
d_t:=\frac{d_0+tw}{\sqrt{1+t^2}},\qquad
d^\perp:=d_0\times w,\qquad z_t:=d_t+\ii d^\perp.
\]
For all sufficiently small $t>0$, $d_t\cdot x>0$ on $\overline{\mathcal K}\setminus\{0\}$. As $t\downarrow0$, $z_t\cdot w\to0$ and, for some constant $\lambda_w\ne0$,
\begin{equation}\label{eq:edge-moment-limits}
(z_t\cdot w)A_{\mathcal K}(z_t)\longrightarrow\lambda_w,\qquad
(z_t\cdot w)^2 M_{\mathcal K}(z_t)\longrightarrow\lambda_w w.
\end{equation}
\end{lemma}

\begin{proof}
Let $T$ be the open cone generated by $w=w_1$ and the two adjacent edge directions $w_2,w_n$. For $z\in\mathbb C^3$ with $\operatorname{Re}(z\cdot w_j)>0$ for $j\in\{1,2,n\}$, the proof of~\cite[Lemma~3.5]{BLpoly} gives
\[
A_T(z)=\int_T e^{-z\cdot x}\,\dd x
=\frac{|\det(w,w_2,w_n)|}{(z\cdot w)(z\cdot w_2)(z\cdot w_n)}.
\]
Differentiating under the integral sign gives
\begin{align*}
M_T(z)&=\int_T x e^{-z\cdot x}\,\dd x=-\nabla_z A_T(z)\\
&=A_T(z)\left(\frac{w}{z\cdot w}+\frac{w_2}{z\cdot w_2}+\frac{w_n}{z\cdot w_n}\right).
\end{align*}

We estimate the contribution from $\mathcal K\setminus T$ as in the proof of~\cite[Lemma~3.5]{BLpoly}. By construction, $d_t\in\mathbb S^2$ and $d^\perp\in\mathbb S_{d_t}$. Since $d_t\to d_0$ as $t\downarrow0$, for all sufficiently small $t>0$ we have
\[
z_t\cdot w=\frac{t}{\sqrt{1+t^2}}>0,\qquad
d_t\cdot w_j\ge\gamma_w:=\tfrac12\min_{2\le\ell\le n}d_0\cdot w_\ell>0
\quad(2\le j\le n).
\]
Thus $d_t\cdot x>0$ on $\overline{\mathcal K}\setminus\{0\}$. Every $x\in\mathcal K\setminus T$ is a nonnegative linear combination of $w_2,\ldots,w_n$, so $d_t\cdot x\ge\gamma_w|x|$. Hence
\[
|A_{\mathcal K}(z_t)-A_T(z_t)|+|M_{\mathcal K}(z_t)-M_T(z_t)|
\le\int_{\R^3}(1+|x|)e^{-\gamma_w|x|}\,\dd x<\infty.
\]

As $t\downarrow0$, $z_t\cdot w\to0$ while $z_t\cdot w_j\to z_0\cdot w_j\ne0$ for $j=2,n$. Substituting $z=z_t$ into the formulas for $A_T$ and $M_T$, we obtain
\begin{align*}
(z_t\cdot w)A_{\mathcal K}(z_t)
&=(z_t\cdot w)A_T(z_t)+O(t)
\to\lambda_w:=\frac{|\det(w,w_2,w_n)|}{(z_0\cdot w_2)(z_0\cdot w_n)}\ne0,\\
(z_t\cdot w)^2M_{\mathcal K}(z_t)
&=(z_t\cdot w)^2M_T(z_t)+O(t^2)\\
&=(z_t\cdot w)A_T(z_t)
\left(w+\sum_{j\in\{2,n\}}\frac{z_t\cdot w}{z_t\cdot w_j}w_j\right)+O(t^2)
\to\lambda_w w.
\end{align*}
\end{proof}

\section{Vanishing, radiation, and uniqueness for sources with corners}\label{sec:compatibility}

Combining the local Cauchy formulation of Proposition~\ref{prop:local-transmission} and Remark~\ref{rem:two-source-transmission} with the CGO testing bound of Lemma~\ref{lem:local-cgo-testing} and the moment formulas in Lemmas~\ref{lem:moments} and~\ref{lem:polyhedral-moments}, we obtain the vanishing results at conic and polyhedral corners in Lemma~\ref{lem:local-vanishing}. Corollary~\ref{cor:jet-equality} gives the corresponding result for the difference of two sources. These results then yield Theorem~\ref{thm:nonradiating-apex}, Corollary~\ref{cor:conic-radiation}, and Theorem~\ref{thm:local-support-uniqueness}. We then use the vanishing property at polyhedral corners to prove Theorem~\ref{thm:polyhedral-uniqueness}.

\begin{lemma}\label{lem:local-vanishing}
Let $C_h$ be as in \eqref{eq:intro-cone}, with $\overline{B_h(\mathbf{x}_0)}\subset D$,
and let $\Gamma_h$ be as in \eqref{eq:cone-boundaries}. Assume \eqref{eq:intro-background}
for $a,c$ and suppose that $u\in H^1(C_h)$ satisfies \eqref{eq:local-transmission}.
If $f|_{C_h}\in C^{0,\beta}(\overline{C_h})$ for some $0<\beta<1$, then $f(\mathbf{x}_0)=0$.
If $f|_{C_h}\in C^{1,\beta}(\overline{C_h})$, then
\begin{equation}\label{eq:intro-local-vanishing}
f(\mathbf{x}_0)=0,\qquad \nabla f(\mathbf{x}_0)=0.
\end{equation}
Both conclusions remain valid for $K_h$ in place of $C_h$.
\end{lemma}

\begin{proof}
Translate $\mathbf{x}_0$ to the origin and write $\Cone=\Cone_{0,\mathbf v,\omega}$. On $B_h$, set
\[
\widetilde u(x)=
\begin{cases}
u(x), & x\in C_h,\\
0, & x\in B_h\setminus C_h,
\end{cases}
\qquad
\widetilde f(x)=
\begin{cases}
f(x), & x\in C_h,\\
0, & x\in B_h\setminus C_h.
\end{cases}
\]
Because $u\in H^1(C_h)$ has vanishing trace $u=0$ on $\Gamma_h$, its zero extension satisfies $\widetilde u\in H^1(B_h)$. Moreover, $\nabla\!\cdot(a\nabla u)=f-k^2cu\in L^2(C_h)$ implies $a\nabla u\in H(\mathrm{div};C_h)$. Testing against any $\phi\in C_c^\infty(B_h)$ and integrating by parts on $C_h$, we see that the condition $a\partial_\nu u=0$ in $H^{-1/2}(\Gamma_h)$ cancels the boundary term on $\Gamma_h$, yielding
\[
\La\widetilde u=\widetilde f\qquad\text{in }B_h.
\]

Fix $L_0>0$ and set $L:=L_0+1$. In Proposition~\ref{prop:cgo}, take $d=\mathbf v$ and let $d^\perp\in\mathbb S_d$ be arbitrary.
Then \eqref{eq:intro-cone} gives \eqref{eq:strict-cone-decay} with $\gamma=\cos\omega$.
We apply Lemma~\ref{lem:local-cgo-testing} to $\widetilde u$ and $\widetilde f$.

First suppose that $f|_{C_h}\in C^{0,\beta}(\overline{C_h})$.
Then $\widetilde f(x)=f(0)+O(|x|^\beta)$ in $C_h$.
Extending the constant term to the full cone, we obtain
\[
\int_{C_{L_0/\tau}}\widetilde f(x)e^{-\tau z\cdot x}\,\dd x=I_0+I_1+I_2,
\]
where, by \eqref{eq:first-moment},
\begin{align*}
I_0&=f(0)\int_{\Cone}e^{-\tau z\cdot x}\,\dd x
    =\tau^{-3}f(0)\Lambda_\omega,\\
I_1&=\int_{C_{L_0/\tau}}
    \bigl(\widetilde f(x)-f(0)\bigr)e^{-\tau z\cdot x}\,\dd x,\qquad
I_2=-f(0)\int_{\Cone\setminus B_{L_0/\tau}}e^{-\tau z\cdot x}\,\dd x.
\end{align*}
The H\"older bound and \eqref{eq:cone-moment-tail} with $m=0$ give
\[
|I_1|\le C\int_{C_{L_0/\tau}} |x|^\beta |e^{-\tau z\cdot x}|\,\dd x
\le C\tau^{-3-\beta},\qquad
|I_2|\le C\tau^{-3}(1+L_0)^2e^{-\gamma L_0}.
\]
Applying \eqref{eq:cgo-integral-estimates} with $m=0$ and multiplying by $\tau^3$ yields
\[
|f(0)\Lambda_\omega|
\le C(1+L_0)^4e^{-\gamma L_0}+O(\tau^{-1}+\tau^{-\beta}),
\]
where $C$ is independent of $L$, $L_0$ and $\tau$.
For fixed $L_0>0$ (with $L=L_0+1$), first letting $\tau\to\infty$ eliminates the $O(\tau^{-1}+\tau^{-\beta})$ term, and then letting $L_0\to\infty$ gives $f(0)\Lambda_\omega=0$.
Since $\Lambda_\omega>0$, we obtain $f(0)=0$.

Now assume $f|_{C_h}\in C^{1,\beta}(\overline{C_h})$. Since $f(0)=0$, \eqref{eq:intro-source-expansion} gives
$\widetilde f(x)=\nabla f(0)\cdot x+O(|x|^{1+\beta})$ in $C_h$. Thus
\[
\int_{C_{L_0/\tau}}\widetilde f(x)e^{-\tau z\cdot x}\,\dd x=I_3+I_4+I_5,
\]
where, by \eqref{eq:first-moment},
\begin{align*}
I_3&=\int_{\Cone}(\nabla f(0)\cdot x)e^{-\tau z\cdot x}\,\dd x
    =\tau^{-4}\nabla f(0)\cdot M_\omega(d^\perp),\\
I_4&=\int_{C_{L_0/\tau}}
    \bigl(\widetilde f(x)-\nabla f(0)\cdot x\bigr)e^{-\tau z\cdot x}\,\dd x,\qquad
I_5=-\int_{\Cone\setminus B_{L_0/\tau}}
    (\nabla f(0)\cdot x)e^{-\tau z\cdot x}\,\dd x.
\end{align*}
The expansion and \eqref{eq:cone-moment-tail} with $m=1$ give
\[
|I_4|\le C\int_{C_{L_0/\tau}} |x|^{1+\beta}|e^{-\tau z\cdot x}|\,\dd x
\le C\tau^{-4-\beta},\qquad
|I_5|\le C\tau^{-4}(1+L_0)^3e^{-\gamma L_0}.
\]
Since $\widetilde f(x)=O(|x|)$, applying \eqref{eq:cgo-integral-estimates} with $m=1$
and multiplying by $\tau^4$ yields
\[
|\nabla f(0)\cdot M_\omega(d^\perp)|
\le C(1+L_0)^5e^{-\gamma L_0}+O(\tau^{-1}+\tau^{-\beta}).
\]
Letting $\tau\to\infty$ for fixed $L_0>0$ (with $L=L_0+1$) and then $L_0\to\infty$, and substituting $M_\omega(d^\perp)$ from \eqref{eq:first-moment} with $\Lambda_\omega>0$, we obtain
\begin{equation}\label{eq:gradient-relations}
\cos^2\omega\,\nabla f(0)\cdot\mathbf v
-\ii\sin^2\omega\,\nabla f(0)\cdot d^\perp=0
\qquad(d^\perp\in\mathbb S_d).
\end{equation}
Adding and subtracting \eqref{eq:gradient-relations} for $d^\perp$ and $-d^\perp$ give
$\nabla f(0)\cdot\mathbf v=\nabla f(0)\cdot d^\perp=0$ for every $d^\perp\in\mathbb S_d$ (since $0<\omega<\pi/2$ implies $\cos\omega,\sin\omega\ne0$). Since $\mathbf v$ and $\mathbb S_d$ span $\R^3$, it follows that $\nabla f(0)=0$.

For a polyhedral corner, write $\mathcal K:=\mathcal K_{0,w_1,\ldots,w_n}$ and $K_h=\mathcal K\cap B_h$. The same zero extension applies to $K_h$. Fix $z=d+\ii d^\perp$ as in Lemma~\ref{lem:polyhedral-moments} and choose $0<\omega<\pi/2$ so that
\[
0<\cos\omega<\min_{x\in\overline{\mathcal K}\cap\mathbb S^2}d\cdot x.
\]
Then $\mathcal K\subset\Cone_{0,d,\omega}$, so Lemma~\ref{lem:local-cgo-testing} applies on the enclosing circular cone. Since $\widetilde u=\widetilde f=0$ in $B_h\setminus\overline{K_h}$,
\[
\int_{C_{L_0/\tau}}\widetilde f(x)e^{-\tau z\cdot x}\,\dd x
=\int_{K_{L_0/\tau}}f(x)e^{-\tau z\cdot x}\,\dd x.
\]
The remainder estimates follow from \eqref{eq:cone-moment-tail} by inclusion. For $m=0$ the leading term is $\tau^{-3}f(0)A_{\mathcal K}(z)$. Letting $\tau\to\infty$ and then $L_0\to\infty$ as above gives $f(0)A_{\mathcal K}(z)=0$. Taking $z=z_t$ and using \eqref{eq:edge-moment-limits} yields $\lambda_w f(0)=0$, hence $f(0)=0$.

For $f|_{K_h}\in C^{1,\beta}(\overline{K_h})$, we may now take $m=1$. The leading term is $\tau^{-4}\nabla f(0)\cdot M_{\mathcal K}(z)$. The same successive limits for each fixed $z=z_t$ give $\nabla f(0)\cdot M_{\mathcal K}(z_t)=0$. Thus for every unit edge direction $w$, \eqref{eq:edge-moment-limits} gives
\[
0=\lim_{t\downarrow0}(z_t\cdot w)^2\nabla f(0)\cdot M_{\mathcal K}(z_t)
=\lambda_w\,\nabla f(0)\cdot w.
\]
Since $\lambda_w\ne0$ and the edge directions span $\R^3$, we obtain $\nabla f(0)=0$.
\end{proof}

To compare the source values and gradients at a common conic or polyhedral corner, we apply Lemma~\ref{lem:local-vanishing} to the difference of the fields.

\begin{corollary}\label{cor:jet-equality}
Consider \eqref{eq:model} with common coefficients $a,c$ satisfying \eqref{eq:intro-background} and $f=f_j$ as in \eqref{eq:two-source-supports}, $j=1,2$. Suppose that \eqref{eq:common-exterior} holds at $\mathbf{x}_0$ and that, for a common truncated cone $C_h$ as in \eqref{eq:intro-cone},
\[
\Omega_1\cap B_h(\mathbf{x}_0)=\Omega_2\cap B_h(\mathbf{x}_0)=C_h.
\]
\begin{subequations}\label{eq:intro-jet-equality}
If \eqref{eq:intro-equal-data} holds and $f_j|_{C_h}\in C^{0,\beta}(\overline{C_h})$, $j=1,2$, for some $0<\beta<1$, then
\begin{equation}\label{eq:jet-value}
f_1(\mathbf{x}_0)=f_2(\mathbf{x}_0).
\end{equation}
If, in addition, $f_j|_{C_h}\in C^{1,\beta}(\overline{C_h})$, $j=1,2$, then
\begin{equation}\label{eq:jet-gradient}
\nabla f_1(\mathbf{x}_0)=\nabla f_2(\mathbf{x}_0).
\end{equation}
\end{subequations}
Both conclusions remain valid with $K_h$ in place of $C_h$.
\end{corollary}

\begin{proof}
Since $\Omega_1\cap B_h(\mathbf{x}_0)=\Omega_2\cap B_h(\mathbf{x}_0)=C_h$, condition \eqref{eq:common-exterior} yields $B_h(\mathbf{x}_0)\setminus\overline{C_h}\subset G_{\Omega_1\cup\Omega_2}$. Under \eqref{eq:intro-equal-data}, Remark~\ref{rem:two-source-transmission} gives \eqref{eq:local-transmission} on $C_h$ with $u=u_1-u_2$ and $f=f_1-f_2$.
For a common polyhedral corner, the same argument gives \eqref{eq:local-transmission} on $K_h$. In either case, Lemma~\ref{lem:local-vanishing} gives \eqref{eq:jet-value} under the $C^{0,\beta}$ assumption and \eqref{eq:jet-gradient} under the $C^{1,\beta}$ assumption.
\end{proof}

We now deduce the main results stated in Sections~\ref{subsec:nonradiating-sources} and~\ref{subsec:local-uniqueness}.

\begin{proof}[Proof of Theorem~\ref{thm:nonradiating-apex}]
Assume $u^\infty\equiv0$. Proposition~\ref{prop:local-transmission} gives \eqref{eq:local-transmission} on $C_h$.
For a polyhedral corner, Remark~\ref{rem:two-source-transmission} gives the same system on $K_h$.
Lemma~\ref{lem:local-vanishing} gives \eqref{eq:nonradiating-apex} under the $C^{1,\beta}$ assumption
and $f(\mathbf{x}_0)=0$ under the weaker assumption of Remark~\ref{rem:vertex-value}.
\end{proof}

\begin{proof}[Proof of Corollary~\ref{cor:conic-radiation}]
Suppose that $u^\infty\equiv0$ for some $k>0$. Under \eqref{eq:apex-holder}, Remark~\ref{rem:vertex-value} gives $f(\mathbf{x}_0)=0$. Under \eqref{eq:apex-first-order}, Theorem~\ref{thm:nonradiating-apex} gives \eqref{eq:nonradiating-apex}. Each conclusion contradicts the corresponding nonvanishing condition in Definition~\ref{def:admissible-apex}.
\end{proof}

\begin{proof}[Proof of Theorem~\ref{thm:local-support-uniqueness}]
Suppose, for a contradiction, that $\Omega_1\mathbin{\triangle}\Omega_2$ has an exposed conic corner $\Cone_{\mathbf{x}_0,\mathbf v,\omega}$ satisfying the hypotheses of Theorem~\ref{thm:local-support-uniqueness} at $\mathbf{x}_0$ with radius $h>0$. Let $h_0>0$ be the radius on which $f_j$ satisfies Definition~\ref{def:admissible-apex} at $\mathbf{x}_0$, and replace $h$ by $\min(h,h_0)$ so that $C_h=\Cone_{\mathbf{x}_0,\mathbf v,\omega}\cap B_h(\mathbf{x}_0)$ satisfies both the geometric assumptions of Theorem~\ref{thm:local-support-uniqueness} and the regularity condition in Definition~\ref{def:admissible-apex}. By symmetry, we may take $j=1$. The two intersection conditions and \eqref{eq:two-source-supports} give
\begin{equation}\label{eq:exclusive-conic-corner}
B_h(\mathbf{x}_0)\cap(\Omega_1\cup\Omega_2)=C_h,\qquad f_2=0\quad\text{in }C_h.
\end{equation}
Since $B_h(\mathbf{x}_0)\setminus\overline{C_h}\subset G_{\Omega_1\cup\Omega_2}$, Remark~\ref{rem:two-source-transmission} together with \eqref{eq:intro-equal-data} and \eqref{eq:exclusive-conic-corner} gives \eqref{eq:local-transmission} on $C_h$ with $u=v:=u_1-u_2$ and $f=f_1$.

Applying Lemma~\ref{lem:local-vanishing} to $v$ yields
\[
\begin{aligned}
&f_1(\mathbf{x}_0)=0 &&\text{under }\eqref{eq:apex-holder},\\
&f_1(\mathbf{x}_0)=0,\qquad \nabla f_1(\mathbf{x}_0)=0 &&\text{under }\eqref{eq:apex-first-order}.
\end{aligned}
\]
In either case, this contradicts the admissibility of $f_1$ at $\mathbf{x}_0$ in Definition~\ref{def:admissible-apex}.
\end{proof}

\begin{proof}[Proof of Theorem~\ref{thm:polyhedral-uniqueness}]
By~\cite[Lemma~7]{ACDG}, $\R^3\setminus(\overline{\Omega_1}\cup\overline{\Omega_2})$ is connected, so \eqref{eq:common-exterior} holds at every vertex for sufficiently small $h>0$.
Arguing as in the proof of Theorem~\ref{thm:local-support-uniqueness} with $K_h$ in place of $C_h$, we conclude that $\Omega_1\mathbin{\triangle}\Omega_2$ cannot contain an exposed polyhedral corner.
Since $\Omega_1$ and $\Omega_2$ are convex polyhedra, it follows that $\Omega_1=\Omega_2$. The remaining assertions follow directly from Corollary~\ref{cor:jet-equality}.
\end{proof}

\section{Global uniqueness for finite circular cones}\label{sec:finite-cones}

By \eqref{eq:intro-cone} and \eqref{eq:finite-cone}, $\mathcal T(\mathbf{x}_0,\mathbf v,\omega,H)\cap B_h(\mathbf{x}_0)=C_h$ for $0<h<H$. Thus the local geometry at the apex is independent of the height $H$. To determine $H$, we first rule out exposed rim points (Section~\ref{subsec:rim-vanishing}), then compare cones sharing a common base disk (Section~\ref{subsec:common-base}), and finally match the cones of $\Omega_1$ and $\Omega_2$ inductively in the order \eqref{eq:base-radius-order} (Section~\ref{subsec:multiple-cones}).

\subsection{Vanishing and two-scale asymptotics at a circular rim}\label{subsec:rim-vanishing}

Near any point on the circular rim $E$, the boundary is locally the intersection of a base plane and a circular cone, whose curvature introduces a quadratic tangential profile along $E$. Testing against harmonic CGO solutions under an anisotropic two-scale rescaling isolates the rim source value (Lemma~\ref{lem:rim-vanishing}) and yields an explicit leading-order asymptotic formula for conjugate phases (Corollary~\ref{cor:rim-asymptotics}).

\begin{lemma}\label{lem:rim-vanishing}
Let $\mathcal T=\mathcal T(\mathbf{x}_0,\mathbf v,\omega,H)$ be a finite cone as in \eqref{eq:finite-cone}, with rim $E$ as in \eqref{eq:finite-rim}. Fix $p\in E$ and assume \eqref{eq:rim-source-regularity} at $p$, with $\rho_p$ small enough that $B_{\rho_p}(p)$ meets $\partial\mathcal T$ only on the base disk and the lateral surface. Let $a,c$ satisfy \eqref{eq:intro-background}. If $v\in H^1(B_{\rho_p}(p))$ satisfies
\[
\begin{cases}
\La v=f & \text{in }B_{\rho_p}(p),\\
v=f=0 & \text{in }B_{\rho_p}(p)\setminus\overline{\mathcal T},
\end{cases}
\]
then
\[
f(p)=0.
\]
\end{lemma}
\begin{proof}
After a translation and a rotation, we may assume that $p=0$, the center of the base disk is $(R,0,0)$ and the apex is $\mathbf{x}_0=(R,0,H)$, where $R=H\tan\omega$. The $x_2$-axis is then tangent to $E$ at the origin.
Fix $0<\delta<\rho_p$ and write
\[
B_{\rho_p}=B_{\rho_p}(0),\qquad B_\delta=B_\delta(0),\qquad \mathcal T_\delta=\mathcal T\cap B_\delta.
\]
With the coordinate unit vectors $e_1$ and $e_3$, take the harmonic CGO solution
\begin{equation}\label{eq:rim-test}
\eta=e_1+\ii e_3,\qquad
w_\tau(x)=e^{-\tau\eta\cdot x},\qquad
\Delta w_\tau=0.
\end{equation}
By \eqref{eq:rim-source-regularity} and the vanishing of $f$ outside $\overline{\mathcal T}$ in $B_{\rho_p}$, we have $f\in L^\infty(B_{\rho_p})$. Lemma~\ref{lem:interior-regularity}(i)--(ii) with $b_1=a$ and $b_0=k^2c$ gives
\[
v\in H^2_{\mathrm{loc}}(B_{\rho_p})\cap C^{1,1/2}(\overline{B_\delta}).
\]
Since $v=0$ outside $\overline{\mathcal T}$ in $B_{\rho_p}$ and $\delta<\rho_p$,
\[
f=v=|\nabla v|=0\quad\text{in }B_\delta\setminus\overline{\mathcal T},\qquad
v=\partial_\nu v=0\quad\text{on }\partial B_\delta\setminus\overline{\mathcal T}.
\]
Applying Green's second identity on $B_\delta$ to $v$ and $w_\tau$ and using \eqref{eq:normalized-local} with $g=f$ and \eqref{eq:rim-test}, we obtain
\begin{equation}\label{eq:rim-testing-identity}
\begin{aligned}
A_\tau:=\int_{\mathcal T_\delta}\frac fa w_\tau\,\dd x
=\int_{\partial B_\delta\cap\overline{\mathcal T}}
    (w_\tau\partial_\nu v-v\partial_\nu w_\tau)\,\dd S +\int_{\mathcal T_\delta}
    \left(\frac{\nabla a}{a}\cdot\nabla v+\frac{k^2c}{a}v\right)w_\tau\,\dd x.
\end{aligned}
\end{equation}

The base disk lies in $\{x_1\ge0\}$ and meets $\{x_1=0\}$ only at the origin. Since the apex $\mathbf{x}_0=(R,0,H)$ has first coordinate $R>0$, the closed cone $\overline{\mathcal T}=\operatorname{conv}(\mathcal B\cup\{\mathbf{x}_0\})$ also lies in $\{x_1\ge0\}$ and meets $\{x_1=0\}$ only at the origin. For sufficiently small $\delta$, compactness and \eqref{eq:rim-test} give
\[
\gamma_\delta:=\min_{x\in\partial B_\delta\cap\overline{\mathcal T}}x_1>0,\qquad
|w_\tau|+\tau^{-1}|\partial_\nu w_\tau|\le C e^{-\gamma_\delta\tau}
\quad\text{on }\partial B_\delta\cap\overline{\mathcal T}.
\]
Since $v$ and $\nabla v$ are bounded, the boundary term in \eqref{eq:rim-testing-identity} satisfies
\[
\left|\int_{\partial B_\delta\cap\overline{\mathcal T}}
(w_\tau\partial_\nu v-v\partial_\nu w_\tau)\,\dd S\right|
\le C(1+\tau)e^{-\gamma_\delta\tau}.
\]

Separating the constant term $f(0)/a(0)$ in the source integral gives
\begin{equation}\label{eq:rim-source-split}
A_\tau
=\underbrace{\frac{f(0)}{a(0)}\int_{\mathcal T_\delta}e^{-\tau(x_1+\ii x_3)}\,\dd x}_{A_0}
+\underbrace{\int_{\mathcal T_\delta}\left(\frac{f(x)}{a(x)}-\frac{f(0)}{a(0)}\right)w_\tau\,\dd x}_{A_1}.
\end{equation}

At height $x_3$, the section of $\mathcal T$ parallel to the base is a disk of radius $R-x_3\tan\omega$. Thus
\[
\mathcal T_\delta=
\left\{x\in\R^3:
\begin{aligned}
&0<x_3<H,\\
&(R-x_1)^2+x_2^2<(R-x_3\tan\omega)^2,\\
&x_1^2+x_2^2+x_3^2<\delta^2
\end{aligned}
\right\}.
\]
On $\overline{\mathcal T}$, we have $|R-x_1|\le R-x_3\tan\omega$, so $x_1\ge x_3\tan\omega$ and
\[
\begin{aligned}
x_2^2&\le (R-x_3\tan\omega)^2-(R-x_1)^2\\
&=(x_1-x_3\tan\omega)(2R-x_1-x_3\tan\omega)
\le 2R(x_1-x_3\tan\omega).
\end{aligned}
\]
It follows that
\begin{equation}\label{eq:rim-normal-decay}
x_1\ge x_3\tan\omega+\frac{x_2^2}{2R}
\qquad\text{on }\overline{\mathcal T}.
\end{equation}

We now evaluate $A_0$ in \eqref{eq:rim-source-split}. Since $x_2$ enters \eqref{eq:rim-normal-decay} quadratically, we set
\[
y_1=\tau x_1,\qquad y_2=\sqrt{\tau}\,x_2,\qquad y_3=\tau x_3,\qquad
\dd x=\tau^{-5/2}\,\dd y.
\]
Substituting into the three inequalities defining $\mathcal T_\delta$ gives
\[
D_\tau=
\left\{y\in\R^3:
\begin{aligned}
&0<y_3<\tau H,\\
&y_1>y_3\tan\omega+\frac{y_2^2}{2R}
                  +\frac{y_1^2-y_3^2\tan^2\omega}{2R\tau},\\
&\frac{y_1^2+y_3^2}{\tau^2}+\frac{y_2^2}{\tau}<\delta^2
\end{aligned}
\right\}.
\]
Thus
\begin{subequations}
\begin{equation}\label{eq:rim-scaled-integral}
A_0=\frac{f(0)}{a(0)}\,\tau^{-5/2}
\int_{D_\tau}e^{-(y_1+\ii y_3)}\,\dd y.
\end{equation}

By \eqref{eq:rim-normal-decay}, $y_1\ge y_3\tan\omega+y_2^2/(2R)$ on $D_\tau$. Hence, for $y_1,y_3>0$ and $y_2\in\R$,
\[
\left|\mathbf{1}_{D_\tau}(y)e^{-(y_1+\ii y_3)}\right|
=\mathbf{1}_{D_\tau}(y)e^{-y_1/2}e^{-y_1/2}
\le e^{-y_1/2-y_3\tan\omega/2-y_2^2/(4R)}.
\]
The exponential decay in $y_1,y_3$ and the Gaussian decay in $y_2$ give, for every $\sigma\ge0$,
\begin{equation}\label{eq:rim-scaled-moments}
\int_{D_\tau}|y|^\sigma e^{-y_1}\,\dd y
\le \int_{-\infty}^{\infty}\!\int_0^\infty\!\int_0^\infty
|y|^\sigma e^{-y_1/2-y_3\tan\omega/2-y_2^2/(4R)}
\,\dd y_1\,\dd y_3\,\dd y_2
=:C_\sigma<\infty.
\end{equation}
\end{subequations}

For fixed $y$, the ball constraint in $D_\tau$ holds for all sufficiently large $\tau$. Taking limits in the remaining inequalities gives
\[
\mathbf{1}_{D_\tau}\longrightarrow\mathbf{1}_{D_\infty}
\quad\text{a.e. in }\R^3,\qquad
D_\infty=\left\{y\in\R^3:y_3>0,\ y_1>y_3\tan\omega+\frac{y_2^2}{2R}\right\}.
\]
By \eqref{eq:rim-scaled-moments} with $\sigma=0$, the majorant is integrable. Dominated convergence gives
\[
\begin{aligned}
\lim_{\tau\to\infty}\int_{D_\tau}e^{-(y_1+\ii y_3)}\,\dd y
&=\int_{\R}\!\int_0^\infty\!\int_{y_3\tan\omega+y_2^2/(2R)}^\infty
 e^{-(y_1+\ii y_3)}\,\dd y_1\,\dd y_3\,\dd y_2\\
&=\int_{\R}e^{-y_2^2/(2R)}\,\dd y_2
  \int_0^\infty e^{-(\tan\omega+\ii)y_3}\,\dd y_3\\
&=\frac{\sqrt{2\pi R}}{\tan\omega+\ii}.
\end{aligned}
\]
Substitution into \eqref{eq:rim-scaled-integral} yields
\begin{equation}\label{eq:rim-main-asymptotic}
A_0=\frac{f(0)}{a(0)}\,\tau^{-5/2}
\left[\frac{\sqrt{2\pi R}}{\tan\omega+\ii}+o(1)\right].
\end{equation}

For $\tau\ge1$, the anisotropic scaling $y_1=\tau x_1$, $y_2=\sqrt{\tau}\,x_2$, $y_3=\tau x_3$ gives
\[
|x|^2=\frac{y_1^2+y_3^2}{\tau^2}+\frac{y_2^2}{\tau}
\le\frac{|y|^2}{\tau}.
\]
Using \eqref{eq:rim-scaled-moments}, we obtain for every $\sigma\ge0$
\begin{equation}\label{eq:rim-weighted-bound}
\int_{\mathcal T_\delta}|x|^\sigma |w_\tau|\,\dd x
\le\tau^{-5/2-\sigma/2}\int_{D_\tau}|y|^\sigma e^{-y_1}\,\dd y
\le C_\sigma\tau^{-5/2-\sigma/2}.
\end{equation}

By \eqref{eq:rim-source-regularity}, $f|_{\mathcal T_\delta}$ extends continuously to $\overline{\mathcal T_\delta}$ as a function in $C^{0,\beta_p}(\overline{\mathcal T_\delta})$ (denoted again by $f$, with value $f(0)=f(p)$ at the origin). Since $a|_D\in W^{1,\infty}(D)$ implies $a\in C^{0,1}(\overline{B_\delta})\subset C^{0,\beta_p}(\overline{\mathcal T_\delta})$ and $a\ge a_*>0$ by \eqref{eq:intro-background}, it follows that $f/a\in C^{0,\beta_p}(\overline{\mathcal T_\delta})$. Applying \eqref{eq:rim-weighted-bound} with $\sigma=\beta_p$ to $A_1$ in \eqref{eq:rim-source-split} gives
\[
|A_1|\le C\int_{\mathcal T_\delta}|x|^{\beta_p}|w_\tau|\,\dd x
=O(\tau^{-5/2-\beta_p/2}).
\]
Since $v=0$ in $B_\delta\cap\{x_3<0\}$ and $v\in C^{1,1/2}(\overline{B_\delta})$, we have
\[
v(0)=0,\qquad \nabla v(0)=0,\qquad
|v(x)|+|\nabla v(x)|\le C|x|^{1/2}\quad(x\in B_\delta).
\]
Thus \eqref{eq:intro-background} and \eqref{eq:rim-weighted-bound} with $\sigma=1/2$ yield
\[
\left|\int_{\mathcal T_\delta}
\left(\frac{\nabla a}{a}\cdot\nabla v+\frac{k^2c}{a}v\right)w_\tau\,\dd x\right|
\le C\int_{\mathcal T_\delta}|x|^{1/2}|w_\tau|\,\dd x
=O(\tau^{-11/4}).
\]
Both the boundary integral and the lower-order volume integral on the right-hand side of \eqref{eq:rim-testing-identity} are therefore $o(\tau^{-5/2})$. By \eqref{eq:rim-source-split} and \eqref{eq:rim-main-asymptotic},
\[
0=\lim_{\tau\to\infty}\tau^{5/2}A_\tau
=\lim_{\tau\to\infty}\tau^{5/2}A_0
=\frac{f(0)}{a(0)}\frac{\sqrt{2\pi R}}{\tan\omega+\ii}.
\]
Hence $f(p)=0$.
\end{proof}

To compare two cones with a common base disk, we shall use the following estimates for both choices of sign in the harmonic phase.

\begin{corollary}\label{cor:rim-asymptotics}
Let $\mathcal T$ be a finite cone as in \eqref{eq:finite-cone} with base radius $R=H\tan\omega$ and rim $E$ as in \eqref{eq:finite-rim}. Let $a,c$ satisfy \eqref{eq:intro-background}. Fix $p\in E$ and choose coordinates as in the proof of Lemma~\ref{lem:rim-vanishing}, with $p=0$, base center $(R,0,0)$ and apex $(R,0,H)$. For $\delta>0$ with $\overline{B_\delta}\subset D$, set
\[
\mathcal T_\delta:=\mathcal T\cap B_\delta,\qquad
\eta^\pm:=e_1\pm\ii e_3,\qquad
w_\tau^\pm(x):=e^{-\tau\eta^\pm\cdot x}.
\]
\begin{enumerate}
\item[(i)] The bound $x_1\ge x_3\tan\omega+x_2^2/(2R)$ holds on $\overline{\mathcal T}$. For every $\sigma\ge0$ and $\tau\ge1$,
\[
\int_{\mathcal T_\delta}|x|^\sigma |w_\tau^\pm(x)|\,\dd x
\le C_\sigma\tau^{-5/2-\sigma/2},
\]
where $C_\sigma$ is independent of $\tau$.
\item[(ii)] If $f|_{\mathcal T_\delta}\in C^{0,\beta_p}(\overline{\mathcal T_\delta})$ for some $0<\beta_p<1$, then
\begin{equation}\label{eq:rim-asymptotics}
\lim_{\tau\to\infty}\tau^{5/2}
\int_{\mathcal T_\delta}\frac{f(x)}{a(x)}w_\tau^\pm(x)\,\dd x
=\frac{f(0)}{a(0)}\,\frac{\sqrt{2\pi R}}{\tan\omega\pm\ii}.
\end{equation}
\end{enumerate}
\end{corollary}
\begin{proof}
Since $|w_\tau^\pm(x)|=e^{-\tau x_1}$, \eqref{eq:rim-normal-decay} and \eqref{eq:rim-weighted-bound} give (i).

For (ii), the computation leading to \eqref{eq:rim-main-asymptotic} gives the following limit for $w_\tau^+$. Since $w_\tau^-=\overline{w_\tau^+}$, the formula for $w_\tau^-$ follows by complex conjugation.
\[
\lim_{\tau\to\infty}\tau^{5/2}\int_{\mathcal T_\delta}w_\tau^\pm(x)\,\dd x
=\frac{\sqrt{2\pi R}}{\tan\omega\pm\ii}.
\]
By \eqref{eq:intro-background}, $f/a\in C^{0,\beta_p}(\overline{\mathcal T_\delta})$. Applying (i) with $\sigma=\beta_p$, we obtain
\[
\left|\int_{\mathcal T_\delta}
\left(\frac{f(x)}{a(x)}-\frac{f(0)}{a(0)}\right)w_\tau^\pm(x)\,\dd x\right|
\le C\tau^{-5/2-\beta_p/2}.
\]
Multiplying by $\tau^{5/2}$ and passing to the limit proves \eqref{eq:rim-asymptotics}.
\end{proof}

\begin{remark}\label{rem:rim-vs-apex-method}
Two features distinguish the rim analysis here from the apex CGO argument in Sections~\ref{subsec:local-cgo} and~\ref{sec:compatibility}. First, the curvature $1/R$ of the rim produces the parabolic lower bound $x_1\ge x_3\tan\omega+x_2^2/(2R)$, which dictates the anisotropic scaling $(\tau x_1,\sqrt{\tau}\,x_2,\tau x_3)$ and yields the decay rate $\tau^{-5/2}$ rather than the isotropic rate $\tau^{-3}$ at an apex. Second, at the leading rim scale $\tau^{-5/2}$, the $C^{1,1/2}$ regularity of $v$ from Lemma~\ref{lem:interior-regularity}(ii) forces the variable-coefficient volume remainder involving $\nabla a\cdot\nabla v$ to be $O(\tau^{-11/4})=o(\tau^{-5/2})$, so pure harmonic CGO solutions $e^{-\tau\eta^\pm\cdot x}$ suffice without constructing the $a^{-1/2}(1+r_\tau)$ correction of Proposition~\ref{prop:cgo}.
\end{remark}

\subsection{Comparison of two cones with a common base disk}\label{subsec:common-base}

For two cones with a common base disk, we first show that their apices lie on the same side of the base plane and then compare their heights.

\begin{lemma}\label{lem:common-base-side}
Let $\mathcal T_j=\mathcal T(\mathbf{x}_j,\mathbf v_j,\omega_j,H_j)$, $j=1,2$, be as in \eqref{eq:finite-cone}, with a common base disk of radius $R$ and rim $E$ as in \eqref{eq:finite-rim}. Let $a,c$ satisfy \eqref{eq:intro-background}.

Fix $p\in E$. Assume \eqref{eq:rim-source-regularity} for each $f_j$ on $\mathcal T_j$ with the same $\rho_p$ and $\beta_p$, and \eqref{eq:rim-source-assumption} at $p$ for at least one $f_j$. Suppose that $v\in H^1(B_{\rho_p}(p))$ and $f_1,f_2$ satisfy
\[
\begin{cases}
\La v=f_1-f_2 & \text{in }B_{\rho_p}(p),\\
v=0 & \text{in }B_{\rho_p}(p)\setminus(\overline{\mathcal T_1}\cup\overline{\mathcal T_2}),\\
f_j=0 & \text{in }B_{\rho_p}(p)\setminus\overline{\mathcal T_j},\quad j=1,2.
\end{cases}
\]
Then $\mathbf{x}_1$ and $\mathbf{x}_2$ lie on the same side of the base plane.
\end{lemma}
\begin{proof}
Choose coordinates as in Corollary~\ref{cor:rim-asymptotics}, with $p=0$, base center $(R,0,0)$ and $\mathbf{x}_1=(R,0,H_1)$. For either position of $\mathbf{x}_2$, Corollary~\ref{cor:rim-asymptotics}(i) (applied directly to $\mathcal T_1$, and directly or after reflection $x_3\mapsto-x_3$ to $\mathcal T_2$) gives
\[
x_1\ge |x_3|\tan\omega_j+\frac{x_2^2}{2R}
\quad\text{on }\overline{\mathcal T_j},\qquad j=1,2.
\]
Choose $0<\delta<\rho_p$ sufficiently small so that $\overline{B_\delta}\subset D$. By \eqref{eq:rim-source-regularity} and Lemma~\ref{lem:interior-regularity}(i)--(ii), $v\in H^2_{\mathrm{loc}}(B_{\rho_p})\cap C^{1,1/2}(\overline{B_\delta})$. Since $v=0$ in $B_{\rho_p}\setminus(\overline{\mathcal T_1}\cup\overline{\mathcal T_2})\supset B_{\rho_p}\cap\{x_1<0\}$, we have
\[
v(0)=0,\qquad \nabla v(0)=0,\qquad
|v(x)|+|\nabla v(x)|\le C|x|^{1/2}\quad(x\in B_\delta),
\]
together with $v=\partial_\nu v=0$ on $\partial B_\delta\setminus(\overline{\mathcal T_1}\cup\overline{\mathcal T_2})$.
Apply Green's second identity on $B_\delta$ to $v$ and the two harmonic CGO solutions
\[
\eta^\pm=e_1\pm\ii e_3,\qquad
w_\tau^\pm(x)=e^{-\tau\eta^\pm\cdot x}=e^{-\tau(x_1\pm\ii x_3)},
\]
using \eqref{eq:normalized-local} with $b_1=a$, $b_0=k^2c$ and $g=f_1-f_2$. Since $\overline{\mathcal T_1}\cup\overline{\mathcal T_2}$ meets $\{x_1=0\}$ only at the origin, compactness gives $\gamma_\delta:=\min_{x\in\partial B_\delta\cap(\overline{\mathcal T_1}\cup\overline{\mathcal T_2})}x_1>0$ and $|w_\tau^\pm|+\tau^{-1}|\partial_\nu w_\tau^\pm|\le C e^{-\gamma_\delta\tau}$ on $\partial B_\delta\cap(\overline{\mathcal T_1}\cup\overline{\mathcal T_2})$. Bounding the volume remainder via Corollary~\ref{cor:rim-asymptotics}(i) with $\sigma=1/2$ on each $\mathcal T_j\cap B_\delta$, we obtain
\begin{equation}\label{eq:common-base-small}
\begin{aligned}
&\int_{\mathcal T_1\cap B_\delta}\frac{f_1}{a}w_\tau^\pm\,\dd x
-\int_{\mathcal T_2\cap B_\delta}\frac{f_2}{a}w_\tau^\pm\,\dd x\\
&\qquad=\int_{\partial B_\delta\cap(\overline{\mathcal T_1}\cup\overline{\mathcal T_2})}
    (w_\tau^\pm\partial_\nu v-v\partial_\nu w_\tau^\pm)\,\dd S
    +\int_{(\mathcal T_1\cup\mathcal T_2)\cap B_\delta}
    \left(\frac{\nabla a}{a}\cdot\nabla v+\frac{k^2c}{a}v\right)w_\tau^\pm\,\dd x\\
&\qquad=O((1+\tau)e^{-\gamma_\delta\tau})+O(\tau^{-11/4})
=o(\tau^{-5/2}).
\end{aligned}
\end{equation}
For $\mathcal T_j\subset\{x_3>0\}$, Corollary~\ref{cor:rim-asymptotics}(ii) directly gives
\begin{equation}\label{eq:common-base-limit}
\lim_{\tau\to\infty}\tau^{5/2}
\int_{\mathcal T_j\cap B_\delta}\frac{f_j}{a}w_\tau^\pm\,\dd x
=\frac{\sqrt{2\pi R}}{a(p)}\,\frac{f_j(p)}{\tan\omega_j\pm\ii}.
\end{equation}
Changing the sign conjugates only the geometric factor, leaving $f_j(p)/a(p)$ unchanged.

Suppose that $\mathbf{x}_2=(R,0,-H_2)$. Reflection across the base plane fixes $p$ and interchanges the two phases,
\[
w_\tau^\pm(x_1,x_2,-x_3)=w_\tau^\mp(x_1,x_2,x_3).
\]
Reflecting the second cone in \eqref{eq:common-base-small} and using \eqref{eq:common-base-limit} gives
\[
\frac{f_1(p)}{\tan\omega_1\pm\ii}
=\frac{f_2(p)}{\tan\omega_2\mp\ii}.
\]
Equivalently,
\[
\bigl(f_1(p)\tan\omega_2-f_2(p)\tan\omega_1\bigr)\mp\ii\bigl(f_1(p)+f_2(p)\bigr)=0.
\]
Adding and subtracting the identities for the upper and lower signs yields
\[
f_1(p)\tan\omega_2=f_2(p)\tan\omega_1,\qquad f_1(p)=-f_2(p).
\]
Since $\tan\omega_1+\tan\omega_2>0$, we obtain $f_1(p)=f_2(p)=0$, contrary to \eqref{eq:rim-source-assumption}.
\end{proof}

Once both cones are known to lie on the same side of the base plane, evaluating the conjugate-phase limit \eqref{eq:common-base-limit} determines their opening angles and heights.

\begin{lemma}\label{lem:common-base}
Under the assumptions of Lemma~\ref{lem:common-base-side}, $\mathcal T_1=\mathcal T_2$.
\end{lemma}
\begin{proof}
Use the coordinates and phases from the proof of Lemma~\ref{lem:common-base-side}. By Lemma~\ref{lem:common-base-side}, both cones $\mathcal T_1$ and $\mathcal T_2$ lie in $\{x_3>0\}$. Applying \eqref{eq:common-base-limit} (via Corollary~\ref{cor:rim-asymptotics}(ii)) to both integrals in \eqref{eq:common-base-small} gives
\[
\frac{f_1(p)}{\tan\omega_1+\ii}=\frac{f_2(p)}{\tan\omega_2+\ii},
\qquad
\frac{f_1(p)}{\tan\omega_1-\ii}=\frac{f_2(p)}{\tan\omega_2-\ii}.
\]
Equivalently,
\[
\bigl(f_1(p)\tan\omega_2-f_2(p)\tan\omega_1\bigr)\pm\ii\bigl(f_1(p)-f_2(p)\bigr)=0.
\]
Adding and subtracting the two identities yields
\[
f_1(p)\tan\omega_2=f_2(p)\tan\omega_1,\qquad f_1(p)=f_2(p)\ne0,
\]
where nonvanishing follows from \eqref{eq:rim-source-assumption}. It follows that
\[
\omega_1=\omega_2,\qquad
H_1=\frac{R}{\tan\omega_1}=\frac{R}{\tan\omega_2}=H_2.
\]
The apices lie on the same normal through the center of the common base disk, on the same side and at the same height. Hence
\[
\mathbf{x}_1=(R,0,H_1)=(R,0,H_2)=\mathbf{x}_2,
\]
and $\mathcal T_1=\mathcal T_2$.
\end{proof}

\subsection[Proof of finite-cone uniqueness]{Proof of Theorem~\ref{thm:multiple-cones}}\label{subsec:multiple-cones}

We now combine the rim-vanishing and common-base comparison lemmas to prove Theorem~\ref{thm:multiple-cones}, matching the cones inductively in decreasing order of base radius after verifying that $\R^3\setminus\overline{\Omega_1\cup\Omega_2}$ is connected.

\begin{proof}
Set
\[
v:=u_1-u_2.
\]
By \eqref{eq:model}, $\La v=f_1-f_2$ in $\R^3$.

By \eqref{eq:finite-cone-families}, the closed cones within each family $\Omega_j$ are pairwise disjoint, so any three members of the compact convex family $\{\overline{\mathcal T_{j,i}}\}$ contain two from the same family and thus have empty triple intersection. Consequently, the nerve of this covering has dimension at most $1$, and hence its second Betti number satisfies $\beta_2=0$. It follows from~\cite[Lemma~7]{ACDG} that $\R^3\setminus\overline{\Omega_1\cup\Omega_2}$ is connected. By \eqref{eq:intro-equal-data} and Remark~\ref{rem:two-source-transmission},
\[
v=0\qquad\text{in }\R^3\setminus\overline{\Omega_1\cup\Omega_2}.
\]

Choose a cone of largest base radius from the two families. By symmetry and \eqref{eq:base-radius-order}, we may take it to be $\mathcal T_{1,1}$, so that
\[
R_{1,1}=\max_{\substack{j=1,2\\1\le i\le N_j}} R_{j,i}.
\]
If $p\in E_{1,1}\setminus \overline{\Omega_2}$, then by \eqref{eq:finite-cone-families} we may choose $\rho_p$ in \eqref{eq:rim-source-regularity} so small that $B_{\rho_p}(p)\cap\overline{\Omega_1\cup\Omega_2}=B_{\rho_p}(p)\cap \overline{\mathcal T_{1,1}}$. Hence
\[
\La v=f_1\quad\text{in }B_{\rho_p}(p),\qquad
v=f_1=0\quad\text{in }B_{\rho_p}(p)\setminus \overline{\mathcal T_{1,1}}.
\]
Lemma~\ref{lem:rim-vanishing} gives $f_1(p)=0$, contrary to \eqref{eq:rim-source-assumption}. Thus
\[
E_{1,1}\subseteq\overline{\Omega_2}=\bigcup_{\ell=1}^{N_2}\overline{\mathcal T_{2,\ell}}.
\]

Since $E_{1,1}$ is connected and the closed cones in the second family are pairwise disjoint, $E_{1,1}$ lies in one of them. By convexity, for some $\ell$ we have
\begin{equation}\label{eq:opposite-base-inclusion}
E_{1,1}\subseteq \overline{\mathcal T_{2,\ell}},\qquad
\mathcal B_{1,1}=\operatorname{conv}E_{1,1}\subseteq \overline{\mathcal T_{2,\ell}}.
\end{equation}
In fact, the base disk is the unique disk of maximal radius in $\overline{\mathcal T}$ for any cone $\mathcal T$ of the form \eqref{eq:finite-cone}. Indeed, a disk of radius $r$ in $\overline{\mathcal T}$ whose center is at axial height $t$ from the apex has a diameter parallel to the base. Comparing this diameter with that of the cross-section at height $t$ gives
\[
r\le t\tan\omega\le H\tan\omega=R.
\]
If $r=R$, then $t=H$. By symmetry about its center, the disk lies entirely in the supporting plane of the base and hence coincides with the base disk.

Since $R_{1,1}\ge R_{2,\ell}$, \eqref{eq:opposite-base-inclusion} now gives $\mathcal B_{1,1}=\mathcal B_{2,\ell}$. After relabeling cones of equal base radius in \eqref{eq:base-radius-order}, we obtain
\begin{equation}\label{eq:largest-base-radii}
R_{1,1}=R_{2,1},\qquad
\mathcal B_{1,1}=\mathcal B_{2,1}.
\end{equation}

By \eqref{eq:finite-cone-families} and Definition~\ref{def:admissible-finite-cones}(c), at any $p\in E_{1,1}=E_{2,1}$ we may take $\rho_p\le\min(\rho_{1,p},\rho_{2,p})$ small enough that $B_{\rho_p}(p)$ meets only $\mathcal T_{1,1}$ and $\mathcal T_{2,1}$, and set $\beta_p:=\min(\beta_{1,p},\beta_{2,p})$. Here $(\rho_{j,p},\beta_{j,p})$ denote the parameters in \eqref{eq:rim-source-regularity} for $f_j$ on $\mathcal T_{j,1}$. Together with $v=0$ in $\R^3\setminus\overline{\Omega_1\cup\Omega_2}$, this allows us to apply Lemmas~\ref{lem:common-base-side} and~\ref{lem:common-base} to obtain
\[
\mathcal T_{1,1}=\mathcal T_{2,1}.
\]

Suppose that $\mathcal T_{1,i}=\mathcal T_{2,i}$ for $1\le i\le N_0<\min\{N_1,N_2\}$. By symmetry and \eqref{eq:base-radius-order}, we may assume that $\mathcal T_{1,N_0+1}$ has the largest base radius among the remaining cones. By \eqref{eq:finite-cone-families},
\[
E_{1,N_0+1}\cap\bigcup_{i=1}^{N_0}\overline{\mathcal T_{1,i}}
=E_{1,N_0+1}\cap\bigcup_{i=1}^{N_0}\overline{\mathcal T_{2,i}}
=\varnothing.
\]
Repeating the preceding argument and relabeling cones of equal base radius if necessary, we obtain
\[
\mathcal T_{1,N_0+1}=\mathcal T_{2,N_0+1}.
\]

If $N_1\ne N_2$, we may assume by symmetry that $N_1>N_2$. By \eqref{eq:finite-cone-families},
\[
E_{1,N_2+1}\cap\overline{\Omega_2}
=E_{1,N_2+1}\cap\bigcup_{i=1}^{N_2}\overline{\mathcal T_{1,i}}
=\varnothing.
\]
At any $p\in E_{1,N_2+1}$, applying Lemma~\ref{lem:rim-vanishing} to $v$ as above gives $f_1(p)=0$, contrary to \eqref{eq:rim-source-assumption}. Hence
\[
N_1=N_2=:N,\qquad \mathbf{x}_{1,i}=\mathbf{x}_{2,i}=:\mathbf{x}_i,\qquad E_{1,i}=E_{2,i}=:E_i
\quad(1\le i\le N).
\]
In particular, $\Omega_1=\Omega_2$.

At a point $p$ of any matched rim $E_i$, take $\rho_p\le\min(\rho_{1,p},\rho_{2,p})$ small enough that $B_{\rho_p}(p)\Subset D$ meets only the matched cone $\mathcal T_{1,i}=\mathcal T_{2,i}$, and set $\beta_p:=\min(\beta_{1,p},\beta_{2,p})$. Then $\La v=f_1-f_2$ in $B_{\rho_p}(p)$, and $v=0$ outside the matched closed cone in that ball. By \eqref{eq:rim-source-regularity} and Lemma~\ref{lem:rim-vanishing}, $f_1(p)=f_2(p)$.

At each apex $\mathbf{x}_i$, choose $h>0$ sufficiently small that
\[
C_h=\Omega_1\cap B_h(\mathbf{x}_i)=\Omega_2\cap B_h(\mathbf{x}_i).
\]
Since $\R^3\setminus\overline{\Omega_1\cup\Omega_2}$ is connected, \eqref{eq:common-exterior} holds at $\mathbf{x}_i$. By Definition~\ref{def:admissible-finite-cones}(b), after reducing $h$ if necessary, both $f_j|_{C_h}$ belong to $C^{0,\beta}(\overline{C_h})$ for some $0<\beta<1$. Corollary~\ref{cor:jet-equality} gives $f_1(\mathbf{x}_i)=f_2(\mathbf{x}_i)$. If both restrictions belong to $C^{1,\beta}(\overline{C_h})$, the same corollary gives $\nabla f_1(\mathbf{x}_i)=\nabla f_2(\mathbf{x}_i)$.
\end{proof}

\begin{remark}\label{rem:single-cone}
For a single cone ($N_1=N_2=1$) in Theorem~\ref{thm:multiple-cones} satisfying \eqref{eq:apex-first-order} at both apices $\mathbf{x}_j$ (with rim $E_j$ for $\Omega_j$), $\Omega_1=\Omega_2$ can also be proved directly without the common-base comparison of Lemmas~\ref{lem:common-base-side}--\ref{lem:common-base}.

The collection $\{\overline{\Omega_1},\overline{\Omega_2}\}$ consists of only two compact convex sets and thus satisfies the hypothesis of empty triple intersections vacuously. Hence $\R^3\setminus\overline{\Omega_1\cup\Omega_2}$ is connected by \cite[Lemma~7]{ACDG}. Thus \eqref{eq:intro-equal-data} and Remark~\ref{rem:two-source-transmission} give
\[
u_1=u_2\quad\text{in }\R^3\setminus\overline{\Omega_1\cup\Omega_2}.
\]
By symmetry, it suffices to prove $\overline{\Omega_1}\subseteq \overline{\Omega_2}$. If $\mathbf{x}_1\notin\overline{\Omega_2}$, the conic corner at $\mathbf{x}_1$ is exposed. Since $\R^3\setminus\overline{\Omega_1\cup\Omega_2}$ is connected, \eqref{eq:common-exterior} holds there, and Theorem~\ref{thm:local-support-uniqueness} gives a contradiction. Thus $\mathbf{x}_1\in\overline{\Omega_2}$. If $p\in E_1\setminus \overline{\Omega_2}$, applying Lemma~\ref{lem:rim-vanishing} to $u_1-u_2$ in a sufficiently small ball about $p$ disjoint from $\overline{\Omega_2}$ gives $f_1(p)=0$, contrary to \eqref{eq:rim-source-assumption}. Thus $E_1\subseteq \overline{\Omega_2}$, and the convexity of $\overline{\Omega_2}$ gives
\[
\overline{\Omega_1}=\operatorname{conv}(\{\mathbf{x}_1\}\cup E_1)\subseteq \overline{\Omega_2}.
\]
Hence $\overline{\Omega_1}=\overline{\Omega_2}$, and taking interiors gives $\Omega_1=\Omega_2$.
\end{remark}

\section{Global uniqueness for coronal regions}\label{sec:coronal}

We match the protrusions of $\Omega_1$ and $\Omega_2$ in the order \eqref{eq:coronal-distance-order}, starting with the apices farthest from $\Omega_B$. Once two apices have been matched, we compare the corresponding local cones to determine their axes and half-opening angles (Section~\ref{subsec:local-conic-geometry}), and then establish global uniqueness by induction (Section~\ref{subsec:coronal-proof}).

\subsection{Comparison of conic corners at a common apex}\label{subsec:local-conic-geometry}

At a common apex, two cones may overlap partially or one may contain the other. In either case, their symmetric difference need not have a conic corner at the apex. The proof of Theorem~\ref{thm:coronal-uniqueness} therefore requires a direct comparison of the two local cones.

Consider \eqref{eq:model} with common coefficients $a,c$ satisfying \eqref{eq:intro-background} and $f=f_j$ as in \eqref{eq:two-source-supports}, $j=1,2$. For the next two lemmas, assume \eqref{eq:common-exterior} at a common apex $\mathbf{x}_0$ and write, as in \eqref{eq:intro-germ},
\begin{equation}\label{eq:common-apex-cones}
C_{j,h}:=\Omega_j\cap B_h(\mathbf{x}_0)=\Cone_{\mathbf{x}_0,\mathbf v_j,\omega_j}\cap B_h(\mathbf{x}_0),\qquad j=1,2.
\end{equation}
Set $v=u_1-u_2$ and $F=f_1-f_2$. If \eqref{eq:intro-equal-data} holds, then \eqref{eq:model} and Remark~\ref{rem:two-source-transmission} give
\[
\begin{cases}
\La v=F & \text{in }B_h(\mathbf{x}_0),\\
v=F=0 & \text{in }B_h(\mathbf{x}_0)\setminus\overline{C_{1,h}\cup C_{2,h}}.
\end{cases}
\]

\begin{figure}[htbp]
\centering
\begin{tikzpicture}[>=Latex,x=1cm,y=1cm,scale=.95,font=\footnotesize,line cap=round,line join=round]
\newcommand{\vertexcone}[6]{%
  \begin{scope}[shift={(#1,#2)},rotate=#3]
    \filldraw[draw=#6!75!black,fill=#6!18,fill opacity=.55]
      (0,0)--(#4:#5) arc (#4:-#4:#5)--cycle;
    \draw[->,dashed,#6!75!black] (0,0)--({#5+.12},0);
  \end{scope}}
\begin{scope}
  \vertexcone{.85}{1.25}{28}{11}{2.55}{blue}
  \vertexcone{.85}{1.25}{-28}{11}{2.55}{orange}
  \node[right,blue!75!black] at (3.21,2.51) {$\mathbf v_1$};
  \node[right,orange!75!black] at (3.21,-.01) {$\mathbf v_2$};
  \fill (.85,1.25) circle (1.3pt) node[left] {$\mathbf{x}_0$};
  \node[align=center,anchor=north] at (2.15,-.80) {(a) Disjoint\\cone interiors};
\end{scope}
\begin{scope}[shift={(5.0,0)}]
  \vertexcone{.85}{.70}{0}{20}{2.65}{blue}
  \vertexcone{.85}{.70}{28}{18}{2.65}{orange}
  \node[right,blue!75!black] at (3.62,.70) {$\mathbf v_1$};
  \node[above right,orange!75!black] at (3.29,2.00) {$\mathbf v_2$};
  \draw[->,densely dashed] (.85,.70)--++(14:2.40) node[right,fill=white,fill opacity=.85,text opacity=1,inner sep=1pt] {$d$};
  \fill (.85,.70) circle (1.3pt) node[below left] {$\mathbf{x}_0$};
  \node[align=center,anchor=north] at (2.20,-.80) {(b) Overlapping cones\\in a common open half-space};
\end{scope}
\begin{scope}[shift={(10.6,0)}]
  \vertexcone{1.45}{1.05}{50}{62}{1.65}{blue}
  \vertexcone{1.45}{1.05}{-50}{62}{1.65}{orange}
  \node[above right,blue!75!black] at (2.59,2.41) {$\mathbf v_1$};
  \node[below right,orange!75!black] at (2.59,-.31) {$\mathbf v_2$};
  \draw[->,thick,blue!75!black] (1.45,1.05)--++(90:1.45) node[pos=.74,right,blue!75!black] {$\xi$};
  \draw[->,thick,orange!75!black] (1.45,1.05)--++(-90:1.45) node[pos=.74,right,orange!75!black] {$-\xi$};
  \fill (1.45,1.05) circle (1.3pt) node[left=2pt] {$\mathbf{x}_0$};
  \node[align=center,anchor=north] at (1.90,-.80) {(c) Overlapping cones\\not in any open half-space};
\end{scope}
\end{tikzpicture}
\caption{Cross-sections in the plane spanned by the axes $\mathbf v_1,\mathbf v_2$ of two three-dimensional cones with a common apex $\mathbf{x}_0$. In (b), both cones lie in the open half-space $\{x\in\R^3:d\cdot(x-\mathbf{x}_0)>0\}$, so the inward normal $d$ provides a common direction of exponential decay as in \eqref{eq:common-cone-decay}. In (c), one cone contains $\xi$ and the other contains $-\xi$, so the cones do not lie in any open half-space.}
\label{fig:local-cone-configurations}
\end{figure}
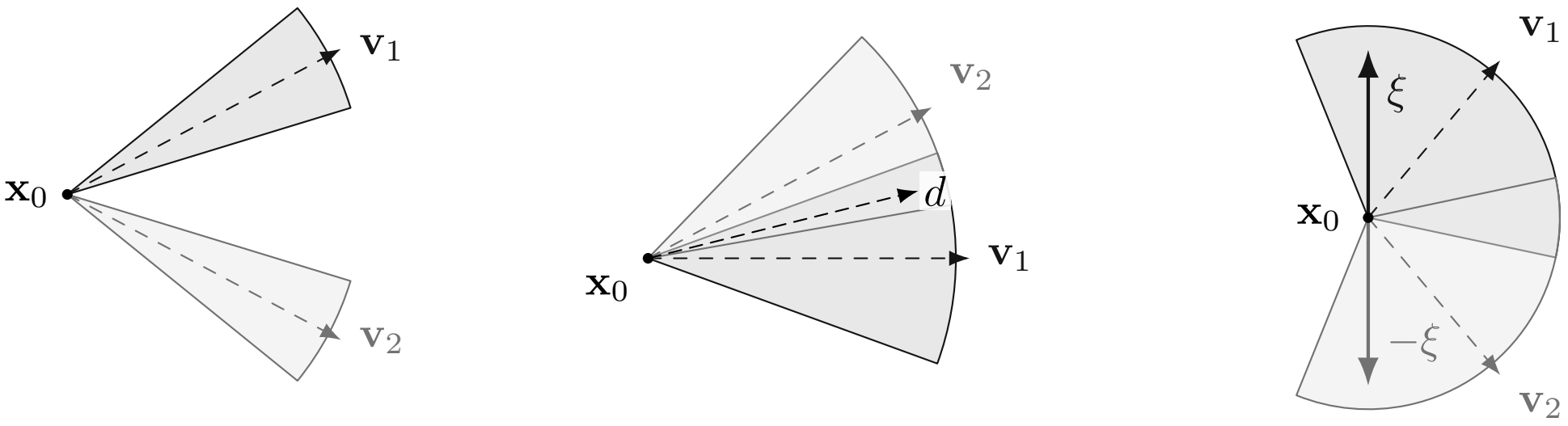

We first rule out disjoint local cones at a shared apex, corresponding to Figure~\ref{fig:local-cone-configurations}(a).

\begin{lemma}\label{lem:separated-cones}
Suppose that $C_{1,h}\cap C_{2,h}=\varnothing$ (allowing contact between $\overline{C_{1,h}}$ and $\overline{C_{2,h}}$ along a single generator), as in Figure~\ref{fig:local-cone-configurations}(a). If at least one of $f_1,f_2$ is admissible at $\mathbf{x}_0$ in the sense of Definition~\ref{def:admissible-apex}, then
\[
u_1^\infty\not\equiv u_2^\infty.
\]
\end{lemma}

\begin{proof}
Suppose that \eqref{eq:intro-equal-data} holds. By symmetry, we may assume that $f_1$ is admissible at $\mathbf{x}_0$. Since $f_2=0$ in $C_{1,h}$, we have
\[
\La v=F=f_1\qquad\text{in }C_{1,h}.
\]

Let $\Gamma_{1,h}=\partial C_{1,h}\cap B_h(\mathbf{x}_0)$. By Lemma~\ref{lem:interior-regularity}(i) and \eqref{eq:intro-background}, $v\in H^2_{\mathrm{loc}}(D)$ and $a\nabla v\in H^1_{\mathrm{loc}}(D)$, so their $L^2$ traces agree across $\Gamma_{1,h}$.
Since $v=0$ in $B_h(\mathbf{x}_0)\setminus\overline{C_{1,h}\cup C_{2,h}}$, these traces vanish on $\Gamma_{1,h}\setminus\overline{C_{2,h}}$. Because $C_{1,h}$ and $C_{2,h}$ are disjoint open right circular cones with $0<\omega_j<\pi/2$, their spherical caps on $\mathbb S^2$ have disjoint interiors and angular radii less than $\pi/2$, so their boundary circles intersect in at most one point. Hence $\Gamma_{1,h}\cap\overline{C_{2,h}}$ is contained in at most a single generator and therefore has zero surface measure. Hence
\[
v=a\partial_\nu v=0\quad\text{a.e. on }\Gamma_{1,h}.
\]
This gives \eqref{eq:local-transmission} on $C_{1,h}$ with $u=v$ and $f=f_1$. Lemma~\ref{lem:local-vanishing} then contradicts the nonvanishing condition on $f_1$.
\end{proof}

The two cones lie in a common open half-space $\{x\in\R^3:d\cdot(x-\mathbf{x}_0)>0\}$, and thus admit a \emph{common direction of exponential decay} $d\in\mathbb S^2$ for the CGO phases, if and only if there exist $d\in\mathbb S^2$ and $\gamma>0$ such that
\begin{equation}\label{eq:common-cone-decay}
d\cdot(x-\mathbf{x}_0)\ge\gamma|x-\mathbf{x}_0|\qquad
(x\in\overline{C_{1,h}\cup C_{2,h}}).
\end{equation}
Figure~\ref{fig:local-cone-configurations}(b) illustrates \eqref{eq:common-cone-decay}. In (c), one cone contains the direction $\xi$ and the other contains $-\xi$, so the cones fail to lie in any open half-space and \eqref{eq:common-cone-decay} fails. The ray condition \eqref{eq:coronal-ray-condition} for the common convex set $\Omega_B$ excludes (c), as shown in Section~\ref{subsec:coronal-proof}.

\begin{lemma}\label{lem:intro-angle}
Suppose that $C_{1,h}\cap C_{2,h}\ne\varnothing$ and that \eqref{eq:common-cone-decay} and \eqref{eq:common-apex-source-value} hold. Assume that $f_j$ satisfies \eqref{eq:apex-holder} on $C_{j,h}$ for $j=1,2$. If \eqref{eq:intro-equal-data} holds, then
\[
\mathbf v_1=\mathbf v_2,\qquad
\sin^2\omega_1\cos\omega_1=\sin^2\omega_2\cos\omega_2.
\]
If $\omega_1,\omega_2$ lie in the same interval of \eqref{eq:intro-angle-branches}, then $\omega_1=\omega_2$.
\end{lemma}

\begin{proof}
Choose $d,\gamma$ as in \eqref{eq:common-cone-decay} and translate $\mathbf{x}_0$ to the origin.
Choose $\omega\in(0,\pi/2)$ with $0<\cos\omega<\gamma$. Then
\[
C_{1,h}\cup C_{2,h}\subset\Cone_h:=\Cone\cap B_h,\qquad \Cone:=\Cone_{0,d,\omega}.
\]
Thus $v=F=0$ in $B_h\setminus\overline{\Cone}$. By \eqref{eq:apex-holder} and \eqref{eq:two-source-supports},
\[
|F(x)|\le |f_1(x)|+|f_2(x)|\le C\qquad\text{for a.e. }x\in B_h.
\]
Thus $v\in H^1(B_h)$ and $F\in L^2(B_h)$ satisfy \eqref{eq:local-cone-problem} with $\Cone_h$ in place of $C_h$ and $m=0$.
For each $d^\perp\in\mathbb S_d$, the phase $z=d+\ii d^\perp$ satisfies \eqref{eq:strict-cone-decay} on $\overline{\Cone}$ with decay constant $\cos\omega$.
Fix $L_0>0$, set $L:=L_0+1$, and take $\tau$ sufficiently large that $L/\tau<h$. Applying Lemma~\ref{lem:local-cgo-testing} to $v,F$ on $\Cone$ and multiplying \eqref{eq:cgo-integral-estimates} by $\tau^3$ gives
\[
\left|\tau^3\int_{\Cone\cap B_{L_0/\tau}} F(x)e^{-\tau z\cdot x}\,\dd x\right|
\le C(1+L_0)^4e^{-L_0\cos\omega}+O(\tau^{-1}).
\]

To evaluate $\int_{\Cone\cap B_{L_0/\tau}} F(x)e^{-\tau z\cdot x}\,\dd x$, write $C_{j,L_0/\tau}=C_{j,h}\cap B_{L_0/\tau}$. By \eqref{eq:two-source-supports} and \eqref{eq:common-apex-cones},
\[
\int_{\Cone\cap B_{L_0/\tau}} F(x)e^{-\tau z\cdot x}\,\dd x
=\int_{C_{1,L_0/\tau}} f_1(x)e^{-\tau z\cdot x}\,\dd x
-\int_{C_{2,L_0/\tau}} f_2(x)e^{-\tau z\cdot x}\,\dd x.
\]
With $\beta$ the smaller of the two H\"older exponents, \eqref{eq:apex-holder} and \eqref{eq:common-apex-source-value} give
\[
f_j(x)=q_0+O(|x|^\beta)\qquad(x\in C_{j,h},\ j=1,2).
\]
By dilation, both $\Cone_{0,\mathbf v_j,\omega_j}$ lie in $\Cone$, so \eqref{eq:strict-cone-decay} holds on both cones with decay constant $\gamma=\cos\omega$. For $j=1,2$, the first estimate in \eqref{eq:cone-moment-tail} of Lemma~\ref{lem:moments} with $m=0$ gives
\[
\tau^3\int_{C_{j,L_0/\tau}}f_j(x)e^{-\tau z\cdot x}\,\dd x
=q_0\tau^3\int_{C_{j,L_0/\tau}}e^{-\tau z\cdot x}\,\dd x+O(\tau^{-\beta}).
\]
Write $\Cone_j:=\Cone_{0,\mathbf v_j,\omega_j}$, so that $C_{j,L_0/\tau}=\Cone_j\cap B_{L_0/\tau}$. By \eqref{eq:cone-arbitrary-axis} and the second estimate in \eqref{eq:cone-moment-tail} with $m=0$,
\[
\begin{aligned}
\tau^3\int_{C_{j,L_0/\tau}}e^{-\tau z\cdot x}\,\dd x
&=\tau^3\int_{\Cone_j}e^{-\tau z\cdot x}\,\dd x
  -\tau^3\int_{\Cone_j\setminus B_{L_0/\tau}}e^{-\tau z\cdot x}\,\dd x\\
&=\frac{\Lambda_{\omega_j}}{(z\cdot\mathbf v_j)^3}
  +O\bigl((1+L_0)^2e^{-L_0\cos\omega}\bigr),
\end{aligned}
\]
where the implicit constant is independent of $L,L_0$ and $\tau$.
Combining the preceding asymptotics on $C_{1,L_0/\tau}$ and $C_{2,L_0/\tau}$ with the upper bound from Lemma~\ref{lem:local-cgo-testing} gives
\[
\left|q_0\left(\frac{\Lambda_{\omega_1}}{(z\cdot \mathbf v_1)^3}
              -\frac{\Lambda_{\omega_2}}{(z\cdot \mathbf v_2)^3}\right)\right|
\le C(1+L_0)^4e^{-L_0\cos\omega}+O(\tau^{-1}+\tau^{-\beta}),
\]
where $C$ is independent of $L,L_0$ and $\tau$. Letting $\tau\to\infty$ with $L_0>0$ and $L=L_0+1$ fixed gives a bound valid for every $L_0>0$; letting $L_0\to\infty$ and using $q_0\ne0$, we obtain
\begin{equation}\label{eq:comparison-principal-identity}
\frac{\Lambda_{\omega_1}}{(z\cdot \mathbf v_1)^3}
=\frac{\Lambda_{\omega_2}}{(z\cdot \mathbf v_2)^3}.
\end{equation}
Identity \eqref{eq:comparison-principal-identity} holds for every $d^\perp\in\mathbb S_d$. Since $d\cdot\mathbf v_j>0$ by \eqref{eq:strict-cone-decay}, the ratio
\[
\frac{(d+\ii d^\perp)\cdot \mathbf v_1}{(d+\ii d^\perp)\cdot \mathbf v_2}
\]
is continuous on $\mathbb S_d$. By \eqref{eq:comparison-principal-identity}, its cube equals $\Lambda_{\omega_1}/\Lambda_{\omega_2}>0$, so the ratio takes at most three values. Since $\mathbb S_d$ is connected, the ratio is constant. Replacing $d^\perp$ by $-d^\perp$ conjugates the ratio, so its constant value is real and hence positive. Denote it by $\lambda$. Comparing real and imaginary parts gives
\[
d\cdot(\mathbf v_1-\lambda \mathbf v_2)=0,\qquad
d^\perp\cdot(\mathbf v_1-\lambda \mathbf v_2)=0\quad(d^\perp\in\mathbb S_d).
\]
Thus $\mathbf v_1=\lambda \mathbf v_2$. Both axes are unit vectors, so $\lambda=1$ and $\mathbf v_1=\mathbf v_2$.

By \eqref{eq:comparison-principal-identity} and \eqref{eq:cone-arbitrary-axis}, we obtain $\Lambda_{\omega_1}=\Lambda_{\omega_2}$ and hence $\sin^2\omega_1\cos\omega_1=\sin^2\omega_2\cos\omega_2$. Since
\begin{equation}\label{eq:factor-derivative}
\frac{\dd}{\dd\omega}(\sin^2\omega\cos\omega)
=\sin\omega(3\cos^2\omega-1),
\end{equation}
$\Lambda_\omega$ is strictly monotone on each interval in \eqref{eq:intro-angle-branches}. Thus $\omega_1=\omega_2$ if the two angles lie in the same interval.
\end{proof}

\begin{remark}\label{rem:unknown-axis-method}
In Lemma~\ref{lem:local-vanishing}, the direction of exponential decay is chosen along the cone axis, i.e., $d=\mathbf v$. In Lemma~\ref{lem:intro-angle}, both axes $\mathbf v_1$ and $\mathbf v_2$ are unknown. Testing the leading identity \eqref{eq:comparison-principal-identity} over the entire connected circle $d^\perp\in\mathbb S_d$ for a single direction $d$ of exponential decay forces the complex ratio $(z\cdot\mathbf v_1)/(z\cdot\mathbf v_2)$ to be constant; conjugation symmetry $d^\perp\mapsto-d^\perp$ then makes this constant real and forces $\mathbf v_1=\mathbf v_2$.
\end{remark}

\subsection[Proof of coronal uniqueness]{Proof of Theorem~\ref{thm:coronal-uniqueness}}\label{subsec:coronal-proof}

We now prove Theorem~\ref{thm:coronal-uniqueness} by matching protrusions sequentially from the apex farthest from $\Omega_B$, using Theorem~\ref{thm:local-support-uniqueness} to exclude unmatched apices and Lemmas~\ref{lem:separated-cones}--\ref{lem:intro-angle} together with the convexity of $\Omega_B$ to identify the axes and half-opening angles.

\begin{proof}
We measure all distances from the common convex core $\Omega_B$. Choose a protrusion from the two families whose apex is farthest from $\Omega_B$. By symmetry and \eqref{eq:coronal-distance-order}, we may take it to be $\Prot_{1,1}$, so that
\[
\operatorname{dist}(\mathbf{x}_{1,1},\Omega_B)
=\max_{\substack{j=1,2\\1\le i\le N_j}}\operatorname{dist}(\mathbf{x}_{j,i},\Omega_B).
\]
If $\mathbf{x}_{1,1}\notin\overline{\Omega_2}$, the conic corner at $\mathbf{x}_{1,1}$ is exposed. Together with \eqref{eq:common-exterior} and Definition~\ref{def:admissible-coronal}(b), this contradicts Theorem~\ref{thm:local-support-uniqueness}. Hence $\mathbf{x}_{1,1}\in\overline{\Omega_2}$. Since $\mathbf{x}_{1,1}\notin\Omega_B$, \eqref{eq:coronal-region} gives
\begin{equation}\label{eq:coronal-apex-inclusion}
\mathbf{x}_{1,1}\in \Prot_{2,\ell}\qquad\text{for some }1\le\ell\le N_2.
\end{equation}
By \eqref{eq:coronal-protrusion}, every point of $\Prot_i\setminus\{\mathbf{x}_i\}$ has the form $(1-t)\mathbf{x}_i+ty$ with $y\in\Omega_B$ and $0<t\le1$. Choosing a closest point $z_*\in\Omega_B$ to $\mathbf{x}_i$ and using the convexity of $\Omega_B$ gives $(1-t)z_*+ty\in\Omega_B$ and hence
\[
\operatorname{dist}\bigl((1-t)\mathbf{x}_i+ty,\Omega_B\bigr)
\le(1-t)\operatorname{dist}(\mathbf{x}_i,\Omega_B)
<\operatorname{dist}(\mathbf{x}_i,\Omega_B),
\]
so $\mathbf{x}_i$ is the unique point of $\Prot_i$ farthest from $\Omega_B$. Thus \eqref{eq:coronal-apex-inclusion} and the choice of $\Prot_{1,1}$ give, after relabeling protrusions tied in \eqref{eq:coronal-distance-order} if necessary,
\[
\mathbf{x}_{1,1}=\mathbf{x}_{2,1}=:\mathbf{x}_0.
\]

At $\mathbf{x}_0$, take $h>0$ sufficiently small (at most the minimum of the radius from \eqref{eq:common-exterior} and the local-cone radii from \eqref{eq:common-apex-cones}) so that both \eqref{eq:common-exterior} and \eqref{eq:common-apex-cones} hold with $(\mathbf v_j,\omega_j)=(\mathbf v_{j,1},\omega_{j,1})$, $j=1,2$.
By Definition~\ref{def:admissible-coronal}(b) and Lemma~\ref{lem:separated-cones}, \eqref{eq:intro-equal-data} implies $C_{1,h}\cap C_{2,h}\ne\varnothing$. By \eqref{eq:common-apex-source-value}, both $f_j$ satisfy \eqref{eq:apex-holder} on their respective local cones. We verify \eqref{eq:common-cone-decay} using the convexity of $\Omega_B$.

Let $x_*$ be the closest point of $\Omega_B$ to $\mathbf{x}_0$ and put $d=(x_*-\mathbf{x}_0)/|x_*-\mathbf{x}_0|$. By convexity,
\[
d\cdot(q-\mathbf{x}_0)\ge |x_*-\mathbf{x}_0|\qquad(q\in\Omega_B).
\]
Let $\xi$ be a unit direction in either closed cone. By \eqref{eq:coronal-ray-condition}, there is a point $q\in\Omega_B$ with $\xi=(q-\mathbf{x}_0)/|q-\mathbf{x}_0|$. Thus
\[
d\cdot\xi
=\frac{d\cdot(q-\mathbf{x}_0)}{|q-\mathbf{x}_0|}
\ge\frac{|x_*-\mathbf{x}_0|}{\max_{x\in\Omega_B}|x-\mathbf{x}_0|}>0,
\]
which proves \eqref{eq:common-cone-decay}.

Since $\Omega_1$ and $\Omega_2$ are of the same type, $\omega_{1,1}$ and $\omega_{2,1}$ lie in the same interval of \eqref{eq:intro-angle-branches}. Lemma~\ref{lem:intro-angle} therefore gives $\mathbf v_{1,1}=\mathbf v_{2,1}$ and $\omega_{1,1}=\omega_{2,1}$. By \eqref{eq:coronal-protrusion},
\begin{equation}\label{eq:shared-apex-protrusions}
\Prot_{1,1}=\Prot_{2,1}.
\end{equation}

Suppose that $\Prot_{1,i}=\Prot_{2,i}$ for $1\le i\le N_0<\min\{N_1,N_2\}$. By symmetry and \eqref{eq:coronal-distance-order}, we may assume that $\mathbf{x}_{1,N_0+1}$ is farthest from $\Omega_B$ among the remaining apices. By the condition following \eqref{eq:coronal-region},
\[
\mathbf{x}_{1,N_0+1}\notin
\bigcup_{i=1}^{N_0}\Prot_{1,i}
=\bigcup_{i=1}^{N_0}\Prot_{2,i}.
\]
Repeating the preceding argument and relabeling protrusions whose apices are equidistant from $\Omega_B$ if necessary, we obtain
\[
\Prot_{1,N_0+1}=\Prot_{2,N_0+1}.
\]

Suppose that $N_1>N_2$. By \eqref{eq:coronal-region} and the preceding argument,
\[
\mathbf{x}_{1,N_2+1}\notin
\Omega_B\cup\bigcup_{i=1}^{N_2}\Prot_{1,i}
=\Omega_B\cup\bigcup_{i=1}^{N_2}\Prot_{2,i}
=\overline{\Omega_2}.
\]
Thus the conic corner at $\mathbf{x}_{1,N_2+1}$ is exposed, which contradicts Theorem~\ref{thm:local-support-uniqueness} in view of \eqref{eq:common-exterior} and Definition~\ref{def:admissible-coronal}(b). By symmetry, $N_2>N_1$ is also impossible. Hence $N_1=N_2=:N$ and
\[
\mathbf{x}_{1,i}=\mathbf{x}_{2,i}=:\mathbf{x}_i,\qquad
\mathbf v_{1,i}=\mathbf v_{2,i},\qquad
\omega_{1,i}=\omega_{2,i},\qquad 1\le i\le N.
\]
Thus $\Omega_1=\Omega_2$. The source values agree by \eqref{eq:common-apex-source-value}. At each matched apex $\mathbf{x}_i$ where both $f_j$ have the stated $C^{1,\beta}$ regularity on a common local cone $C_h=\Omega_1\cap B_h(\mathbf{x}_i)=\Omega_2\cap B_h(\mathbf{x}_i)$ (shrinking $h>0$ if needed so that \eqref{eq:common-exterior} holds), Corollary~\ref{cor:jet-equality} gives $\nabla f_1(\mathbf{x}_i)=\nabla f_2(\mathbf{x}_i)$.
\end{proof}


\begin{thebibliography}{99}
\bibitem{AF} R. A. Adams and J. J. F. Fournier, \emph{Sobolev Spaces}, 2nd ed., Academic Press, Amsterdam, 2003.
\bibitem{AS} S. N. Armstrong and L. Silvestre, \emph{Unique continuation for fully nonlinear elliptic equations}, Math. Res. Lett. \textbf{18} (2011), 921--926.
\bibitem{ACDG} B. Aronov, O. Cheong, M. G. Dobbins, and X. Goaoc, \emph{The number of holes in the union of translates of a convex set in three dimensions}, in 32nd International Symposium on Computational Geometry (SoCG 2016), Leibniz Int. Proc. Inform. \textbf{51} (2016), 10:1--10:16.
\bibitem{ABCLT} S. R. Arridge, M. M. Betcke, B. T. Cox, F. Lucka, and B. E. Treeby, \emph{On the adjoint operator in photoacoustic tomography}, Inverse Problems \textbf{32} (2016), 115012.
\bibitem{Bla} E. Bl\aa sten, \emph{Nonradiating sources and transmission eigenfunctions vanish at corners and edges}, SIAM J. Math. Anal. \textbf{50} (2018), 6255--6270.
\bibitem{BLpoly} E. Bl\aa sten and H. Liu, \emph{Recovering piecewise constant refractive indices by a single far-field pattern}, Inverse Problems \textbf{36} (2020), 085005.
\bibitem{BLiu} E. L. K. Bl\aa sten and H. Liu, \emph{Scattering by curvatures, radiationless sources, transmission eigenfunctions, and inverse scattering problems}, SIAM J. Math. Anal. \textbf{53} (2021), 3801--3837.
\bibitem{BPS} E. Bl\aa sten, L. P\"aiv\"arinta, and J. Sylvester, \emph{Corners always scatter}, Comm. Math. Phys. \textbf{331} (2014), 725--753.
\bibitem{BC} N. Bleistein and J. K. Cohen, \emph{Nonuniqueness in the inverse source problem in acoustics and electromagnetics}, J. Math. Phys. \textbf{18} (1977), 194--201.
\bibitem{CV} F. Cakoni and M. S. Vogelius, \emph{Singularities almost always scatter: Regularity results for non-scattering inhomogeneities}, Comm. Pure Appl. Math. \textbf{76} (2023), 4022--4047.
\bibitem{CVX23} F. Cakoni, M. S. Vogelius, and J. Xiao, \emph{On the regularity of non-scattering anisotropic inhomogeneities}, Arch. Ration. Mech. Anal. \textbf{247} (2023), 31.
\bibitem{CX} F. Cakoni and J. Xiao, \emph{On corner scattering for operators of divergence form and applications to inverse scattering}, Comm. Partial Differential Equations \textbf{46} (2021), 413--441.
\bibitem{CDL20} X. Cao, H. Diao, and H. Liu, \emph{Determining a piecewise conductive medium body by a single far-field measurement}, CSIAM Trans. Appl. Math. \textbf{1} (2020), 740--765.
\bibitem{CK} D. Colton and R. Kress, \emph{Inverse Acoustic and Electromagnetic Scattering Theory}, 3rd ed., Springer, New York, 2013.
\bibitem{CKR} D. Colton and R. Kress, \emph{Looking back on inverse scattering theory}, SIAM Rev. \textbf{60} (2018), 779--807.
\bibitem{DS} A. J. Devaney and G. C. Sherman, \emph{Nonuniqueness in inverse source and scattering problems}, IEEE Trans. Antennas Propag. \textbf{30} (1982), 1034--1037.
\bibitem{DFLcorona} H. Diao, X. Fei, and H. Liu, \emph{Local geometric properties of conductive transmission eigenfunctions and applications}, European J. Appl. Math. \textbf{36} (2025), 538--569.
\bibitem{DFL25} H. Diao, X. Fei, and H. Liu, \emph{On a novel unique continuation principle result and its application to inverse conductive scattering}, SIAM J. Math. Anal. \textbf{57} (2025), 3386--3421.
\bibitem{DFL26b} H. Diao, X. Fei, and H. Liu, \emph{Uncountably many smooth acoustic media with strictly convex supports sharing a nonzero far-field pattern for a single plane wave}, preprint, \href{https://arxiv.org/abs/2612.41111}{arXiv:2612.41111}, 2026.
\bibitem{DGLY} H. Diao, Y. Geng, H. Liu, and Q. Yu, \emph{Geometrical characterizations of non-radiating sources at polyhedral and conical corners with applications}, Commun. Math. Res. \textbf{39} (2023), 523--538.
\bibitem{DLT26} H. Diao, H. Liu, and L. Tao, \emph{Geometric rigidity and flexibility in inverse obstacle scattering from a single far-field pattern}, preprint, \href{https://arxiv.org/abs/2612.39303v2}{arXiv:2612.39303v2}, 2026.
\bibitem{EH} J. Elschner and G. Hu, \emph{Acoustic scattering from corners, edges and circular cones}, Arch. Ration. Mech. Anal. \textbf{228} (2018), 653--690.
\bibitem{GS} J. Galkowski and E. A. Spence, \emph{Numerical analysis of the high-frequency Helmholtz equation using semiclassical analysis}, Acta Numer. \textbf{35} (2026), 1--171.
\bibitem{GR} R. Griesmaier and H.-G. Raumer, \emph{The factorization method and Capon's method for random source identification in experimental aeroacoustics}, Inverse Problems \textbf{38} (2022), 115004.
\bibitem{GH24} H. Guo and G. Hu, \emph{Inverse wave-number-dependent source problems for the Helmholtz equation}, SIAM J. Numer. Anal. \textbf{62} (2024), 1372--1393.
\bibitem{HL} G. Hu and J. Li, \emph{Inverse source problems in an inhomogeneous medium with a single far-field pattern}, SIAM J. Math. Anal. \textbf{52} (2020), 5213--5231.
\bibitem{HSV} G. Hu, M. Salo, and E. V. Vesalainen, \emph{Shape identification in inverse medium scattering problems with a single far-field pattern}, SIAM J. Math. Anal. \textbf{48} (2016), 152--165.
\bibitem{Ikehata} M. Ikehata, \emph{Reconstruction of a source domain from the Cauchy data: II. Three-dimensional case}, Inverse Problems \textbf{37} (2021), 125004.
\bibitem{Isa} V. Isakov, \emph{Inverse Source Problems}, Math. Surveys Monogr., Vol.~34, Amer. Math. Soc., Providence, RI, 1990.
\bibitem{KSS24} P.-Z. Kow, M. Salo, and H. Shahgholian, \emph{On scattering behavior of corner domains with anisotropic inhomogeneities}, SIAM J. Math. Anal. \textbf{56} (2024), 4834--4853.
\bibitem{KK} P. Kuchment and L. Kunyansky, \emph{Mathematics of photoacoustic and thermoacoustic tomography}, in O. Scherzer (ed.), Handbook of Mathematical Methods in Imaging, 2nd ed., Springer, New York, 2015, 1117--1167.
\bibitem{LZZ} P. Li, J. Zhai, and Y. Zhao, \emph{Stability for the acoustic inverse source problem in inhomogeneous media}, SIAM J. Appl. Math. \textbf{80} (2020), 2547--2559.
\bibitem{McL} W. McLean, \emph{Strongly Elliptic Systems and Boundary Integral Equations}, Cambridge University Press, Cambridge, 2000.
\bibitem{MI} P. M. Morse and K. U. Ingard, \emph{Theoretical Acoustics}, McGraw-Hill, New York, 1968.
\bibitem{DLMF} National Institute of Standards and Technology, \emph{NIST Digital Library of Mathematical Functions}, \href{https://dlmf.nist.gov/8.2}{\S8.2} and \href{https://dlmf.nist.gov/8.4}{\S8.4}.
\bibitem{PSV} L. P\"aiv\"arinta, M. Salo, and E. V. Vesalainen, \emph{Strictly convex corners scatter}, Rev. Mat. Iberoam. \textbf{33} (2017), 1369--1396.
\bibitem{Pie} A. D. Pierce, \emph{Acoustics: An Introduction to Its Physical Principles and Applications}, 3rd ed., Springer, Cham, 2019.
\bibitem{SS21} M. Salo and H. Shahgholian, \emph{Free boundary methods and non-scattering phenomena}, Res. Math. Sci. \textbf{8} (2021), 58.
\bibitem{SS} S. Senapati and M. Sini, \emph{Minnaert frequency and simultaneous reconstruction of the density, bulk and source in the time-domain wave equation}, Arch. Ration. Mech. Anal. \textbf{249} (2025), 48.
\end{thebibliography}
\end{document}